\documentclass[10pt,reqno,oneside]{amsproc}
\title[Stability of fixed and immersed fluid-elastic structure systems]{Stability of both fixed and immersed fluid-elastic structure systems}

\author[B.~Ingimarson]{Benjamin Ingimarson}
\address{Department of Mathematics, University of Southern California, Los Angeles, CA 90089}
\email{ingimars@usc.edu}

\author[I.~Kukavica]{Igor Kukavica}
\address{Department of Mathematics, University of Southern California, Los Angeles, CA 90089}
\email{kukavica@usc.edu}

  \chardef\forshowkeys=0
  \chardef\refcheck=0
  \chardef\showllabel=0
  \chardef\sketches=0
  \chardef\figures=1
\usepackage{enumitem,mathtools}
\usepackage{datetime}
\usepackage{fancyhdr}
\usepackage{comment}
\allowdisplaybreaks
\ifnum\forshowkeys=1

  \usepackage[notref,notcite,color]{showkeys}
\fi
\usepackage[margin=1in]{geometry}
\usepackage{amsmath, amsthm, amssymb}
\usepackage{times}
\usepackage{graphicx}
\usepackage[usenames,dvipsnames,svgnames,table]{xcolor}
\usepackage{marginnote}
\usepackage[unicode,breaklinks=true,colorlinks=true,linkcolor=blue,urlcolor=blue,citecolor=blue]{hyperref}
\usepackage[most]{tcolorbox}
\usepackage{tikz}

\ifnum\refcheck=1
  \usepackage{refcheck}
\fi

\usepackage{import}
\usepackage{xifthen}
\usepackage{pdfpages}
\usepackage{transparent}

\begin{document}
\def\YY{X}
\def\OO{\mathcal O}
\def\SS{\mathbb S}
\def\CC{\mathbb C}
\def\RR{\mathbb R}
\def\TT{\mathbb T}
\def\ZZ{\mathbb Z}
\def\HH{\mathbb H}
\def\RSZ{\mathcal R}
\def\LL{\mathcal L}
\def\SL{\LL^1}
\def\ZL{\LL^\infty}
\def\GG{\mathcal G}
\def\tt{\langle t\rangle}
\def\erf{\mathrm{Erf}}
\def\mgt#1{\textcolor{magenta}{#1}}
\def\ff{\rho}
\def\gg{G}
\def\sqrtnu{\sqrt{\nu}}
\def\ww{w}
\def\ft#1{#1_\xi}
\def\les{\lesssim}
\def\lec{\lesssim}
\def\ges{\gtrsim}
\renewcommand*{\Re}{\ensuremath{\mathrm{{\mathbb R}e\,}}}
\renewcommand*{\Im}{\ensuremath{\mathrm{{\mathbb I}m\,}}}
\ifnum\showllabel=1
 \def\llabel#1{\marginnote{\color{lightgray}\rm\small(#1)}[-0.0cm]\notag}
\else
 \def\llabel#1{\notag}
\fi
\newcommand{\norm}[1]{\left\|#1\right\|}
\newcommand{\nnorm}[1]{\lVert #1\rVert}
\newcommand{\abs}[1]{\left|#1\right|}
\newcommand{\NORM}[1]{|\!|\!| #1|\!|\!|}
\newtheorem{theorem}{Theorem}[section]
\newtheorem{Theorem}{Theorem}[section]
\newtheorem{corollary}[theorem]{Corollary}
\newtheorem{Corollary}[theorem]{Corollary}
\newtheorem{proposition}[theorem]{Proposition}
\newtheorem{Proposition}[theorem]{Proposition}
\newtheorem{Lemma}[theorem]{Lemma}
\newtheorem{lemma}[theorem]{Lemma}
\theoremstyle{definition}
\newtheorem{definition}{Definition}[section]
\newtheorem{remark}[theorem]{Remark}
\def\theequation{\thesection.\arabic{equation}}
\numberwithin{equation}{section}
\definecolor{mygray}{rgb}{.6,.6,.6}
\definecolor{myblue}{rgb}{9, 0, 1}
\definecolor{colorforkeys}{rgb}{1.0,0.0,0.0}
\newlength\mytemplen
\newsavebox\mytempbox
\makeatletter
\newcommand\mybluebox{%
    \@ifnextchar[
       {\@mybluebox}%
       {\@mybluebox[0pt]}}
\def\@mybluebox[#1]{%
    \@ifnextchar[
       {\@@mybluebox[#1]}%
       {\@@mybluebox[#1][0pt]}}
\def\@@mybluebox[#1][#2]#3{
    \sbox\mytempbox{#3}%
    \mytemplen\ht\mytempbox
    \advance\mytemplen #1\relax
    \ht\mytempbox\mytemplen
    \mytemplen\dp\mytempbox
    \advance\mytemplen #2\relax
    \dp\mytempbox\mytemplen
    \colorbox{myblue}{\hspace{1em}\usebox{\mytempbox}\hspace{1em}}}
\makeatother
\def\rr{r}
\def\weaks{\text{\,\,\,\,\,\,weakly-* in }}
\def\inn{\text{\,\,\,\,\,\,in }}
\def\cof{\mathop{\rm cof\,}\nolimits}
\def\Dn{\frac{\partial}{\partial N}}
\def\Dnn#1{\frac{\partial #1}{\partial N}}
\def\tdb{\tilde{b}}
\def\tda{b}
\def\qqq{u}
\def\lat{\Delta_2}
\def\biglinem{\vskip0.5truecm\par==========================\par\vskip0.5truecm}
\def\inon#1{\hbox{\ \ \ \ \ \ \ }\hbox{#1}}                
\def\onon#1{\inon{on~$#1$}}
\def\inin#1{\inon{in~$#1$}}
\def\FF{F}
\def\andand{\text{\indeq and\indeq}}
\def\ww{w(y)}
\def\ll{{\color{red}\ell}}
\def\ee{\mathrm{e}}
\def\startnewsection#1#2{ \section{#1}\label{#2}\setcounter{equation}{0}}   
\def\nnewpage{ }
\def\sgn{\mathop{\rm sgn\,}\nolimits}    
\def\Tr{\mathop{\rm Tr}\nolimits}    
\def\div{\mathop{\rm div}\nolimits}
\def\curl{\mathop{\rm curl}\nolimits}
\def\dist{\mathop{\rm dist}\nolimits}
\def\id{\mathop{\rm id}\nolimits}
\def\supp{\mathop{\rm supp}\nolimits}
\def\indeq{\quad{}}           
\def\period{.}                       
\def\semicolon{\,;}                  
\def\nts#1{{\cor #1\cob}}
\def\cmi#1{\text{~{{\coli IK: \underline{#1}}}~}}
\def\coli{\color{colorigor}}
\definecolor{colorigor}{rgb}{1, 0.2, 0.8}
\def\colr{\color{red}}
\def\colrr{\color{black}}
\def\colb{\color{black}}
\def\coly{\color{lightgray}}
\definecolor{colorgggg}{rgb}{0.1,0.5,0.3}
\definecolor{colorllll}{rgb}{0.0,0.7,0.0}
\definecolor{colorhhhh}{rgb}{0.3,0.75,0.4}
\definecolor{colorpppp}{rgb}{0.7,0.0,0.2}
\definecolor{coloroooo}{rgb}{0.45,0.0,0.0}
\definecolor{colorqqqq}{rgb}{0.1,0.7,0}
\def\colg{\color{colorgggg}}
\def\collg{\color{colorllll}}
\def\cole{\color{coloroooo}}
\def\coleo{\color{colorpppp}}
\def\cole{\color{black}}
\def\colu{\color{blue}}
\def\colc{\color{colorhhhh}}
\def\colW{\colb}   
\definecolor{coloraaaa}{rgb}{0.6,0.6,0.6}
\def\colw{\color{coloraaaa}}
\def\comma{ {\rm ,\qquad{}} }            
\def\commaone{ {\rm ,\quad{}} }          
\def\les{\lesssim}
\def\nts#1{{\color{blue}\hbox{\bf ~#1~}}} 
\def\ntsf#1{\footnote{\color{colorgggg}\hbox{#1}}} 
\def\blackdot{{\color{red}{\hskip-.0truecm\rule[-1mm]{4mm}{4mm}\hskip.2truecm}}\hskip-.3truecm}
\def\bluedot{{\color{blue}{\hskip-.0truecm\rule[-1mm]{4mm}{4mm}\hskip.2truecm}}\hskip-.3truecm}
\def\purpledot{{\color{colorpppp}{\hskip-.0truecm\rule[-1mm]{4mm}{4mm}\hskip.2truecm}}\hskip-.3truecm}
\def\greendot{{\color{colorgggg}{\hskip-.0truecm\rule[-1mm]{4mm}{4mm}\hskip.2truecm}}\hskip-.3truecm}
\def\cyandot{{\color{cyan}{\hskip-.0truecm\rule[-1mm]{4mm}{4mm}\hskip.2truecm}}\hskip-.3truecm}
\def\reddot{{\color{red}{\hskip-.0truecm\rule[-1mm]{4mm}{4mm}\hskip.2truecm}}\hskip-.3truecm}
\def\tdot{{\color{green}{\hskip-.0truecm\rule[-.5mm]{3mm}{3mm}\hskip.2truecm}}\hskip-.1truecm}
\def\gdot{\greendot}
\def\bdot{\bluedot}
\def\ydot{\cyandot}
\def\rdot{\cyandot}
\def\fractext#1#2{{#1}/{#2}}
\def\ii{\hat\imath}
\def\fei#1{\textcolor{blue}{#1}}
\def\vlad#1{\textcolor{cyan}{#1}}
\def\igor#1{\text{{\textcolor{colorqqqq}{\bf #1}}}}
\def\igorf#1{\footnote{\text{{\textcolor{colorqqqq}{#1}}}}}
\def\Omf{\Omega_{\text f}}
\def\Ome{\Omega_{\text e}}
\def\Omb{\Omega_{\text b}}
\def\Gaf{\Gamma_{\text f}}
\def\Gae{\Gamma_{\text e}}
\def\Gab{\Gamma_{\text b}}
\def\Gac{\Gamma_{\text c}}
\def\Nf{N^{\text f}}
\def\Ne{N^{\text e}}

\newcommand{\p}{\partial}
\renewcommand{\d}{\mathrm{d}}
\newcommand{\UE}{U^{\rm E}}
\newcommand{\PE}{P^{\rm E}}
\newcommand{\KP}{K_{\rm P}}
\newcommand{\uNS}{u^{\rm NS}}
\newcommand{\vNS}{v^{\rm NS}}
\newcommand{\pNS}{p^{\rm NS}}
\newcommand{\omegaNS}{\omega^{\rm NS}}
\newcommand{\uE}{u^{\rm E}}
\newcommand{\vE}{v^{\rm E}}
\newcommand{\pE}{p^{\rm E}}
\newcommand{\omegaE}{\omega^{\rm E}}
\newcommand{\ua}{u_{\rm   a}}
\newcommand{\va}{v_{\rm   a}}
\newcommand{\omegaa}{\omega_{\rm   a}}
\newcommand{\ue}{u_{\rm   e}}
\newcommand{\ve}{v_{\rm   e}}
\newcommand{\omegae}{\omega_{\rm e}}
\newcommand{\omegaeic}{\omega_{{\rm e}0}}
\newcommand{\ueic}{u_{{\rm   e}0}}
\newcommand{\veic}{v_{{\rm   e}0}}
\newcommand{\up}{u^{\rm P}}
\newcommand{\vp}{v^{\rm P}}
\newcommand{\tup}{{\tilde u}^{\rm P}}
\newcommand{\bvp}{{\bar v}^{\rm P}}
\newcommand{\omegap}{\omega^{\rm P}}
\newcommand{\tomegap}{\tilde \omega^{\rm P}}
\newcommand{\eps}{\varepsilon}  
\newcommand{\eqnb}{\begin{equation}}
\newcommand{\eqne}{\end{equation}}
  
\renewcommand{\up}{u^{\rm P}}
\renewcommand{\vp}{v^{\rm P}}
\renewcommand{\omegap}{\Omega^{\rm P}}
\renewcommand{\tomegap}{\omega^{\rm P}}



\newcommand{\incfig}[2][\columnwidth]{%
  \def\svgwidth{#1}%
  \ifnum\figures=1
    \import{./figures/}{#2.pdf_tex}%
  \fi
}

\begin{abstract}
We prove a~priori estimates for a system of partial differential equations modeling the interaction between an elastic body and an incompressible fluid in a 3D curved domain, in two configurations: an elastic body which is attached to a fixed inner body, and an elastic body which is fully immersed in the fluid.
The fluid is governed by the incompressible Navier-Stokes equations,
the elastic body is described by a damped wave equation, and the interaction takes place along a free interface whose initial domain is curved.
We show that the conservation of the volume of the elastic body provides control of the average of the pressure function up to a term which is quadratic in the gradient of the displacement, and hence allows global existence and exponential decay of smooth solutions for small data, with no stabilization other than the damping in the wave equation.
In the immersed case, the displacement converges exponentially fast to a constant vector.
\end{abstract}

\maketitle

\setcounter{tocdepth}{2}
\section{Introduction}
We consider a model of a viscous incompressible fluid governed by the Navier-Stokes equations,
  \begin{align*}
   u_t
   -\Delta u
   + (u \cdot \nabla) u
   + \nabla p
   &=
   0
   ,
   \\
   \div u
   &=
   0
   ,
    \end{align*}
interacting with an elastic body described by a damped wave equation,
  \begin{equation}
   w_{tt}
   -\Delta w
   + \mu  w_t
   =
   0
   ,
   \label{EQ0ab}
  \end{equation}
where $\mu>0$.
The fluid and the elastic body are enclosed in a rigid container with a smooth curved boundary, and the interaction takes place along a free interface.
We address two configurations: the \emph{fixed} elastic body, which is attached to a fixed inner body along whose boundary the displacement $w$ vanishes, and the \emph{immersed} elastic body, which is fully surrounded by the fluid and is not attached to anything; see Figure~\ref{F1}.
In both cases, we provide a~priori estimates for small initial data and show that the energy of the system decays exponentially in time, with no stabilization mechanism other than the damping term in~\eqref{EQ0ab}.

Such a system, in the case of the flat domain $\TT^2 \times (0,2)$, was previously considered in~\cite{KO}, where the authors identified two quantities of the system,
\eqnb\label{two_suspects}
\int_{\Gac} w \quad \text{ and } \quad \int_{\Gac} q,
\eqne
whose exponential decay in time cannot be guaranteed.  Here, $\Gac$ denotes the common interface between the fluid and the elastic body, and $q$ stands for the Lagrangian pressure. The main conundrum of this setting is the lack of control on the lowest order terms for the pressure and the elastic displacement.
Indeed, with no further stabilization conditions in the problem, lowest order control on either term requires control of the other, making the argument circular.
In~\cite{KO}, this issue was bypassed by an appropriate modification of the state variables and by omitting the lowest level energy estimate, an approach which is strictly limited to the flat domain. In~\cite{IKO}, the case of a general curved domain was resolved under the additional assumption that the fluid contains a vacuum bubble, whose free-surface condition transfers the control of the pressure to the gradient of the velocity.\\

The main purpose of this paper is to show that the vacuum bubble is not needed, for both the fixed and the immersed elastic body in a general curved domain. The new ingredient, which is in fact the only new method compared to~\cite{IKO}, is the use of the \emph{conservation of volume}. Namely, since the fluid is incompressible and the container is rigid, the volume occupied by the elastic body is preserved, i.e.,
  \begin{equation}
   \int_{\Ome} \det (I + \nabla w)
   =
   |\Ome|
   ,
   \label{EQ0vol}
  \end{equation}
where $\Ome$ denotes the reference configuration of the elastic body. Expanding the determinant, we obtain that the integral of $\div w$ over $\Ome$ is \emph{quadratic} in~$\nabla w$ (see Lemma~\ref{L03} below). On the other hand, testing the continuity of the stresses on $\Gac$ with a suitable vector field expresses the average of the pressure in terms of the velocity, the gradient of the pressure, the time derivatives of the displacement, and the integral of~$\div w$. Combining these two facts, we obtain
  \begin{equation}
   \|q\|_{L^2}
   \les
   \|v\|_{H^2}
   + \|\nabla q\|_{L^2}
   + \|w_t\|_{L^2}
   + \|w_{tt}\|_{L^2}
   + \|\nabla w\|_{L^2}^2
   \label{EQ0q}
  \end{equation}
(see \eqref{EQ35a} below), which replaces the Poincar\'e-type inequality for the pressure obtained in~\cite{IKO} from the vacuum bubble. The fact that the displacement enters \eqref{EQ0q} quadratically is essential, as it breaks the circular dependence between the pressure and the displacement described above; see Remark~\ref{Rem1}.\\

With \eqref{EQ0q} at hand, we follow the strategy of~\cite{IKO}, which is based on weighted energy estimates for the tangential and time derivatives of the solution, combined with an ODE-type lemma. In the immersed case, however, the lack of a boundary condition for $w$ leads to an additional difficulty: The Poincar\'e inequality for the displacement is not available, and thus neither the energy nor the dissipation controls~$\|w\|_{L^2}$. Consequently, the total energy only involves the gradients of the derivatives of $w$ (see \eqref{EQ15} below), the elliptic estimates are performed for $w - \bar w$, where $\bar w$ denotes the average of $w$ over $\Ome$, and the test function in the equipartition estimate is modified by subtracting the average (see~\eqref{EQ84}). Moreover, the $L^2$ norms of the time derivatives of $w$ are controlled at different energy levels than their gradients, which affects the inter-dependencies between the energy levels. Nevertheless, we show that the same weights as in~\cite{IKO} can be used. As a byproduct, we obtain that, in the immersed case, the displacement converges exponentially fast to a constant vector, i.e., the elastic body asymptotically returns to a translate of its reference configuration.\\

This result lies within the broader context of fluid-structure interaction.
The first treatment of the problem coupling the incompressible Navier-Stokes equations with an elastic solid was conducted by Coutand and Shkoller~\cite{CS1,CS2}, who established local-in-time existence of smooth solutions.
Further results on local well-posedness for the incompressible case were obtained in~\cite{IKLT1,KLT,KT1,KT2,RV},
while for related results, see~\cite{ALT,AT,B,BGLT1,BGLT2,BGT,BZ,DEGL,DGHL,GGCC,MC1,MC2}.
The case of compressible flows has also been examined; see~\cite{BG1,BG2,KT3}.
Global well-posedness for small data was first addressed in~\cite{IKLT2}, where the authors included interior damping of the form $\alpha w_t + \beta w$ in the wave equation as well as damping along the common boundary of the fluid and the elastic body, and then in~\cite{IKLT3}, with only interior damping.
The case $\beta = 0$ was studied in~\cite{KO} with a flat initial domain (see also~\cite{C}), and in~\cite{IKO} with a curved domain containing a vacuum bubble.\\

The paper is organized as follows. In Section~\ref{sec_model} we introduce the two models and state the main results, Theorems~\ref{T01} and~\ref{T02}. Section~\ref{sec_prelim} contains the elliptic estimates, including the pressure estimate~\eqref{EQ0q}. In Section~\ref{sec_combined} we derive the combined energy estimates for each energy level, and in Section~\ref{sec_total} we combine them into the total energy estimate. Finally, in Section~\ref{sec_ode} we recall an ODE-type lemma from~\cite{IKO} and conclude the proof.

\section{The models}\label{sec_model}

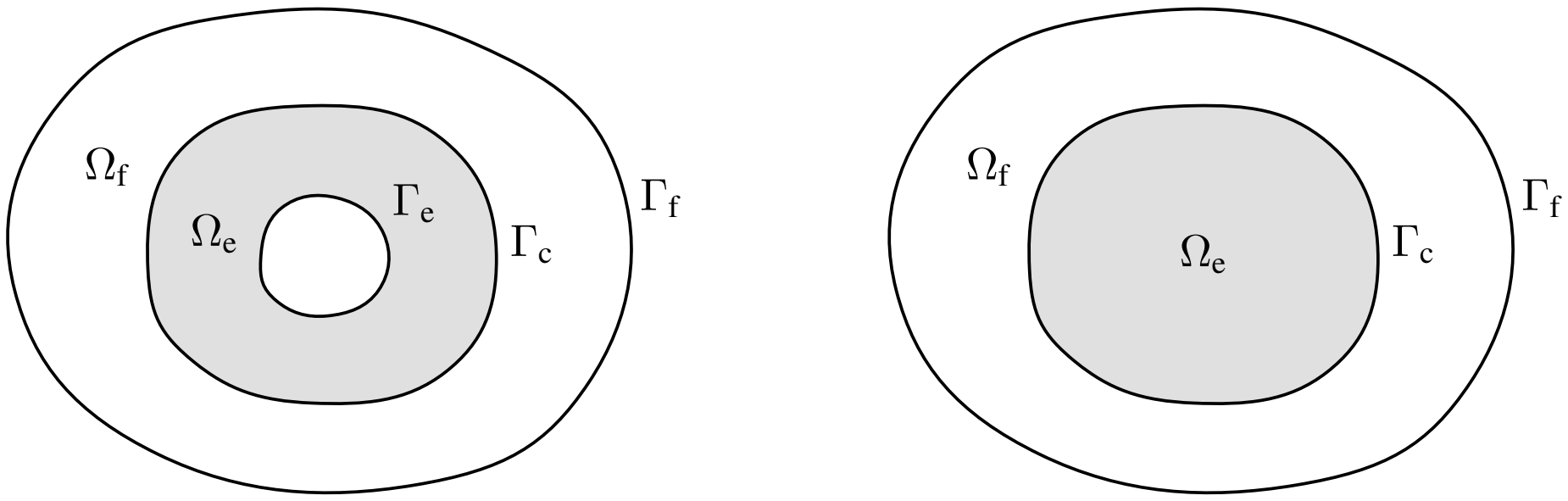
\begin{figure}[ht]
    \centering
    \begin{tikzpicture}[scale=0.8, line width=0.7pt]
      \begin{scope}
        \draw plot[smooth cycle, tension=0.75] coordinates
          {(-3.0,-0.3) (-2.5,1.6) (-0.7,2.4) (1.5,2.1) (2.9,0.8) (2.6,-1.2) (0.9,-2.2) (-1.6,-1.9)};
        \draw[fill=black!12] plot[smooth cycle, tension=0.75] coordinates
          {(-1.7,-0.1) (-1.35,1.1) (-0.1,1.5) (1.2,1.15) (1.7,0.0) (1.2,-1.1) (-0.1,-1.4) (-1.25,-1.0)};
        \draw[fill=white] plot[smooth cycle, tension=0.75] coordinates
          {(-0.6,0.0) (-0.4,0.5) (0.15,0.6) (0.6,0.25) (0.55,-0.3) (0.05,-0.55) (-0.45,-0.4)};
        \node at (-2.1,0.9) {$\Omf$};
        \node at (-1.05,0.25) {$\Ome$};
        \node at (0.9,0.55) {$\Gae$};
        \node at (2.05,0.15) {$\Gac$};
        \node at (3.3,0.6) {$\Gaf$};
        \node at (0,-2.9) {\small (a) Fixed elastic body};
      \end{scope}
      \begin{scope}[xshift=8.6cm]
        \draw plot[smooth cycle, tension=0.75] coordinates
          {(-3.0,-0.3) (-2.5,1.6) (-0.7,2.4) (1.5,2.1) (2.9,0.8) (2.6,-1.2) (0.9,-2.2) (-1.6,-1.9)};
        \draw[fill=black!12] plot[smooth cycle, tension=0.75] coordinates
          {(-1.7,-0.1) (-1.35,1.1) (-0.1,1.5) (1.2,1.15) (1.7,0.0) (1.2,-1.1) (-0.1,-1.4) (-1.25,-1.0)};
        \node at (-2.1,0.9) {$\Omf$};
        \node at (0.0,0.05) {$\Ome$};
        \node at (2.05,0.15) {$\Gac$};
        \node at (3.3,0.6) {$\Gaf$};
        \node at (0,-2.9) {\small (b) Immersed elastic body};
      \end{scope}
    \end{tikzpicture}
    \caption{The sketch of the two models at time $t=0$.}
    \label{F1}
  \end{figure}

We consider two models of an elastic body $\Ome(t)$ interacting with a viscous incompressible fluid in~$\Omf(t)$. In both models, the fluid and the elastic body are enclosed by a rigid boundary $\Gaf$, and $\Gac(t)$ denotes the common boundary of the fluid and the elastic body, so that
  \[
   \partial \Omf(t)
   = \Gaf \cup \Gac(t)
   .
   \]
We assume all boundaries are smooth and define $\Ome(0) = \Ome$, $\Omf(0) = \Omf$ and similarly for~$\Gac$; we also assume that $\Ome$ and $\Omf$ are connected.
The two models are different in the following way:
\begin{enumerate}[label=(\roman*)]
 \item \emph{Fixed elastic body.} The elastic body is attached to a fixed inner body with the boundary~$\Gae$, i.e.,
  \[
   \partial \Ome(t)
   = \Gac(t) \cup \Gae
   .
   \]
 \item \emph{Immersed elastic body.} The elastic body is surrounded by the fluid, i.e.,
  \[
   \partial \Ome(t)
   = \Gac(t)
   ,
   \]
 and there is no fixed inner body.
\end{enumerate}
See Figure~\ref{F1} for a sketch.

\noindent
Note that, in the case of the fixed elastic body, $\Ome$ does not include the white region inside the surface~$\Gae$.

In both models, the elastic body in $\Ome(t)$ is described by a displacement function $w(x,t) = \eta(x,t) - x$ where $\eta$ denotes the Lagrangian mapping of a particle at $x \in \Ome$.
The displacement $w$ is determined by  \eqref{EQ0ab}, that is
  \begin{equation}
   w_{tt}
   - \Delta w
   +  \mu w_t
   = 0
   \inon{in $\Ome \times (0,T)$}
   ,
   \label{EQ01}
  \end{equation}
where $\mu>0$.
In the case of the fixed elastic body, we also assume zero displacement on $\Gae$,
  \begin{equation}
   w(x,t)
   = 0
    \comma x\in\Gae
    \commaone t \in (0,T)
   ,
   \label{EQ02e}
  \end{equation}
representing $\Gae$ as the place where the elastic body is attached, while in the case of the immersed elastic body there is no fixed inner body along whose boundary $w$ vanishes, and no boundary condition other than the ones on $\Gac$, described below, is imposed on~$w$.

In $\Omf(t)$, the fluid is governed by the incompressible Navier-Stokes equations
  \[
   \begin{split}
    u_t
    - \Delta u
    + (u \cdot \nabla)u
    + \nabla p
    &= 0
    ,
    \\
    \div u
    &= 0
    \inon{in $\Omf(t)$.}
   \end{split}
  \]
In order to reformulate the fluid equations in the Lagrangian coordinates, we note that, in the fluid domain, the Lagrangian mapping $\eta(\cdot, t)$ is defined as a solution to
  \[
   \begin{split}
    \eta_t(x,t)
    &=
    v(x,t)
    ,
    \\
    \eta(x,0)
    &=
    x
   \end{split}
   \]
for $x \in \Omf$ and $t  > 0$, where $v$, representing the Lagrangian velocity, is defined as
  \[
   v(x,t)
   =
   u(\eta(x,t), t)
   .
   \]
We define the Lagrangian pressure as $q(x,t) = p(\eta(x,t), t)$. Under the new coordinates, the Navier-Stokes equations take the form
  \begin{align}
   \begin{split}
    \partial_t v_i
    - \partial_j (a_{j \ell} a_{k \ell} \partial_k v_i)
    + \partial_k (a_{k i} q)
    &= 0
    \comma i = 1,2,3,
    \\
    a_{k i} \partial_k v_i
    &= 0
   \end{split}
   \label{EQ06}
  \end{align}
in $\Omf \times (0,T)$, where $a \coloneqq (\nabla \eta)^{-1}$.  Here, and throughout the paper, we use the summation convention over repeated indices.
Also note that,   by  the  incompressibility of the fluid, we have $\det \nabla \eta = 1$, and thus $a$ is the transpose of the cofactor matrix of~$\nabla \eta $. To be precise,
  \begin{equation}
   a_{i j}
   =
   \frac{1}{2} \eps_{i m n} \eps_{j k\ell} \partial_m \eta_k \partial_n \eta_\ell
   ,
   \label{EQ19}
  \end{equation}
  where $\eps_{imn}$ denotes the standard Levi-Civita symbol, i.e., it equals $1 $ if $(i,m,n)$ is an even permutation of $(1,2,3)$, $-1$ if it is an odd permutation, and  $0$ if any two indices between $i,m,n$ are equal. In particular, \eqref{EQ19} can be used to show  the Piola identity
  \begin{equation}
   \partial_i a_{ij}
   = 0
    \comma j=1,2,3
   .
   \label{EQ07}
  \end{equation}

The fluid and the elastic body interact along the common boundary~$\Gac(t)$, which is the image of $\Gac$ under the Lagrangian mapping of both the fluid and the elastic body. This means that the Lagrangian mapping is continuous across $\Gac$, i.e.,
  \begin{equation}
   \eta(x,t)
   =
   x + w(x,t)
   \comma x \in \Gac
   \commaone t \in [0,T)
   .
   \label{EQ08a}
  \end{equation}
Since $\eta(x,0) = x$ in the fluid domain, the condition \eqref{EQ08a} is equivalent to the compatibility condition
$w(\cdot,0) = 0$ on~$\Gac$
for the initial displacement together with the continuity of velocities on the common boundary,
  \begin{equation}
   w_t
   =
   v
   \inon{ on $\Gac \times (0,T)$. }
   \label{EQ08}
  \end{equation}
We also assume continuity of the normal components of the stresses between the elastic body and the fluid,
  \begin{equation}
    - a_{j i}q \Ne_j
    + a_{j \ell} a_{k \ell} \partial_k v_i \Ne_j
    =
    \partial_j w_i \Ne_j
   \inon{on $\Gac \times (0,T)$}
   \comma i =1,2,3,
   \label{EQ09}
  \end{equation}
where  $\Ne$  denotes the time-independent outward normal vector with respect to~$\Ome$. Finally, we also assume the no-slip boundary condition,
  \begin{equation}
   v = 0
   \inon{on $\Gaf \times (0,T)$}
   .
   \label{EQ11}
  \end{equation}
We note that, unlike in~\cite{IKO}, where only the differentiated condition \eqref{EQ08} was needed, the condition \eqref{EQ08a} plays an important role in this paper: Together with the incompressibility and the no-slip condition~\eqref{EQ11}, it implies that the volume of the elastic body is conserved (see Lemma~\ref{L03} below). This condition cannot be omitted. For instance, in the case of the immersed elastic body, the functions $v = 0$, $q = -r$, and $w(x) = r x$, with $\eta(x,t) = x$ and $a = I$, satisfy \eqref{EQ01}, \eqref{EQ06}, and \eqref{EQ08}--\eqref{EQ11} for every $r \in \RR$, i.e., they form a stationary solution of the system without~\eqref{EQ08a}, which does not decay.

First, we state the a~priori result for the model with the fixed elastic body.
\begin{theorem}[Fixed elastic body]
\label{T01}
Let $(v,w,q,\eta,a)$ be a smooth solution to the system \eqref{EQ01}--\eqref{EQ11} on some time interval $[0,T)$, and set
  \begin{equation}
   \mathcal{Y}(t)
   =
   \|v\|_{H^3}^2
   + \|v_t\|_{H^2}^2
   + \|v_{tt}\|_{L^2}^2
   + \|w\|_{H^3}^2
   + \|w_t\|_{H^2}^2
   + \|w_{tt}\|_{H^1}^2
   + \|w_{ttt}\|_{L^2}^2
   .
   \llabel{EQ12}
  \end{equation}
Then there exist $C \geq 1$ and $\eps > 0$, independent of $T$, such that if $\mathcal{Y}(0) \leq \eps$, then
  \begin{equation}
   \mathcal{Y}(t)
   \leq
   C \eps \ee^{-t/C}
   \llabel{EQ13}
  \end{equation}
for $t \in [0,T)$.
\end{theorem}
Theorem~\ref{T01} resolves the main challenge of the previous works~\cite{KO,IKO}, i.e., it provides the control of the two quantities~\eqref{two_suspects} in a general curved domain, without any modification of the state variables and without any additional stabilizing mechanism such as the vacuum bubble.

Next, we state the result for the model with the immersed elastic body. Recall that
  \begin{equation}
   \bar w
   =
   \frac{1}{|\Ome|} \int_{\Ome} w
   \llabel{EQ12a}
  \end{equation}
denotes the average of the displacement over~$\Ome$.
\begin{theorem}[Immersed elastic body]
\label{T02}
Let $(v,w,q,\eta,a)$ be a smooth solution to the system \eqref{EQ01}, \eqref{EQ06}--\eqref{EQ11} on some time interval $[0,T)$, and set
  \begin{equation}
   \mathcal{Y}(t)
   =
   \|v\|_{H^3}^2
   + \|v_t\|_{H^2}^2
   + \|v_{tt}\|_{L^2}^2
   + \|w - \bar w\|_{H^3}^2
   + \|w_t\|_{H^2}^2
   + \|w_{tt}\|_{H^1}^2
   + \|w_{ttt}\|_{L^2}^2
   .
   \label{EQ12b}
  \end{equation}
Then there exist $C \geq 1$ and $\eps > 0$, independent of $T$, such that if $\mathcal{Y}(0) \leq \eps$, then
  \begin{equation}
   \mathcal{Y}(t)
   \leq
   C \eps \ee^{-t/C}
   \label{EQ13b}
  \end{equation}
for $t \in [0,T)$. Moreover, if $T = \infty$, then there exists a constant vector $w_\infty \in \RR^3$ such that
  \begin{equation}
   \|w(t) - w_\infty\|_{H^3}
   \leq
   C \mathcal{Y}(0)^{1/2} \ee^{-t/2C}
   \label{EQ13c}
  \end{equation}
for $t \geq 0$.
\end{theorem}
The main difference between the two systems is the absence of the lowest order norm $\|w\|_{L^2}$ in the energy and in the dissipation in the case of the immersed elastic body. In the case of the fixed elastic body, this norm is supplied by the Poincar\'e inequality, which is available due to~\eqref{EQ02e}. Our proof of Theorem~\ref{T02} bypasses the need for this norm, and it uses the conservation of volume to control the pressure. Since the same proof, with only minor changes, also applies to the fixed elastic body (in which case several steps become simpler), we only prove Theorem~\ref{T02}, and we point out the necessary modifications for Theorem~\ref{T01} in Remark~\ref{R02}.

\begin{remark}
\label{R01}
Perhaps surprisingly, the model with the immersed elastic body is not entirely physically accurate, in the sense that it does not allow for a nontrivial rotational displacement of the elastic body. Indeed, a rigid motion of the body corresponds to the displacement $w(x) = b + (R - I)(x - x_0)$, where $b, x_0 \in \RR^3$ and where $R$ is a rotation matrix, in which case $\nabla w = R - I$. While a translation (i.e., $R = I$) does not contribute to the elastic energy $\frac12 \|\nabla w\|_{L^2}^2$ associated with~\eqref{EQ01}, a rotation does, since
$\frac12 \|\nabla w\|_{L^2}^2 = \frac12 |\Ome| \, |R - I|^2 > 0$ for $R \neq I$. Thus, unlike in a frame-indifferent model of elasticity, a rotated configuration of the body is not at rest, and the body is driven back to its original orientation. In fact, Theorem~\ref{T02} shows that every rotational displacement returns to zero: By \eqref{EQ12b}--\eqref{EQ13b}, we have
  \begin{equation}
   \|\nabla w(t)\|_{H^2}
   \leq
   \|w(t) - \bar w(t)\|_{H^3}
   \leq
   (C \eps)^{1/2} \ee^{-t/2C}
   ,
   \llabel{EQ13d}
  \end{equation}
so that the gradient of the displacement, and in particular its antisymmetric part, which represents the infinitesimal rotation of the body, decays exponentially. Consequently, by~\eqref{EQ13c}, the Lagrangian mapping $x + w(x,t)$ of the elastic body converges to the translation $x + w_\infty$ as $t \to \infty$.
\end{remark}

The rest of the paper is devoted to the proof of Theorem~\ref{T02}. Thus, from here on, $\partial\Ome = \Gac$ and $\partial \Omf = \Gaf \cup \Gac$.

\section{Preliminaries}
\label{sec_prelim}
We will use the short-hand notation
\[
\| \cdot \| \coloneqq \| \cdot \|_{L^2 },\quad \| \cdot \|_k \coloneqq \| \cdot \|_{H^k} \quad \text{ for }k\geq 1,
\]
where the norms on the right-hand sides are taken on either $\Ome$ or $\Omf$, depending on the context, i.e., depending on whether the norm concerns $v$ or~$w$. For a function $f$ defined on $\Ome$, we denote by
  \begin{equation}
   \bar f
   \coloneqq
   \frac{1}{|\Ome|} \int_{\Ome} f
   \llabel{EQ02}
  \end{equation}
its average over~$\Ome$; if $f$ depends on time, then $\bar f(t)$ stands for the average of~$f(\cdot,t)$. Since $\Ome$ is connected, we have the Poincar\'e inequality
  \begin{equation}
   \|f - \bar f\|
   \les
   \|\nabla f\|
   .
   \label{EQ03}
  \end{equation}

Next, we introduce the tangential operators. The operator $T$ denotes any one from a family of smooth vector fields $\{T_1,T_2,T_3\}$ which are defined globally on $\overline{\Omf \cup \Ome}$ and tangential to the boundaries $\Gaf$ and~$\Gac$, see~\cite[Theorem~3.1]{JKL} or~\cite{K}.
They are of the form
  \begin{equation}
   T_j
   =
   \sum_{i=1}^3 b_{ij}(x) \partial_i
   \comma
   j=1,2,3
   ,
   \label{EQ15a}
  \end{equation}
where the coefficients $b_{ij}$ are smooth time-independent functions such that $b_{ij}N_i = 0$ on $\Gaf \cup \Gac$, and such that $T_1,T_2,T_3$ span the tangent space at any point $x$ on the boundary.
By $T^2$ we mean any combination $T_{i_1}T_{i_2}$ where $i_1,i_2 \in \{1,2,3\}$.
As in~\cite{IKO}, we note that, compared to \cite[Theorem~3.1]{JKL}, our family is not analytic; however, it satisfies all the properties needed for the purposes of this paper.
Since the coefficients $b_{ij}$ are smooth, we have
  \begin{equation}
   \|T f\|
   \les
   \|\nabla f\|
   \andand
   \|T^2 f\|
   \les
   \|\nabla T f\|
   ,
   \label{EQ04}
  \end{equation}
and, since the vector fields $T_1, T_2, T_3$ are tangential to $\Gac$ and span its tangent space,
  \begin{equation}
   \|f\|_{H^{s+1}(\Gac)}
   \les
   \|f\|_{H^{s}(\Gac)}
   + \|Tf\|_{H^{s}(\Gac)}
   \comma s \in \{1/2, 3/2\}
   ,
   \label{EQ05}
  \end{equation}
as well as
  \begin{equation}
   \|f\|_{H^{5/2}(\Gac)}
   \les
   \|f\|_{H^{1/2}(\Gac)}
   + \|T^2f\|_{H^{1/2}(\Gac)}
   .
   \label{EQ05a}
  \end{equation}
Here, and throughout the paper, a norm of $Tf$ stands for the sum of the norms of $T_j f$ over $j \in \{1,2,3\}$, and similarly for $T^2 f$. We also recall that the tangential operators commute with the restriction to the boundary.

Denote by
  \begin{align}
   \begin{split}
    X (t)
    &\coloneqq \sum_{S \in \{\id ,T,\partial_t, T\partial_t, T^2, \partial_{tt}\}}
    (
      \|Sv\|^2
      + \|Sw_t\|^2
      + \|\nabla Sw\|^2
    )
   \end{split}
   \label{EQ15}
  \end{align}
the \emph{unweighted total energy} of the fluid-structure system and by
\[
g(t) \coloneqq \sup_{[0,t]} X^{1/2} + \int_0^t X^{1/2}
\]
 the \emph{total accumulation} of $X^{1/2}$ until time $t>0$. In what follows, we abbreviate the sum over all the operators $S$ as
\[
\sum_{S } \coloneqq \sum_{S \in \{ \id , T,\partial_t, T\partial_t, T^2, \partial_{tt}\}},
\]
a convention we apply throughout the paper.\\

We emphasize that, unlike in~\cite{IKO}, the energy \eqref{EQ15} does not contain the $L^2$ norms of $Sw$, but only the gradients~$\nabla Sw$. In particular, $X$ does not control~$\|w\|$. On the other hand, it does control $\|w_t\|$, $\|w_{tt}\|$, and $\|w_{ttt}\|$ through the terms $\|Sw_t\|$ with $S = \id$, $S = \partial_t$, and $S = \partial_{tt}$, respectively, while $\|\nabla w_t\|$ and $\|\nabla w_{tt}\|$ are controlled through the terms $\|\nabla Sw\|$ with $S = \partial_t$ and $S = \partial_{tt}$.\\

In this section, we prove the following lemma.

\begin{lemma}
\label{L02} Suppose that $(v,w,q,\eta,a)$ is a smooth solution of the fluid-structure interaction system~\eqref{EQ01}, \eqref{EQ06}--\eqref{EQ11}.   There exists $C>0$ such that, for all sufficiently small $\gamma >0$,
 \eqnb
   \|v\|_{3}^2
   + \|q\|_{2}^2
   + \|v_t\|_{2}^2
   + \|v_{tt}\|^2
   + \|q_t\|_{1}^2
   + \|w - \bar w\|_{3}^2
   + \|w_t\|_{2}^2
   + \|w_{tt}\|_{1}^2
   + \|w_{ttt}\|^2
   \leq  C\,
   X
   \label{EQ14}
  \eqne
for all $t>0$ such that  $g(t) \leq \gamma$.
\end{lemma}
Before proving the lemma, we provide some important estimates on the Lagrangian map~$\eta$.
First, note that $\eta_t = v$, so that
  \[
   \eta(x,t)
   =
   \eta(x,0)
   +\int_0^t \eta_t(x,s)\, \d s
   =
   x
   + \int_0^t v(x,s) \, \d s
   \]
for $x \in \Omf$.
 Using the representation \eqref{EQ19} of $a$, we  have the following statements, the proofs of which are straightforward and can be found in~\cite[Section~2.1]{KO}.
\begin{proposition}
\label{P01}
We have
  \[
   \|I - \nabla \eta\|_{2}
   + \|D^2 \eta\|_{1}
   \les
   \|v\|_{L^1((0,t); H^3)}
   \]
and
  \begin{align}
   \|a_t\|_{2}
   &\les
   \|v\|_{L^\infty ((0,t); H^3)} \left( 1 + \|v\|_{L^1((0,t); H^3)}\right),
   \label{EQ20}
   \\
   \|a_{tt}\|_{1}
   &\les
   \|\nabla \eta\|_{2} \|v_t\|_{2}
   + \|v\|_{3}^2
   .
   \label{EQ21}
  \end{align}
Moreover,
  \begin{equation}
   \|I - a\|_{2}
   \les
   \|v\|_{L^1((0,t); H^3)} \left( 1 + \|v\|_{L^1((0,t); H^3)}\right).
   \label{EQ25}
  \end{equation}
\end{proposition}
In particular, once Lemma~\ref{L02} is established, Proposition~\ref{P01} and \eqref{EQ14} imply that, for all $t>0$ such that $g(t) \leq \gamma$,
\eqnb\label{i-a}
\| I-a \|_2, \| I - \nabla \eta \|_2 \les  g,
\eqne
  \begin{align}
   \begin{split}
    \|\partial_t ((I-a)q)\|_{1}
    &\les
    \|a_t\|_{2} \|q\|_{2}
    + \|I-a\|_{2} \|q_t\|_{1}
    \les
    gX^{1/2}
    ,
    \\
    \|\partial_t ((I-aa^T)\nabla v)\|_{1}
    &\les
    \|a_t\|_{2}\|a\|_{2} \|v\|_{3}
    + \|I-aa^T\|_{2}\|v_t\|_{2}
    \les
    gX^{1/2}
    ,\\
    \|a_t\|_{2}, \|I-aa^T\|_{2} &\les g
    ,
    \qquad
    \|a_{tt}\|_{1} \les X^{1/2}
   \end{split}
   \label{EQ102a}
  \end{align}
and
  \begin{align}
   \begin{split}
    \|\partial_t((I-a)\nabla v)\|_{1}
    &\les
    \|a_t\|_{2} \|v\|_{3}
    + \|I-a\|_{2}\|v_t\|_{2}
    \les
    X + g X^{1/2}
    ,
    \\
    \|\partial_{tt}((I-a)\nabla v)\|
    &\les
    \|I-a\|_{2}\|\nabla v_{tt}\|
    + \|a_t\|_{2}\|v_t\|_{1}
    + \|a_{tt}\|\,\|v\|_{3}
    \\&\les
    g\|\nabla v_{tt}\|
    + X
    .
   \end{split}
   \label{EQ102b}
  \end{align}
The bounds \eqref{i-a}--\eqref{EQ102b} are used in Sections~\ref{sec_combined} and~\ref{sec_total} below.

Next, we state the standard $H^2$ and $H^3$ estimates for the Stokes system.

\begin{lemma}
\label{L04}
Let $(u,p)$ be a solution of the problem
  \[
   \begin{split}
    -\Delta u + \nabla p
    &=
    f
    \inon{in $\Omf$, }
    \\
    \nabla \cdot u
    &=
    k
    \inon{in $\Omf$,}
    \\
    u
    &=
    h_1
    \inon{on  $\Gaf$,}
    \\
    N_j \partial_j u   -  Np
    &=
    h_2
    \inon{on $\Gac$,}
   \end{split}
   \]
  where $N$ is the unit outward normal vector. Then,
  \begin{equation}
   \|u\|_{2}
   + \|p\|_{1}
   \les
   \|f\|
   + \|k\|_{1}
   + \|h_1\|_{H^{3/2}(\Gaf)}
   + \|h_2\|_{H^{1/2}(\Gac)}
   .
   \label{EQ30c}
  \end{equation}
If the boundary condition on $\Gac$ is replaced by $u = r$,  then we have
  \begin{equation}
   \|u\|_{2}
   + \|\nabla p\|
   \les
   \|f\|
   + \|k\|_{1}
   + \|h_1\|_{H^{3/2}(\Gaf)}
   + \|r\|_{H^{3/2}(\Gac)}
   \label{EQ30d}
  \end{equation}
and
  \begin{equation}
   \|u\|_{3}
   + \|\nabla p\|_{1}
   \les
   \|f\|_{1}
   + \|k\|_{2}
   + \|h_1\|_{H^{5/2}(\Gaf)}
   + \|r\|_{H^{5/2}(\Gac)}
   .
   \label{EQ30e}
  \end{equation}
\end{lemma}
\noindent

For a proof of \eqref{EQ30c}, see~\cite[Proposition~4.2]{LT} and also~\cite{G,GS,S}, while \eqref{EQ30d} and \eqref{EQ30e} are the classical regularity estimates for the Stokes system with the Dirichlet boundary condition, see~\cite[Chapter~I, Section~2]{Te}. It is important to note that, in the Dirichlet case, the pressure is determined only up to an additive constant, and thus \eqref{EQ30d} and \eqref{EQ30e} only provide a control of the gradient of the pressure. In~\cite{IKO}, the average of the pressure was controlled using the boundary condition on the vacuum bubble. Here, we instead use the following consequence of the conservation of the volume of the elastic body.

\begin{lemma}
\label{L03}
Suppose that $(v,w,q,\eta,a)$ is a smooth solution of the fluid-structure interaction system~\eqref{EQ01}, \eqref{EQ06}--\eqref{EQ11} on $[0,T)$. Then
  \begin{equation}
   \int_{\Ome} \det (I + \nabla w)
   =
   |\Ome|
   \comma t \in [0,T)
   ,
   \label{EQ16}
  \end{equation}
and, consequently,
  \begin{equation}
   \int_{\Ome} \div w
   =
   - \int_{\Ome} \left(
     \frac12 \bigl( (\div w)^2 - \partial_j w_i \partial_i w_j \bigr)
     + \det \nabla w
     \right)
   \comma t \in [0,T)
   .
   \label{EQ17}
  \end{equation}
In particular,
  \begin{equation}
   \left| \int_{\Ome} \div w \right|
   \les
   (1 + \|\nabla w\|_{L^\infty}) \|\nabla w\|^2
   \andand
   \left| \int_{\Ome} \div w_t \right|
   \les
   (1 + \|\nabla w\|_{L^\infty}) \|\nabla w\| \, \|\nabla w_t\|
   .
   \label{EQ18}
  \end{equation}
\end{lemma}

\begin{proof}[Proof of Lemma~\ref{L03}]
Let $D \subset \RR^3$ be a bounded domain with a smooth boundary, let $\nu$ be the unit outward normal vector with respect to $D$, and let $\zeta \colon \overline{D} \to \RR^3$ be a smooth map. Denote by
  \begin{equation}
   b_{ij}
   \coloneqq
   \frac12 \eps_{imn} \eps_{jk\ell} \partial_k \zeta_m \partial_\ell \zeta_n
   \llabel{EQ16b}
  \end{equation}
the cofactor matrix of~$\nabla \zeta$. Then $\partial_j b_{ij} = 0$ and $b_{ij} \partial_j \zeta_i = 3 \det \nabla \zeta$, so that
  \begin{equation}
   \int_{D} \det \nabla \zeta
   =
   \frac13 \int_{D} \partial_j ( b_{ij} \zeta_i )
   =
   \frac13 \int_{\partial D} b_{ij} \nu_j \zeta_i \,\d\sigma
   .
   \label{EQ16a}
  \end{equation}
Moreover, since
$
   b_{ij} \nu_j
   =
   \frac12 \eps_{imn} \, \nu \cdot ( \nabla \zeta_m \times \nabla \zeta_n )
$,
the vector $(b_{ij}\nu_j)_{i=1}^3$ depends only on the tangential derivatives of $\zeta$ along~$\partial D$. Thus, the right-hand side of \eqref{EQ16a} is determined by the restriction of $\zeta$ to~$\partial D$.

We now apply \eqref{EQ16a} with $D = \Omf$ and $\zeta = \eta(\cdot,t)$. Since $\det \nabla \eta = 1$, the left-hand side equals~$|\Omf|$. Regarding the right-hand side, recall that $\partial \Omf = \Gaf \cup \Gac$, and note that $\eta(x,t) = x$ on $\Gaf$, by~\eqref{EQ11}, while $\eta(x,t) = x + w(x,t)$ on $\Gac$, by~\eqref{EQ08a}. Therefore, since the outward normal vector with respect to $\Omf$ equals $-\Ne$ on $\Gac$, we may use \eqref{EQ16a} twice more, first with $\zeta(x) = x$ on the domain $\Omega \coloneqq \Omf \cup \overline{\Ome}$ enclosed by $\Gaf$, and then with $\zeta = x + w$ on~$\Ome$, to obtain
  \begin{equation}
   |\Omf|
   =
   |\Omega|
   - \int_{\Ome} \det (I + \nabla w)
   .
   \llabel{EQ16c}
  \end{equation}
Since $|\Omega| = |\Omf| + |\Ome|$, the identity \eqref{EQ16} follows.

In order to obtain \eqref{EQ17}, we recall that
  \begin{equation}
   \det (I + F)
   =
   1
   + \Tr F
   + \frac12 \bigl( (\Tr F)^2 - \Tr (F^2) \bigr)
   + \det F
   \label{EQ17a}
  \end{equation}
for every $3\times 3$ matrix $F$, and we use this identity with $F = \nabla w$ in~\eqref{EQ16}. Finally, the first inequality in \eqref{EQ18} follows directly from \eqref{EQ17}, while the second is obtained by differentiating \eqref{EQ17} in time.
\end{proof}

We note that \eqref{EQ16} expresses the conservation of the total volume of the elastic body, which is due to the incompressibility of the fluid and the rigidity of the container; it does not assert a pointwise incompressibility of the elastic material.

We are now ready to prove Lemma~\ref{L02}.
\begin{proof}[Proof of Lemma~\ref{L02}]
 We will show that there exist $C,c\geq 10$ such that, if $\gamma > 0$ is sufficiently small, then
\begin{align}
   \begin{split}
    &\Big(
      \|v\|_{L^1((0,t);H^3)}
      + \|v\|_{L^\infty((0,t);H^3)}
      + \|\nabla q\|_{L^\infty((0,t);H^1)}
    \\&\indeq\indeq\indeq\indeq
      +\|v_t\|_{L^1((0,t);H^2)}
      + \|q_t\|_{L^1((0,t);H^1)}
    \Big)
    (1+ \|v\|_{L^1((0,t);H^3)})
    \leq  c \,
    \gamma
   \end{split}
   \label{EQ30z}
  \end{align}
and \eqref{EQ14} hold for all $t\in [0,T_\gamma ]$,  where
\[
T_\gamma \coloneqq \sup \{ t > 0 \colon g(t) \leq \gamma \}.
\]

\noindent\texttt{Step 1.} We show that there exists $C\geq 10$ with the following property: Given $c\geq 10$, if $\gamma $ is small enough, then, for each $T\in (0,T_\gamma ]$,  \eqref{EQ30z} on $[0,T]$ implies that \eqref{EQ14} also holds on $[0,T]$.\\

We note that the main point of this step is that $C$ does not depend on $c$ or~$\gamma$.\\

In order to verify this step, we start with the elliptic estimates for the elastic displacement $w$ in $H^2$ and~$H^3$, for which \eqref{EQ30z} is not needed. Since no boundary condition for $w$ is available, we estimate $w - \bar w$ instead of~$w$.
Recall from~\eqref{EQ01} that $w$ satisfies the equation
  \begin{equation}\label{EQ01copy}
   -\Delta (w - \bar w)
   =
   - \mu \, w_t
   - w_{tt}
   \inon{in $\Ome \times (0,T)$.}
  \end{equation}
Considering the $H^2$ Dirichlet estimate, with the Dirichlet datum given by the trace of $w - \bar w$ on~$\Gac$, we have
  \begin{equation}
   \|w - \bar w\|_{2}
   \les
   \|w_t\|
   + \|w_{tt}\|
   + \|w - \bar w\|_{H^{3/2}(\Gac)}
   \les
   \|w_t\|
   + \|w_{tt}\|
   + \|\nabla w\|
   + \|\nabla T w\|
   ,
   \label{EQ43}
  \end{equation}
where we used \eqref{EQ05} and the trace inequality, along with $T(w - \bar w) = Tw$, to get
  \begin{equation}
   \|w - \bar w\|_{H^{3/2}(\Gac)}
   \les
   \|w - \bar w\|_{1}
   + \|Tw\|_{1}
   \les
   \|\nabla w\|
   + \|Tw\|
   + \|\nabla Tw\|
   \les
   \|\nabla w\|
   + \|\nabla Tw\|
   ,
   \llabel{EQ43a}
  \end{equation}
by the Poincar\'e inequality~\eqref{EQ03} and~\eqref{EQ04}.
Additionally, using \eqref{EQ05a}, we get the following  $H^3$ estimate:
  \begin{equation}
   \|w - \bar w\|_{3}
   \les
   \|w_t\|_{1}
   + \|w_{tt}\|_{1}
   + \|w - \bar w\|_{H^{5/2}(\Gac)}
   \les
   \|w_t\|_{1}
   + \|w_{tt}\|_{1}
   + \|\nabla w\|
   + \|\nabla T w\|
   + \|\nabla T^2 w\|
   ,
   \llabel{EQ44a}
  \end{equation}
where we used $\|T^2 w\|_1 \les \|\nabla Tw\| + \|\nabla T^2 w\|$, by~\eqref{EQ04}. Since, by interpolation and~\eqref{EQ03},
  \begin{equation}
   \|\nabla Tw\|
   \les
   \|w - \bar w\|_{2}
   \les
   \|w - \bar w\|_{3}^{1/2} \|w - \bar w\|_{1}^{1/2}
   \les
   \|w - \bar w\|_{3}^{1/2} \|\nabla w\|^{1/2}
   ,
   \llabel{EQ44b}
  \end{equation}
we may absorb the term $\|\nabla Tw\|$, and we obtain
  \begin{equation}
   \|w - \bar w\|_{3}
   \les
   \|w_t\|
   + \|\nabla w_t\|
   + \|w_{tt}\|
   + \|\nabla w_{tt}\|
   + \|\nabla w\|
   + \|\nabla T^2 w\|
   .
   \label{EQ44}
  \end{equation}
Also, taking a time-derivative of~\eqref{EQ01copy} gives $-\Delta w_t = - \mu \, w_{tt} - w_{ttt}$, while $w_t = v$ on $\Gac$ by~\eqref{EQ08}.
The $H^2$ Dirichlet estimate then gives us
  \begin{equation}
   \|w_t\|_{2}
   \les
   \|w_{ttt}\|
   + \|w_{tt}\|
   + \|w_t\|_{H^{3/2}(\Gac)}
   \les
   \|w_{ttt}\|
   + \|w_{tt}\|
   + \|v\|_{2}
   .
   \label{EQ45}
  \end{equation}
Alternatively, estimating the trace of $w_t$ by \eqref{EQ05} and \eqref{EQ04}, the first inequality in \eqref{EQ45} gives
  \begin{equation}
   \|w_t\|_{2}
   \les
   \|w_{ttt}\|
   + \|w_{tt}\|
   + \|w_t\|
   + \|\nabla w_t\|
   + \|\nabla T w_t\|
   .
   \label{EQ45a}
  \end{equation}
From the inequality~\eqref{EQ44} and the definition \eqref{EQ15} of $X$, we see that
  \begin{equation}
   \|w - \bar w\|_{3}^2
   \les
   X
   ,
   \label{EQ46}
  \end{equation}
and thus, by the Sobolev embedding,
  \begin{equation}
   \|\nabla w\|_{L^\infty}
   \les
   \|w - \bar w\|_{3}
   \les
   X^{1/2}
   \leq
   \gamma
   \leq
   1
   .
   \label{EQ47}
  \end{equation}

Next, we turn to the fluid estimates. We use Proposition~\ref{P01} to observe  that
  \[
   \|a_t\|_{2}
   + \|I-a\|_{L^\infty}
   + \|I - a a^T\|_{L^\infty}
   + \|I - a\|_{2}
   + \|I - aa^T\|_{2}
   + \|I - \nabla \eta\|_{2}
   + \|D^2 \eta\|_{1}
   \les  c\,
   \gamma
   .
   \]
 We rewrite  the Navier-Stokes equations \eqref{EQ06}  as
  \begin{align}
   \begin{split}
    -\Delta v_i
    + \partial_i q
    &=
    - \partial_t v_i
    - \partial_j ((\delta_{jk} - a_{j \ell} a_{k \ell}) \partial_k v_i)
    + \left((\delta_{k i} - a_{k i})  \partial_k q  \right)
    ,
    \\
    \div v
    &=
    (\delta_{k i} - a_{k i}) \partial_k v_i
    ,
   \end{split}
   \label{EQ31}
  \end{align}
   where we also used the Piola identity \eqref{EQ07}. For the boundary conditions, we have that $v = 0$ on $\Gaf$ (recall~\eqref{EQ11}) and $v = w_t$ on $\Gac$ (recall~\eqref{EQ08}), along with
  \begin{align}
   \begin{split}
    N_k \partial_k v_i
    - N_i q
    &=
    N_j \partial_j w_i
    + (\delta_{j k} - a_{j \ell} a_{k \ell}) \partial_k v_i N_j
    - (\delta_{j i} - a_{j i})q N_j
    \inon{on $\Gac$}
    \comma i=1,2,3,
   \end{split}
   \label{EQ32}
  \end{align}
  by \eqref{EQ09}, where the normal vector $N = \Ne$ is  outward   with respect to~$\Ome$.

 By applying the $H^2$ estimate~\eqref{EQ30d}  with $r = v$ to~\eqref{EQ31}, we avoid using \eqref{EQ32}, and we obtain
  \begin{align}
   \begin{split}
    \|v\|_{2}
    + \|\nabla q\|
    &\les
    \|v_t\|
    + \|\nabla ((I-aa^T)\nabla v)\|
    + \left\| (I-a) \nabla  q   \right\|
    + \|(I-a) \nabla v\|_{1}
    + \|v\|_{H^{3/2}(\Gac)}
    \\&\les
    \|v_t\|
    + \|v\|_{H^{3/2}(\Gac)}
    +  c \, \gamma (
      \|v\|_{2}
      + \|\nabla q\|
      )
    .
   \end{split}
   \label{EQ33}
  \end{align}
 We note that here  $\p_j ((\delta_{jk} - a_{j\ell}a_{k\ell} ) \p_k v_i )= (\div  (\nabla v (I - aa^T )))_i$ for each $i\in \{1,2,3\}$. This has the same structure in terms of the derivative count as the $i$-th component of the vector $\nabla ((I-aa^T )\nabla v ) $, which is the shorthand notation used above. For brevity, we apply this notation throughout the paper. After taking $\gamma$ sufficiently small (depending on~$c$), we may absorb the last term on the right-hand side of~\eqref{EQ33}. Estimating the trace of $v$ on $\Gac$ by \eqref{EQ05}, we thus obtain
  \begin{equation}
   \|v\|_{2}
   + \|\nabla q\|
   \les
   \|v_t\|
   + \|v\|_{H^{3/2}(\Gac)}
   \les
   \|v_t\|
   + \|v\|_{1}
   + \|\nabla T v\|
   ,
   \label{EQ34a}
  \end{equation}
while, using instead $v = w_t$ on $\Gac$, we get
  \begin{align}
   \begin{split}
    \|v\|_{2}
    + \|\nabla q\|
    &\les
    \|v_t\|
    + \|w_t\|_{H^{3/2}(\Gac)}
    \les
    \|v_t\|
    + \|w_t\|_{1}
    + \|Tw_t\|_{1}
    \\&\les
    \|v_t\|
    + \|w_t\|
    + \|\nabla w_t\|
    + \|\nabla Tw_t\|
    ,
   \end{split}
   \label{EQ34}
  \end{align}
where we used \eqref{EQ04} in the last inequality. We stress that, in contrast with~\cite{IKO}, the term $\|w_t\|$ on the right-hand side of \eqref{EQ34} cannot be omitted, since the Poincar\'e inequality for $w_t$ is not available.

Note that \eqref{EQ34a} and \eqref{EQ34} only provide a control of the gradient of the pressure. Next, we show that
  \begin{equation}
   \|q\|
   \les
   \|v\|_{2}
   + \|\nabla q \|
   + \|w_t\|
   + \|w_{tt}\|
   + \|\nabla w\|^2
   .
   \label{EQ35a}
  \end{equation}
Indeed, denote by
$
   q_0
   \coloneqq
   |\Omf|^{-1} \int_{\Omf} q
$
the average of the pressure over~$\Omf$, so that
  \begin{equation}
   \|q - q_0\|_{1}
   \les
   \|\nabla q\|
   ,
   \label{EQ35b}
  \end{equation}
by the Poincar\'e inequality. We multiply the boundary condition \eqref{EQ09} by $x_i$, sum in $i$, and integrate over~$\Gac$. For the right-hand side, Green's formula and the equation \eqref{EQ01} give
  \begin{equation}
   \int_{\Gac} \Ne_j \partial_j w_i x_i
   =
   \int_{\Ome} \Delta w_i x_i
   + \int_{\Ome} \partial_j w_i \partial_j x_i
   =
   \int_{\Ome} (w_{tt} + \mu w_t) \cdot x
   + \int_{\Ome} \div w
   .
   \llabel{EQ36a}
  \end{equation}
Thus, writing $q = q_0 + (q - q_0)$ in \eqref{EQ09}, we obtain the identity
  \begin{equation}
   q_0 \int_{\Gac} a_{ji} \Ne_j x_i
   =
   \int_{\Gac} a_{j\ell} a_{k\ell} \partial_k v_i \Ne_j x_i
   - \int_{\Gac} a_{ji} (q - q_0) \Ne_j x_i
   - \int_{\Ome} (w_{tt} + \mu w_t) \cdot x
   - \int_{\Ome} \div w
   .
   \label{EQ36}
  \end{equation}
Since $\int_{\Gac} \Ne \cdot x = \int_{\Ome} \div x = 3 |\Ome|$, we have
  \begin{equation}
   \int_{\Gac} a_{ji} \Ne_j x_i
   =
   3 |\Ome|
   - \int_{\Gac} (\delta_{ji} - a_{ji}) \Ne_j x_i
   \geq
   3 |\Ome|
   - C \|I - a\|_{L^\infty}
   \geq
   2 |\Ome|
   ,
   \label{EQ37}
  \end{equation}
after taking $\gamma$ sufficiently small (depending on~$c$). On the other hand, the first two terms on the right-hand side of \eqref{EQ36} are bounded by
  \begin{equation}
   \|aa^T\|_{L^\infty} \|\nabla v\|_{L^2(\Gac)}
   + \|a\|_{L^\infty} \|q - q_0\|_{L^2(\Gac)}
   \les
   \|v\|_{2}
   + \|q - q_0\|_{1}
   \les
   \|v\|_{2}
   + \|\nabla q\|
   ,
   \llabel{EQ38}
  \end{equation}
where we used the trace inequality and~\eqref{EQ35b}, the third term is bounded by $\|w_{tt}\| + \|w_t\|$, and for the last term, Lemma~\ref{L03} and \eqref{EQ47} give
  \begin{equation}
   \left| \int_{\Ome} \div w \right|
   \les
   \|\nabla w\|^2
   .
   \label{EQ39}
  \end{equation}
Thus we obtain
  \begin{equation}
   |q_0|
   \les
   \|v\|_{2}
   + \|\nabla q\|
   + \|w_t\|
   + \|w_{tt}\|
   + \|\nabla w\|^2
   ,
   \llabel{EQ40}
  \end{equation}
and \eqref{EQ35a} follows since $\|q\| \les \|q - q_0\| + |q_0|$ and by~\eqref{EQ35b}.

We now use~\eqref{EQ35a} in~\eqref{EQ34} and \eqref{EQ34a} to get
  \begin{equation}
   \|v\|_{2}
   + \|q\|_1
   \les
   \|v_t\|
   + \|w_t\|
   + \|w_{tt}\|
   + \|\nabla w_t\|
   + \|\nabla Tw_t\|
   + \|\nabla w\|^2
   \label{EQ34b}
  \end{equation}
and
  \begin{equation}
   \|v\|_{2}
   + \|q\|_1
   \les
   \|v_t\|
   + \|v\|_{1}
   + \|\nabla T v\|
   + \|w_t\|
   + \|w_{tt}\|
   + \|\nabla w\|^2
   ,
   \label{EQ34c}
  \end{equation}
respectively.
From \eqref{EQ34b} and $\|\nabla w\|^2 \leq X^{1/2} \|\nabla w\|$, we obtain
  \begin{equation}
   \|v\|_{2}
   + \|q\|_{1}
   \les
    X^{1/2}
   .
   \label{EQ42}
  \end{equation}

Next, we derive an $H^3$ estimate for~$v$.
From the system~\eqref{EQ31} and the Dirichlet estimate~\eqref{EQ30e}, we acquire
  \[
   \begin{split}
    \|v\|_{3}
    + \|\nabla q\|_{1}
    &\les
    \|v_t\|_{1}
    + \|\nabla ((I - aa^T) \nabla v)\|_{1}
    + \left\| (I-a) \nabla  q   \right\|_{1}
    + \|(I-a) \nabla v\|_{2}
    + \|v\|_{H^{5/2}(\Gac)}
    \\&\les
    \|v_t\|_{1}
    + \|v\|_{H^{5/2}(\Gac)}
    +  c \, \gamma (
      \|v\|_{3}
      + \|\nabla q\|_{1}
      )
    .
   \end{split}
   \]
Next,  we take $\gamma$ small again (depending on $c$) to absorb the last term  into the left-hand side to get
  \begin{equation}
   \|v\|_{3}
   + \|\nabla q\|_{1}
   \les
   \|v_t\|_{1}
   + \|v\|_{H^{5/2}(\Gac)}
   \les
   \|v_t\|_{1}
   + \|v\|_{1}
   + \|\nabla T^2v\|
   ,
   \label{EQ48}
  \end{equation}
where we used \eqref{EQ05a} and the Poincar\'e inequality $\|T^2 v\| \les \|\nabla T^2 v\|$, as $T^2 v = 0$ on~$\Gaf$. Using also \eqref{EQ35a}, we get
  \begin{equation}
   \|v\|_{3}
   + \|q\|_{2}
   \les
   \|v_t\|_{1}
   + \|v\|_{1}
   + \|\nabla T^2v\|
   + \|w_t\|
   + \|w_{tt}\|
   + \|\nabla w\|^2
   .
   \label{EQ48a}
  \end{equation}

Next, we control $Tv$ in~$H^2$.
Applying a first order tangential operator $T$ to~\eqref{EQ31}--\eqref{EQ32} and tracking the commutator terms, we obtain the system
  \begin{align}
   \begin{split}
    -\Delta T v_i
    + \partial_i Tq
    &=
    - T\partial_t v_i
    - T\partial_j((\delta_{jk} - a_{j\ell}a_{k\ell}) \partial_k v_i)
    + T\left( (\delta_{ki} - a_{ki} )  \p_k q   \right)
    \\&\indeq
    + (T\Delta v_i - \Delta Tv_i)
    - (T\partial_i q - \partial_i Tq)
    ,
    \\
    \div Tv
    &=
    T((\delta_{ki} - a_{ki})\partial_k v_i)
    - (T \div v - \div Tv)
    ,
   \end{split}
   \llabel{EQ50}
  \end{align}
with the boundary conditions $Tv = 0$ on $\Gaf$ and
  \[
   \begin{split}
    N_k \partial_k Tv_i
    - N_i Tq
    &=
    T(N_j \partial_j w_i)
    + T((\delta_{jk} - a_{j \ell} a_{k\ell} ) \partial_k v_i N_j)
    - T((\delta_{j i} - a_{ji})q N_j)
    \\&\indeq
    - (T(N_k \partial_k v_i) - N_k \partial_k Tv_i)
    + (T(N_i q) - N_i Tq)
    \inon{on $\Gac$.}
   \end{split}
   \]
From the Stokes estimate~\eqref{EQ30c}, we get
  \begin{align}
   \begin{split}
    \|Tv\|_{2}
    + \|\nabla Tq\|
    &\les
    \|Tv_t\|
    + \|T\nabla( (I-aa^T)\nabla v )\|
    + \left\|T \left( ( I-a)  \nabla q  \right)\right\|
    \\&\indeq\indeq
    + \|T((I-a)\nabla v)\|_{1}
    + \|w - \bar w\|_{3}
    + K_{\text f}
    + K_{\text c}
    ,
   \end{split}
   \llabel{EQ52}
  \end{align}
where we used $\|T(N_j \partial_j w)\|_{H^{1/2}(\Gac)} \les \|\nabla w\|_{2} \leq \|w - \bar w\|_{3}$, and where
  \begin{align}
   \begin{split}
    K_{\text f}
    &\coloneqq
    \|T \Delta v - \Delta Tv\|
    + \|T \nabla q - \nabla T q\|
    + \|T \div{v} - \div{Tv}\|_{1},
    \\
    K_{\text c}
    &\coloneqq
    \|T((I - aa^T)\nabla v N)\|_{H^{1/2}(\Gac)}
    + \|T((I - a)qN)\|_{H^{1/2}(\Gac)}
    \\&\indeq
    + \|T(N \cdot \nabla v) - N \cdot \nabla Tv\|_{H^{1/2}(\Gac)}
    + \|T(Nq) - N Tq\|_{H^{1/2}(\Gac)}.
   \end{split}
   \llabel{EQ53}
  \end{align}
Consequently,
  \begin{equation}
   K_{\text f}
   + K_{\text c}
   \les
   \|v\|_{2}
   + \|q\|_{1}
   +   c \,  \gamma (\|v\|_{3} + \|q\|_{2})
   .
   \llabel{EQ54}
  \end{equation}
Summarizing, we obtain
  \begin{equation}
   \|Tv\|_{2}
   + \|\nabla Tq\|
   \les
   \|Tv_t\|
   + \|w - \bar w\|_{3}
   +   c \,  \gamma (
   \|v\|_{3}
   + \|q\|_{2}
    )
    + \|v\|_{2}
    + \|q\|_{1}
    .
   \label{EQ59}
  \end{equation}
By \eqref{EQ05} and the trace inequality, we have $\|v\|_{H^{5/2}(\Gac)} \les \|v\|_{2} + \|Tv\|_{2}$. Using this and the bound~\eqref{EQ59} in the first inequality of~\eqref{EQ48}, along with $\|q\|_{2} \les \|\nabla q\|_{1} + \|q\|_{1}$, and absorbing the $\gamma$ term, we arrive at
  \begin{equation}
   \|v\|_{3}
   + \|q\|_{2}
   \les
   \|v_t\|_{1}
   + \|Tv_t\|
   + \|w - \bar w\|_{3}
   + \|v\|_{2} + \|q\|_{1}
   .
   \label{EQ60}
  \end{equation}
Other than $\|v_t\|_{1}$, every term on the right-hand side is controlled by~$X^{1/2}$, due to \eqref{EQ46} and~\eqref{EQ42}.

Next, we perform the $H^2$ estimates on~$v_t$.
Applying $\partial_t$ to~\eqref{EQ31}--\eqref{EQ32} and noting that $[\partial_t, T] = 0$ since the coordinate functions of the vector fields $T_i$ are time-independent, we obtain
  \begin{equation}
   \begin{split}
    -\Delta \partial_t v_i
    + \partial_iq_t
    &=
    -\partial_{tt} v_i
    -\partial_t \partial_j((\delta_{jk} - a_{j\ell}a_{k\ell}) \partial_k v_i)
    + \partial_t ((\delta_{ki} -a_{ki})\partial_k q)
    ,
    \\
    \div v_t
    &=
    \partial_t  ( (\delta_{ki} - a_{ki})  \partial_k v_i)
    ,
   \end{split}
   \label{EQ61}
  \end{equation}
with the boundary conditions $v_t = 0$ on $\Gaf$ and
  \[
   \begin{split}
    N_k \partial_k \partial_t v_i
    - N_i q_t
    &=
   \partial_t((\delta_{jk} - a_{j\ell}a_{k\ell}) \partial_k v_iN_j)
   -\partial_t ((\delta_{ji} - a_{j i} )qN_j)
   + \partial_t(N_j \partial_j w_i)
   \inon{on $\Gac$.}
   \end{split}
   \]
The Stokes estimate~\eqref{EQ30c} yields
  \begin{align}
   \begin{split}
    \|v_t\|_{2}
    + \|q_t\|_{1}
    &\les
    \|v_{tt}\|
    + \|\partial_t \nabla ((I-aa^T)\nabla v)\|
    + \|\partial_t ((I-a)\nabla q)\|
    +\|\partial_t ((I-a)\nabla v)\|_{1}
    \\&\indeq
    + \|\nabla w_t\|_{H^{1/2}(\Gac)}
    + \|\partial_t((I-aa^T)\nabla v)\|_{H^{1/2}(\Gac)}
    + \|\partial_t((I-a)q)\|_{H^{1/2}(\Gac)}
    \\&\les
    \|v_{tt}\|
    + \|\partial_t(aa^T)\|_{2} \|v\|_{2}
    + \|I-a a^T\|_{2} \|v_t\|_{2}
    + \|a_t\|_{2}\|v\|_{2}
    \\&\indeq
    + \|I-a\|_{2} \|v_t\|_{2}
    + \|a_t\|_{2} \|q\|_{1}
    + \|I-a\|_{2} \|q_t\|_{1}
    + \|w_t\|_{2}
    .
   \end{split}
   \label{EQ64}
  \end{align}
In the last line we used the trace inequality for the boundary terms, and, except for $w_t$, their bounds were identical to that of the interior terms.
Recall that
  \begin{equation}
   \|\partial_t (aa^T)\|_{2}
   \les
   \|a_t\|_{2} \|a\|_{2}
   \les
   \|\nabla \eta\|_{2} \|v\|_{3} (1 + \|I-a\|_{2})
   \les
   \|v\|_{3}
   ,
   \label{EQ65}
  \end{equation}
along with $\|a_t\|_{2} \les \|v\|_{3}$.
Using~\eqref{EQ65} in~\eqref{EQ64}, we get
  \begin{equation}
  \|v_t\|_{2}
  + \|q_t\|_1
  \les
  \|v_{tt}\|
  + c\, \gamma (\|v_t\|_{2} + \|q_t\|_{1})
  + \|v\|_{3} (\|v\|_{2} + \|q\|_{1})
  + \|w_t\|_{2}
  ,
  \label{EQ66}
  \end{equation}
and thus, absorbing the $\gamma$ term and using~\eqref{EQ45}, we obtain
  \begin{equation}
   \|v_t\|_{2}
   + \|q_t\|_{1}
   \les
   \|v_{tt}\|
   + \|v\|_{3} (\|v\|_{2} + \|q\|_{1})
   + \|w_{ttt}\|
   + \|w_{tt}\|
   + \|v\|_{2}
   .
   \label{EQ67}
  \end{equation}
We also note  the following $H^2$ Dirichlet estimate, obtained by applying \eqref{EQ30d} to \eqref{EQ61} and using~\eqref{EQ05}:
  \begin{equation}
   \|v_t\|_{2}
   + \|\nabla q_t\|
   \les
   \|v_{tt}\|
   + \|v_t\|_{1}
   + \|\nabla T v_t\|
   + \|v\|_{3} (\|v\|_{2} + \|q\|_{1})
   .
   \label{EQ67a}
  \end{equation}
As in~\eqref{EQ34a}, the estimate \eqref{EQ67a} only controls the gradient of~$q_t$. In order to control $\|q_t\|$ by similar terms, we differentiate the identity \eqref{EQ36} in time. Repeating the proof of~\eqref{EQ35a}, where we use the second inequality in \eqref{EQ18} instead of~\eqref{EQ39}, and where the terms in which the time derivative falls on $a$ are estimated using \eqref{EQ65} and $\|a_t\|_{2} \les \|v\|_{3}$, we obtain
  \begin{equation}
   \|q_t\|
   \les
   \|v_t\|_{2}
   + \|\nabla q_t\|
   + \|w_{tt}\|
   + \|w_{ttt}\|
   + \|v\|_{3} (\|v\|_{2} + \|q\|_{1})
   + \|\nabla w\| \, \|\nabla w_t\|
   ,
   \label{EQ63}
  \end{equation}
and combining the above two estimates, we get
  \begin{equation}
   \|v_t\|_{2}
   + \|q_t\|_{1}
   \les
   \|v_{tt}\|
   + \|v_t\|_{1}
   + \|\nabla T v_t\|
   + \|w_{tt}\|
   + \|w_{ttt}\|
   + \|v\|_{3} (\|v\|_{2} + \|q\|_{1})
   + \|\nabla w\| \, \|\nabla w_t\|
   .
   \label{EQ67b}
  \end{equation}
Using the time derivative estimate~\eqref{EQ67}, the elastic $H^3$ estimate~\eqref{EQ44}, and the $H^2$ fluid estimate~\eqref{EQ34b} on our most recent rendition of the $H^3$ estimate on $v$ in~\eqref{EQ60}, we arrive at
  \begin{align}
   \begin{split}
    \|v\|_{3}
    + \|q\|_{2}
    &\les
    \|v_t\|
    + \|v_{tt}\|
    + \|v\|_{3}(\|v\|_{2} + \|q\|_{1})
    + \|Tv_t\|
    + \|w_t\|
    + \|\nabla w_t\|
    + \|w_{tt}\|
    + \|\nabla w_{tt}\|
    \\&\indeq
    + \|w_{ttt}\|
    + \|\nabla w\|
    + \|\nabla Tw_t\|
    + \|\nabla T^2 w\|
    + \|\nabla w\|^2
    .
    \end{split}
    \llabel{EQ68}
   \end{align}
Finally,  recalling from \eqref{EQ42} that $\|v\|_{2} + \|q\|_{1} \les X^{1/2} \leq \gamma$, we may absorb the quadratic term to obtain
  \begin{equation}
   \|v\|_{3}^2
   + \|q\|_{2}^2
   \les
   X
   .
   \llabel{EQ69}
  \end{equation}
Hence, by~\eqref{EQ45}, \eqref{EQ46}, and \eqref{EQ67}, there exists $C\geq 10$, independent of both $c$ and $\gamma$, such that
  \[
   \|v\|_{3}^2
   + \|q\|_{2}^2
   + \|v_t\|_{2}^2
   + \|q_t\|_{1}^2
   + \|w - \bar w\|_{3}^2
   + \|w_t\|_{2}^2
   + \|w_{tt}\|_{1}^2
   + \|w_{ttt}\|^2
    \leq C \,
   X
   ,
   \]
  as required.\\

  \noindent\texttt{Step 2.}  We fix $c\coloneqq 10 C$ and we let $\gamma \in (0,1/10C)$ be sufficiently small so that Step 1 holds. \\

  Note that this step also fixes~$T_\gamma$.\\

  \noindent\texttt{Step 3.} We show that the smoothness assumption implies that \eqref{EQ30z} holds for some positive times.\\

  Indeed, at $t=0$ we have $a = I$, and the time integrals in \eqref{EQ30z} vanish. Thus the argument of Step~1 applies at $t=0$ (note that, at $t=0$, it does not require \eqref{EQ30z}, since $I - a$ and $I - aa^T$ vanish), and it gives
  \[ \| v \|_3 + \| \nabla q \|_1 \leq 2 C^{1/2} X(0)^{1/2} \leq 2 C^{1/2} g(0) \leq 2C\, \gamma  \]
  at $t=0$. Hence, the left-hand side of \eqref{EQ30z} at $t=0$ is bounded by $2C\, \gamma < c\, \gamma$, and so the smoothness assumption of the solution implies that \eqref{EQ30z} holds for sufficiently small $t>0$.\\

  \noindent\texttt{Step 4.} We prove the claim.\\

 Let $T\in [0, T_\gamma]$ be the largest time such that \eqref{EQ30z} holds on $[0,T]$. Note that $T>0$ by Step~3. Suppose that $T< T_\gamma$. Then Step 1 implies that, at $t=T$, the terms on the left-hand side are bounded by
\[
\begin{split}
&\left( 3 C \int_0^T X^{1/2} + 2 C  \sup_{[0,T]} X^{1/2} \right)
    \left( 1+ C \int_0^T X^{1/2} \right) \leq 3 C\, g(T) (1+C\, g(T)) \leq 5C\, \gamma   =\frac12 c\, \gamma.
    \end{split}
\]
Thus, the smoothness assumption shows that \eqref{EQ30z} holds for some $t>T$. This contradicts the definition of~$T$. Hence,  $T=T_\gamma$ and the claim follows from Step 1.
\end{proof}

Importantly, since \eqref{EQ30z} holds on $[0,T_\gamma]$, all the inequalities obtained in Step~1 of the above proof are valid for all $t>0$ such that $g(t) \leq \gamma$. This concerns in particular the elliptic estimates \eqref{EQ43}, \eqref{EQ44}, and \eqref{EQ45a} for the displacement, the estimates \eqref{EQ34a}, \eqref{EQ34}, \eqref{EQ34b}, \eqref{EQ34c}, \eqref{EQ48}, and \eqref{EQ48a} for the velocity and the pressure, and the estimates \eqref{EQ67a} and \eqref{EQ67b} for their time derivatives, which are used repeatedly in Section~\ref{sec_total}. Note that the estimates \eqref{EQ34a}, \eqref{EQ34}, \eqref{EQ48}, and \eqref{EQ67a}, which are based on the Dirichlet boundary condition on $\Gac$, only involve the gradient of the pressure, while each of the estimates \eqref{EQ34b}, \eqref{EQ34c}, \eqref{EQ48a}, and \eqref{EQ67b} for the full norm of the pressure contains, in addition, the $L^2$ norms of two consecutive time derivatives of~$w$ as well as a term which is quadratic in the solution.

We conclude the section by a duality estimate
for the integral $\int_{\Gamma}Tf g\,\d\sigma$,
where $\Gamma=\Gac \cup \Gaf$ or $\Gamma = \Gac$,
needed in the sequel.

\begin{Lemma}
\label{L01}
 Let $T$ be any of the smooth tangential vector fields $T_1,T_2,T_3$ described in~\eqref{EQ15a}.
For $f,g\in C^{\infty}(\Gamma)$, we have
  \begin{equation}
   \left|\int_{\Gamma} Tf g\,\d\sigma
   \right|
   \les
   \Vert f\Vert_{H^{1/2}(\Gamma)}
   \Vert g\Vert_{H^{1/2}(\Gamma)}
   .
   \label{EQ18d}
  \end{equation}
\end{Lemma}

For the proof, which is obtained by using a partition of unity and straightening of the boundary, see~\cite[Lemma~4.4]{IKO}. We shall frequently use Lemma~\ref{L01} in the following form: Since $T$ annihilates constants, for every smooth function $f$ on $\overline{\Ome}$ we have $Tf = T(f - \bar f)$, and thus \eqref{EQ18d}, the trace inequality, and the Poincar\'e inequality \eqref{EQ03} give
  \begin{equation}
   \left|\int_{\Gac} Tf g\,\d\sigma
   \right|
   \les
   \Vert f - \bar f\Vert_{H^{1/2}(\Gac)}
   \Vert g\Vert_{H^{1/2}(\Gac)}
   \les
   \Vert \nabla f \Vert
   \,
   \Vert g\Vert_{H^{1/2}(\Gac)}
   .
   \label{EQ18e}
  \end{equation}

\begin{remark}
\label{R02}
Here we point out the changes needed in the case of the fixed elastic body, i.e., for the proof of Theorem~\ref{T01}. In this case, $\partial \Ome = \Gac \cup \Gae$, and the vector fields $T_j$ are chosen to be tangential to $\Gae$ as well. Since $w = 0$ on $\Gae$ by \eqref{EQ02e}, we have $Sw = 0$ on $\Gae$ for all $S$, and thus the Poincar\'e inequality $\|Sw\| \les \|\nabla Sw\|$ holds. Therefore, there is no need to subtract the averages, i.e., $\bar w$ may be replaced by $0$ throughout the paper, and the elliptic estimates for $w$ are obtained with the homogeneous Dirichlet condition on~$\Gae$. Also, no boundary terms on $\Gae$ arise in the energy estimates of Section~\ref{sec_combined}. Lemma~\ref{L03} holds with the same proof, where we note that $x + w = x$ on~$\Gae$. The only step which requires a modification is the proof of the pressure estimate~\eqref{EQ35a}, since multiplying \eqref{EQ09} by $x_i$ would lead to an additional boundary integral over~$\Gae$. Instead, we multiply \eqref{EQ09} by $\psi_i$, where $\psi \colon \overline{\Ome} \to \RR^3$ is the solution of the problem
  \begin{equation}
   \Delta \psi = 0
   \inon{in $\Ome$}
   \comma
   \psi = 0
   \inon{on $\Gae$}
   \comma
   \Ne_j \partial_j \psi = \Ne
   \inon{on $\Gac$.}
   \llabel{EQ41a}
  \end{equation}
Since both $w$ and $\psi$ vanish on $\Gae$, Green's formula gives
  \begin{equation}
   \int_{\Gac} \Ne_j \partial_j w_i \psi_i
   =
   \int_{\Ome} \Delta w \cdot \psi
   + \int_{\Ome} \partial_j w_i \partial_j \psi_i
   =
   \int_{\Ome} (w_{tt} + \mu w_t) \cdot \psi
   + \int_{\Gac} w \cdot \Ne
   =
   \int_{\Ome} (w_{tt} + \mu w_t) \cdot \psi
   + \int_{\Ome} \div w
   ,
   \llabel{EQ41b}
  \end{equation}
so that \eqref{EQ36} holds with $x$ replaced by $\psi$, while $\int_{\Gac} \Ne \cdot \psi = \|\nabla \psi\|^2 > 0$ plays the role of $3|\Ome|$ in~\eqref{EQ37}. The rest of the proof of \eqref{EQ35a}, as well as of \eqref{EQ63}, remains the same. (Note that, in the immersed case, the function $\psi(x) = x$ satisfies $\Delta \psi = 0$ in $\Ome$ and $\Ne_j \partial_j \psi = \Ne$ on~$\Gac$.) With these changes, the proof of Theorem~\ref{T02} given below applies to Theorem~\ref{T01} as well.
\end{remark}

\section{Combined energy estimates}\label{sec_combined}
For each $S\in \{ \id , T,\partial_t, T\partial_t, T^2, \partial_{tt}\} $ we consider two  energy estimates after applying the derivative $S$  to both the fluid and the elastic structure. One of the estimates is applied at the level of the velocity, i.e., multiplying the PDE for $Sv$ by $Sv$ and integrating, and then multiplying the PDE for $Sw$ by $Sw_t$ and integrating. The other one is concerned with the equipartition  of  energy,  and is obtained by multiplying the PDE for $Sv$ by a special test function $\phi$, which is, roughly speaking, at the same  level as the trajectories $\eta$ of the velocity field $v$ (see~\eqref{EQ84}), and integrating, and by multiplying the PDE for $Sw$ by $Sw$, with the average subtracted when $S = \id$, and integrating. We then  multiply the equipartition estimate by a (small) parameter $\lambda>0$ (to be determined below) and add to the estimate at the level of velocity. Namely, in this section we prove the \emph{combined  energy estimate}
\begin{equation}
   \frac{\d}{\d t} E_S(t,\tau)
   + D_S(t)
   \leq
   L_S(t,\tau)
   + N_S(t,\tau)
   + C_S(t,\tau)
   \label{EQ94}
  \end{equation}
for all $0 \leq \tau \leq t$ and all sufficiently small $\lambda >0$. Here  $E_S$ stands for the \emph{pointwise (in time) energy}, $D_S$ stands for the \emph{dissipation energy}, $L_S$ stands for the \emph{linear terms}, $N_S$ stands for \emph{nonlinear terms}, and $C_S$ stands for the \emph{commutator terms}, which are defined by
 \begin{align}
   \begin{split}
    E_S(t,\tau)
    &\coloneqq
    \frac{1}{2} \|Sv\|^2
    + \frac{1}{2} \|Sw_t\|^2
    + \frac{1}{2}\|\nabla Sw\|^2
    + \frac{\lambda  \mu }{2} \|S(w - \bar w(\tau))\|^2
    \\&\indeq
    + \frac{\lambda}{2} \|\nabla S(\eta - \eta(\tau))\|^2
    + \lambda \int_{\Omf} Sv \cdot \phi
    + \lambda \int_{\Ome} Sw_t \cdot S(w - \bar w(\tau))
    ,
    \\
    D_S(t)
    &\coloneqq
    \frac{1}{2} \|\nabla S v\|^2
    + \frac{1}{C} \|Sv\|^2
    + ( \mu  - \lambda) \|Sw_t\|^2
    + \lambda \|\nabla Sw\|^2
    ,
    \\
    L_S(t,\tau)
    &\coloneqq
    -\lambda \int_{\Omf} \nabla Sv \colon \nabla E\bigl(S(w(\tau) - \bar w(\tau))\bigr)
    + \lambda \int_{\Omf} Sq \div{\phi}
    \\&=:
    L_{S,1}(t,\tau)
    + L_{S,2}(t,\tau)
    ,
    \\
    N_S(t,\tau)
    &\coloneqq
    \int_{\Omf} (\delta_{kj} - a_{j\ell}a_{k\ell}) \partial_k Sv_i \partial_j Sv_i
    + \lambda\int_{\Omf} S((\delta_{jk} - a_{j\ell}a_{k\ell})\partial_k v_i)\partial_j \phi_i
    \\&\indeq
    -\lambda \int_{\Omf} S((\delta_{ki} - a_{ki})q)\partial_k \phi_i
    ,\\
    C_S(t,\tau)
    &\coloneqq  C_{S,1}(t,\tau)
   + C_{S,2}(t)
   \end{split}
   \label{EQ95}
  \end{align}
with
  \begin{align}
   \begin{split}
    C_{S,1}(t,\tau)
    &\coloneqq
    -\lambda \int_{\Omf} (S\partial_j v_i - \partial_j Sv_i) \partial_j \phi_i
    + \lambda \int_{\Omf} (S\partial_j(a_{j\ell} a_{k \ell} \partial_k v_i) - \partial_j S(a_{j\ell}a_{k\ell} \partial_k v_i))\phi_i
    \\&\indeq
    - \lambda \int_{\Omf} (S\partial_k (a_{k i} q) - \partial_k S(a_{k i} q))\phi_i
    + \lambda \int_{\Ome}(S\Delta w -\Delta Sw)\cdot Sw
    \\&\indeq
    - \lambda \int_{\Gac} (S(\Ne_j \partial_j w_i) - \Ne_j\partial_j Sw_i)\phi_i
    - \lambda \int_{\Gac} (S(\Nf_j a_{j \ell} a_{k\ell} \partial_k v_i) - \Nf_j S(a_{j\ell} a_{k\ell} \partial_k v_i))\phi_i
   \\&\indeq
    + \lambda \int_{\Gac} (S(\Nf_k a_{ki} q) - \Nf_k S(a_{ki} q))\phi_i
    ,\\
    C_{S,2}(t)
    &\coloneqq
    \int_{\Omf} (S\partial_j (a_{j\ell} a_{k\ell} \partial_k v_i) - \partial_j (a_{j\ell} a_{k\ell} \partial_k Sv_i)) Sv_i
    - \int_{\Omf} (S(a_{ki} \partial_k q) - a_{ki} \partial_k Sq) Sv_i
   \\&\indeq
    - \int_{\Gac} (S(\Nf_j a_{j\ell} a_{k\ell} \partial_k v_i) - \Nf_j a_{j\ell} a_{k\ell} \partial_k Sv_i)Sv_i
   + \int_{\Gac} (S(a_{ji} \Nf_j q) -a_{ji}\Nf_j Sq)Sv_i
    \\&\indeq
    + \int_{\Omf} Sq a_{ki} \partial_k Sv_i
    + \int_{\Ome} (S \Delta w - \Delta S w) \cdot Sw_t
    -\int_{\Gac} (S(\Ne_j \partial_j w_i) - \Ne_j \partial_j Sw_i) Sv_i
    ,
   \end{split}
   \label{EQ98}
  \end{align}
   where we indicated by $\Ne$ the normal outward vector with respect to $\Ome$, and by $\Nf$ the normal outward vector with respect to $\Omf$, so that $\Nf = - \Ne$ on~$\Gac$. The constant $C>0$ in the definition of $D_S$ depends only on~$\Omf$. Also, $\bar w(\tau)$ denotes the average of $w(\tau)$ over $\Ome$, which is a constant vector independent of~$t$, so that
  \begin{equation}
   S(w(t) - \bar w(\tau))
   =
   \begin{cases}
    w(t) - \bar w(\tau), \hspace{2cm}& S = \id,
    \\
    Sw(t), & S \in \{T,\partial_t, T\partial_t, T^2, \partial_{tt}\}.
   \end{cases}
   \label{EQ84a}
  \end{equation}
   Finally, for each $S$, we have defined the test function
  \begin{equation}
   \phi(t)
   \coloneqq
   S \eta(t)
   - S(\eta(\tau))
   + E\bigl(S(w(\tau) - \bar w(\tau))\bigr)
   \inon{on $\Omf$},
   \label{EQ84}
  \end{equation}
in other words,
\[
\phi (t) = \begin{cases}
   \eta(t)
   - \eta(\tau)
   + E(w(\tau) - \bar w(\tau)),\hspace{2cm}&S= \id,\\
   S \eta(t)
   - S\eta(\tau)
   + E(Sw(\tau)),&S\in \{ T, T^2 \},\\
   v(t), & S= \p_t,\\
   Tv(t), & S= T\p_t,\\
   \p_t v(t), & S= \p_{tt}.
   \end{cases}
\]
The symbol $E \colon H^k(\Ome) \to H^k(\Omf)$ denotes an extension operator such that  $\|Ef\|_{H^k(\Omf)} \les \|f\|_{H^k(\Ome)}$ for $k=0,1,2,3$, and such that $Ef = f$ on $\Gac$ and $Ef = 0$ on~$\Gaf$. \\

We note that the test function \eqref{EQ84} differs from the one used in~\cite{IKO} only in the case $S = \id$, where we subtract the average $\bar w(\tau)$ before extending. This is done so that only $\nabla w(\tau)$ needs to be controlled in the later estimates. Indeed, by the Poincar\'e inequality~\eqref{EQ03}, we have
  \begin{equation}
   \|E(w(\tau) - \bar w(\tau))\|_{1}
   \les
   \|w(\tau) - \bar w(\tau)\|_{1}
   \les
   \|\nabla w(\tau)\|
   ,
   \label{EQ85a}
  \end{equation}
while no subtraction is needed for $S \in \{T,T^2\}$, since \eqref{EQ04} gives
  \begin{equation}
   \|E(Tw(\tau))\|_{1}
   \les
   \|\nabla w(\tau)\|
   + \|\nabla T w(\tau)\|
   \andand
   \|E(T^2 w(\tau))\|_{1}
   \les
   \|\nabla T w(\tau)\|
   + \|\nabla T^2 w(\tau)\|
   .
   \label{EQ85b}
  \end{equation}

Next, we explain the matching of the test functions on the common boundary. Note that integrating the continuity condition~\eqref{EQ08} in time gives us
  \begin{equation}
   \eta(t)
   -\eta(\tau)
   +w(\tau)
   =
   w(t)
   \inon{on $\Gac$,}
   \llabel{EQ85}
  \end{equation}
so that, since the operators $S$ are tangential to $\Gac$ and since $E f = f$ on $\Gac$,
  \begin{equation}
   \phi(t)|_{\Gac}
   =
   S(w(t) - \bar w(\tau))|_{\Gac}
   ,
   \label{EQ86}
  \end{equation}
while $\phi(t) = 0$ on $\Gaf$, by~\eqref{EQ11}. In particular, \eqref{EQ84a} and \eqref{EQ86} show that $\phi|_{\Gac} = Sw|_{\Gac}$ for all $S \neq \id$. The identity \eqref{EQ86} is the reason for testing the elastic equation with $S(w(t) - \bar w(\tau))$ in the equipartition estimate below. We also note that $\p_t \phi = Sv$.

Moreover, applying Young's inequality to the last two terms in the definition of $E_S$, we get the equivalence
  \begin{align}
   \begin{split}
    &
    E_S(t,\tau)
    - \lambda \int_{\Omf} Sv \cdot E\bigl(S(w(\tau) - \bar w(\tau))\bigr)
    \\&\indeq\indeq
    \sim
    \|Sv(t)\|^2
    + \|Sw_t(t)\|^2
    + \|\nabla Sw(t)\|^2
    + \lambda \|S(w(t) - \bar w(\tau))\|^2
    + \lambda \|\nabla S(\eta(t) - \eta(\tau))\|^2
    ,
   \end{split}
   \label{EQ95a}
  \end{align}
which holds for all sufficiently small $\lambda>0$, cf.~\cite[(3.13)]{KO}. Indeed, since $S(\eta - \eta(\tau))$ vanishes on $\Gaf$, the Poincar\'e inequality gives
  \begin{equation}
   \lambda \left| \int_{\Omf} Sv \cdot S(\eta - \eta(\tau)) \right|
   \leq
   \frac14 \|Sv\|^2
   + C \lambda^2 \|\nabla S(\eta - \eta(\tau))\|^2
   \leq
   \frac14 \|Sv\|^2
   + \frac{\lambda}{4} \|\nabla S(\eta - \eta(\tau))\|^2
   \llabel{EQ95b}
  \end{equation}
and, similarly,
  \begin{equation}
   \lambda \left| \int_{\Ome} Sw_t \cdot S(w - \bar w(\tau)) \right|
   \leq
   \frac14 \|Sw_t\|^2
   + \lambda^2 \|S(w - \bar w(\tau))\|^2
   \leq
   \frac14 \|Sw_t\|^2
   + \frac{\lambda \mu}{4} \|S(w - \bar w(\tau))\|^2
   ,
   \llabel{EQ95c}
  \end{equation}
if $\lambda > 0$ is sufficiently small. In particular, the left-hand side of \eqref{EQ95a} is bounded from below by
  \begin{equation}
   \frac14 \bigl(
    \|Sv(t)\|^2
    + \|Sw_t(t)\|^2
    + \|\nabla Sw(t)\|^2
    \bigr)
   .
   \label{EQ95d}
  \end{equation}
We point out that, unlike in~\cite{IKO}, the term $\lambda \|S(w(t) - \bar w(\tau))\|^2$ on the right-hand side of \eqref{EQ95a} is not controlled by~$\|\nabla Sw(t)\|^2$, since the Poincar\'e inequality for $Sw$ is not available. This term is merely an auxiliary positive term, which is used to absorb the last term in the definition of~$E_S$.

\begin{proof}[Proof of \eqref{EQ94}.]
We start by applying $S$ to the momentum equation~\eqref{EQ06}$_1$ to obtain
  \begin{align}
   \begin{split}
    &
    S\partial_t v_i
    - \partial_j (a_{j\ell} a_{k\ell} \partial_k Sv_i)
    + a_{ki} \partial_k Sq
    \\&\indeq\indeq=
    (S \partial_j (a_{j\ell} a_{k\ell} \partial_k v_i)
    - \partial_j (a_{j \ell} a_{k \ell} \partial_k Sv_i))
    - (S(a_{ki} \partial_k q) - a_{ki} \partial_k Sq)
    ,
   \end{split}
   \label{EQ72}
  \end{align}
where we also used the Piola identity~\eqref{EQ07}.
For brevity, we denote the right-hand side of~\eqref{EQ72} as $(K_1^S)_i$.
Testing with $Sv_i$ and integrating by parts, we get
  \begin{align}
   \begin{split}
    \frac{1}{2}\frac{\d}{\d t}\|Sv\|^2
    + \|\nabla Sv\|^2
    &=
    \int_{\Omf} (\delta_{jk} - a_{j\ell}a_{k\ell}) \partial_k Sv_i \partial_j Sv_i
    + \int_{\Omf} Sq \partial_k (a_{ki} Sv_i)
    + \int_{\Omf} K_1^S \cdot Sv
    \\&\indeq
    + \int_{\partial \Omf} \Nf_j a_{j \ell} a_{k\ell} \partial_k Sv_i Sv_i
    - \int_{\partial\Omf} \Nf_k Sq a_{ki} Sv_i
    ,
   \end{split}
   \label{EQ73}
  \end{align}
  where $\Nf$ denotes the normal outward vector with respect to $\Omf$. Since $v = 0$ on $\Gaf$ and the operators $S$ are tangential to $\Gaf$, we have $Sv = 0$ on $\Gaf$, and thus the boundary integrals in \eqref{EQ73} reduce to integrals over~$\Gac$.
It will be advantageous in later estimates to use the boundary condition~\eqref{EQ09} in the boundary integrals above.
That is,  applying $S$ to~\eqref{EQ09} gives us
  \begin{equation}
    \Ne_j a_{j\ell} a_{k\ell} \partial_k Sv_i
    - a_{ji} \Ne_j Sq
    =
    \Ne_j \partial_j Sw_i
    + (K_2^S)_i
    \inon{on $\Gac$}
    \comma i=1,2,3,
    \label{EQ74}
  \end{equation}
where $\Ne = - \Nf$ denotes the normal outward vector with respect to $\Ome$, and  $K_2^S$ is the commutator
  \begin{align}
   \begin{split}
    (K_2^S)_i
    &\coloneqq
    (S(\Ne_j \partial_j w_i) - \Ne_j \partial_j Sw_i)
    + (S(a_{ji} \Ne_j q) - a_{ji}
    \Ne_j Sq)
    \\&\indeq
    - (S(\Ne_j a_{j\ell} a_{k\ell} \partial_k v_i) - \Ne_j a_{j\ell} a_{k\ell} \partial_k Sv_i)
    .
   \end{split}
   \llabel{EQ75}
  \end{align}
Substituting~\eqref{EQ74} into~\eqref{EQ73}, we obtain
  \begin{align}
   \begin{split}
    &\frac{1}{2} \frac{\d}{\d t} \|Sv\|^2
    + \|\nabla Sv\|^2
    \\&\indeq\indeq=
    \int_{\Omf} Sq \partial_k (a_{ki} Sv_i)
    + \int_{\Omf} (\delta_{jk} - a_{j\ell} a_{k\ell})\partial_k Sv_i \partial_j Sv_i
    - \int_{\Gac} \Ne_j \partial_j Sw_i S(w_t)_i
    \\&\indeq\indeq\indeq
    + \int_{\Omf} K_1^S \cdot Sv
    - \int_{\Gac} K_2^S \cdot Sv
    ,
   \end{split}
   \label{EQ78}
  \end{align}
where we used the continuity of velocity condition~\eqref{EQ08}.

Now, we derive estimates for the elastic displacement~$w$.
We apply $S$ to~\eqref{EQ01} and obtain
  \begin{equation}
   S w_{tt}
   - \Delta S w
   +  \mu  Sw_t
   =
   S \Delta w - \Delta Sw
   .
   \label{EQ79}
  \end{equation}
Testing with $Sw_t$ and integrating by parts, we find that
  \begin{align}
   \begin{split}
    &\frac{1}{2}\frac{\d}{\d t} \|Sw_t\|^2
    + \frac{1}{2} \frac{\d}{\d t} \|\nabla Sw\|^2
    +  \mu  \|Sw_t\|^2
    \\&\indeq\indeq=
    \int_{\Gac} \Ne_j \partial_j Sw_i Sv_i
    + \int_{\Ome} (S\Delta w - \Delta Sw) \cdot Sw_t
    ,
   \end{split}
   \label{EQ80}
  \end{align}
where we used the continuity of velocity condition on~$\Gac$.
Now, we add equations~\eqref{EQ78} and~\eqref{EQ80} together to get
  \begin{align}
   \begin{split}
    &\frac{1}{2}\frac{\d}{\d t} (
        \|Sv\|^2
        + \|Sw_t\|^2
        + \|\nabla Sw \|^2
        )
    + \|\nabla Sv\|^2
    +  \mu  \|Sw_t\|^2
    \\&\indeq\indeq=
    \int_{\Omf} (\delta_{jk} - a_{j\ell}a_{k\ell}) \partial_k Sv_i \partial_j Sv_i
    + \int_{\Omf} Sq \partial_k (a_{ki} Sv_i)
    + \mathcal{K}_1^S
    ,
   \end{split}
   \label{EQ81}
  \end{align}
where we defined
  \begin{equation}
   \mathcal{K}_1^S
   \coloneqq
   \int_{\Omf} K_1^S \cdot Sv
   -\int_{\Gac} K_2^S\cdot Sv
   + \int_{\Ome} (S\Delta w - \Delta Sw) \cdot Sw_t
   .
   \llabel{EQ82}
  \end{equation}
In~\eqref{EQ81}, we note the cancellation of the higher-order boundary integrals due to~\eqref{EQ74}.

Next, we perform the equipartition estimates. Since $\bar w(\tau)$ is a constant vector, which does not depend on $t$, the function $S(w - \bar w(\tau))$ satisfies the same equation \eqref{EQ79} as $Sw$, i.e.,
  \begin{equation}
   \partial_{tt} S (w - \bar w(\tau))
   - \Delta S (w - \bar w(\tau))
   +  \mu  \partial_t S(w - \bar w(\tau))
   =
   S \Delta w - \Delta Sw
   .
   \llabel{EQ79a}
  \end{equation}
We test this equation with $S(w - \bar w(\tau))$ and integrate by parts to obtain
  \begin{align}
   \begin{split}
    &\frac{\d}{\d t} \Big(
        \frac{ \mu }{2} \|S(w - \bar w(\tau))\|^2
        + \int_{\Ome} S\partial_t w_i S(w - \bar w(\tau))_i
        \Big)
    + \|\nabla Sw\|^2
    \\&\indeq\indeq=
    \|Sw_t\|^2
    + \int_{\Gac} \Ne_j \partial_j Sw_i S(w - \bar w(\tau))_i
    + \int_{\Ome} (S\Delta w - \Delta Sw)\cdot Sw
    ,
   \end{split}
   \label{EQ83}
  \end{align}
where, in the last term, we used~\eqref{EQ84a} and the fact that the commutator $S\Delta w - \Delta Sw$ vanishes for $S = \id$.

  Also, applying
  $S$ directly to the divergence-form equation~\eqref{EQ06}$_1$
and testing the result with $\phi$, defined in~\eqref{EQ84}, gives
  \begin{equation}
    \int_{\Omf} S\partial_t v_i \phi_i
    - \int_{\Omf} \partial_j S(a_{j\ell} a_{k\ell} \partial_k v_i) \phi_i
    + \int_{\Omf} \partial_k S(a_{ki} q) \phi_i
    = \int_{\Omf} K_4^S\cdot \phi
    ,
    \llabel{EQ87}
  \end{equation}
  where
  \[
(K_4^S)_i \coloneqq S\partial_j(a_{j\ell}a_{k\ell}\partial_kv_i)
-\partial_jS(a_{j\ell}a_{k\ell}\partial_kv_i)
-S\partial_k(a_{ki}q)+\partial_kS(a_{ki}q)
\]
for $i\in \{ 1,2,3\}$. We now recall from \eqref{EQ84} that $\p_t \phi = Sv$ to use the product rule in the first term on the left-hand side, and we integrate by parts in the second and third terms to get
  \begin{align}
   \begin{split}
    &\frac{\d}{\d t} \int_{\Omf} Sv_i \phi_i
    + \int_{\Omf} S(a_{j\ell}a_{k\ell} \partial_k v_i)\partial_j \phi_i
    \\&\indeq\indeq\indeq=
    \|Sv\|^2
    + \int_{\Omf} S(a_{ki} q) \partial_k \phi_i
    + \int_{\partial\Omf} \Nf_jS(a_{j\ell} a_{k \ell} \partial_k v_i) \phi_i
    - \int_{\partial\Omf} \Nf_kS(a_{ki} q) \phi_i
    + \int_{\Omf} K_4^S\cdot \phi
    .
   \end{split}
   \label{EQ88}
  \end{align}
 Considering the second term on the left-hand side of~\eqref{EQ88}, we expand
  \begin{equation}
   \begin{split}
    \int_{\Omf} S(a_{j\ell}a_{k\ell} \partial_k v_i) \partial_j \phi_i
    &=
    \int_{\Omf} \nabla Sv : \nabla \phi
    + \int_{\Omf} S((a_{j\ell}a_{k\ell} - \delta_{jk})\partial_k v_i) \partial_j \phi_i
    + \int_{\Omf} (S\partial_j v_i - \partial_j Sv_i) \partial_j \phi_i
    \\&=
    \int_{\Omf} \nabla S \partial_t (\eta - \eta(\tau)) : \nabla S(\eta - \eta(\tau))
    + \int_{\Omf} \nabla S v : \nabla E\bigl(S(w(\tau) - \bar w(\tau))\bigr)
    \\&\indeq
    + \int_{\Omf} S((a_{j\ell}a_{k\ell} - \delta_{jk}) \partial_k v_i) \partial_j \phi_i
    + \int_{\Omf} (S\partial_j v_i - \partial_j S v_i)\partial_j \phi_i
    \\&=
    \frac{1}{2} \frac{\d}{\d t} \|\nabla S(\eta - \eta(\tau))\|^2
    + \int_{\Omf} \nabla Sv : \nabla  E\bigl(S(w(\tau) - \bar w(\tau))\bigr)
    \\&\indeq
    + \int_{\Omf} S((a_{j\ell}a_{k\ell} - \delta_{jk} )\partial_k v_i) \partial_j \phi_i
    + \int_{\Omf}(S \partial_j v_i - \partial_j Sv_i) \partial_j \phi_i
    ,
   \end{split}
   \label{EQ89}
  \end{equation}
where $A:B = A_{ij} B_{ij}$.
Similarly,
  \begin{equation}
   \int_{\Omf} S(a_{ki} q)\partial_k \phi_i
   =
   \int_{\Omf} Sq \div{\phi}
   - \int_{\Omf} S((\delta_{ki} - a_{ki})q) \partial_k \phi_i
   .
   \label{EQ90}
  \end{equation}
Incorporating~\eqref{EQ89} and~\eqref{EQ90} into~\eqref{EQ88} yields
  \begin{align}
   \begin{split}
    &\frac{\d}{\d t} \int_{\Omf} Sv_i \phi_i
   + \frac{1}{2} \frac{\d}{\d t} \|\nabla S (\eta - \eta(\tau))\|^2
    \\&\indeq\indeq=
    \|Sv\|^2
    - \int_{\Omf} \nabla Sv : \nabla E\bigl(S(w(\tau) - \bar w(\tau))\bigr)
    + \int_{\Omf} Sq \div{\phi}
    + \int_{\Omf} S((\delta_{jk} - a_{j\ell} a_{k\ell})\partial_k v_i) \partial_j \phi_i
    \\&\indeq\indeq\indeq
    - \int_{\Omf} S((\delta_{ki} -a_{ki})q)\partial_k \phi_i
    - \int_{\Omf} (S\partial_j v_i - \partial_j Sv_i)\partial_j \phi_i
    + \int_{\Omf} K_4^S \cdot \phi
    \\&\indeq\indeq\indeq
    + \int_{\partial \Omf} \Nf_jS(a_{j\ell} a_{k\ell} \partial_kv_i)\phi_i
    - \int_{\partial\Omf} \Nf_k S(a_{ki} q) \phi_i
    .
   \end{split}
   \label{EQ91}
  \end{align}
  We now examine the last two terms in~\eqref{EQ91}. Since $\phi = 0$ on $\Gaf$, only the integrals over $\Gac$ remain.
Our boundary condition~\eqref{EQ09} and the matching condition~\eqref{EQ86} give us
  \begin{align}
   \begin{split}
    &\int_{\partial \Omf} S(a_{j\ell}a_{k\ell} \partial_k v_i)\Nf_j \phi_i
    - \int_{\partial \Omf}S(a_{ki}q)\Nf_k \phi_i
    \\&\indeq\indeq=
    \int_{\Gac}\Nf_j \partial_j Sw_i \phi_i
    +\left(  \int_{\Gac}(S(\Nf_j \partial_j w_i) - \Nf_j \partial_j Sw_i)\phi_i\right.
    \\&\indeq\indeq\indeq
    \left. - \int_{\Gac} (S(\Nf_j a_{j\ell} a_{k\ell} \partial_k v_i) - \Nf_j S(a_{j\ell} a_{k\ell} \partial_k v_i))\phi_i
    + \int_{\Gac}(S(\Nf_k a_{ki} q) - \Nf_k S(a_{ki} q))\phi_i \right)
    \\&\indeq\indeq=:
    -\int_{\Gac} \Ne_j \partial_j Sw_i S(w - \bar w(\tau))_i
    + \mathcal{K}_2^S
    ,
   \end{split}
   \llabel{EQ92}
  \end{align}
where we used~\eqref{EQ86} in the last line. Substituting this into~\eqref{EQ91} and adding the resulting equation to~\eqref{EQ83}, the high-order boundary integrals on $\Gac$ cancel, and we recover
  \begin{align}
   \begin{split}
    &\frac{\d}{\d t} \Bigg(
            \frac{ \mu }{2} \|S(w - \bar w(\tau))\|^2
            + \int_{\Ome} Sw_t \cdot S(w - \bar w(\tau))
            + \frac{1}{2} \|\nabla S (\eta - \eta(\tau))\|^2
            + \int_{\Omf} Sv \cdot \phi
    \Bigg)
    + \|\nabla Sw\|^2
    \\&\indeq\indeq=
    \|Sw_t\|^2
    + \|Sv\|^2
    -\int_{\Omf} \nabla Sv \colon \nabla E\bigl(S(w(\tau) - \bar w(\tau))\bigr)
    + \int_{\Omf} Sq \div{\phi}
    \\&\indeq\indeq\indeq
    + \int_{\Omf} S((\delta_{jk} - a_{j\ell} a_{k\ell}) \partial_k v_i) \partial_j \phi_i
    - \int_{\Omf} S((\delta_{ki} - a_{ki})q) \partial_k \phi_i
    \\&\indeq\indeq\indeq
    - \int_{\Omf} (S\partial_j v_i - \partial_j Sv_i) \partial_j \phi_i
    + \int_{\Omf} K_4^S \cdot \phi
    + \int_{\Ome} (S\Delta w - \Delta Sw)\cdot Sw
    + \mathcal{K}_2^S
    .
   \end{split}
   \label{EQ93}
  \end{align}
Let $\lambda \in (0,1]$.
We now multiply~\eqref{EQ93} by $\lambda$ and add it to the higher-order energy identity~\eqref{EQ81}.
From the resulting equality, we get a lower bound for the left-hand side by the Poincar\'e inequality $\|Sv\|^2 \les \|\nabla Sv\|^2$, which holds since $Sv = 0$ on~$\Gaf$. Note that, unlike in~\cite{IKO}, no Poincar\'e inequality for $Sw$ is used.
The resulting inequality  becomes \eqref{EQ94}.
\end{proof}

\section{The total energy estimate}\label{sec_total}

In this section we combine the energy estimates \eqref{EQ94} for all~$S$. Given any weights $c_S\geq 0$, where $S\in \{ \id , T,\partial_t, T\partial_t, T^2, \partial_{tt}\}$, we define the \emph{total weighted  energy} of the system as
 \eqnb\label{def_Y}
 Y(t)
    \coloneqq
     \sum_{S }
      \lambda^{-c_S} \left(
       \|Sv\|^2
       + \|Sw_t\|^2
       + \|\nabla Sw\|^2
      \right)
      .
\eqne
We show  that, for a suitable choice of the weights, if $\gamma >0$ is sufficiently small, then
\eqnb\label{est_apr}
   Y (t)
  + \lambda \int_\tau^t Y
  \leq
  C(1 + \lambda^\alpha (t-\tau))Y(\tau)
  + C(\lambda^\alpha  + \lambda^{\kappa} (t-\tau )^2  ) \int_\tau^t Y
  + h O(Y)
\eqne
for all sufficiently small $\lambda >0$ and all $0\leq \tau \leq t$ such that
\[
h(t) \leq \gamma,
\]
where
\eqnb
 h(t)
  \coloneqq
   \sup_{[0,t)} Y^{1/2}
   + \int_0^t Y^{1/2}
   ,
\notag
   \eqne
where the exponents $\alpha$ and $\kappa$ are defined in \eqref{def_abc} below, and where $O(Y)$ denotes
any term of the form of sums of terms involving any constant, any powers of $\lambda$ and $(t-\tau)$ and at least two factors of the form $Y^{1/2}(\tau )$, $Y^{1/2} (t)$, $\sup_{[\tau,t]} Y^{1/2}$, and~$\int_\tau^t Y^{1/2}$. In particular, $\int_\tau^t Y$ is of the form~$O(Y)$.\\

Given the coefficients $c_S$, which we determine below~\eqref{need3}, we set
  \eqnb\label{def_abc}
   \begin{split}
    \alpha
    &\coloneqq
    \min
    \Big\{
     2,
     2-c_{\id} + \min\{c_{\id}, c_{\partial_t}-1, c_{T\partial_t}-1\},
     2-c_{T} + \min\{c_{\id}, c_{\partial_t}-1, c_{T\partial_t}-1\},
     \\&\indeq\indeq\indeq\indeq\indeq\indeq
     2- c_{T^2} + \min\{c_{\partial_t}, c_{\id}, c_{T^2}\},
     2 - c_{T} + c_{\id},
     2-c_{T^2} + \min\{c_{\partial_t}, c_{\id}, c_{T}\},
     \\&\indeq\indeq\indeq\indeq\indeq\indeq
     2-2c_{T^2} +  c_T + \min\{c_{\partial_t}, c_{\id}, c_{T^2}\},
     2-2c_T + c_{\id} + \min\{c_{\partial_t}, c_{\id}, c_T\}
    \Big\},
    \\
    \kappa
    &\coloneqq
    \min
    \Big\{
     2-2c_{T^2} + \min\{c_{\partial_t},
     c_{\id}, c_{T^2}\} + \min\{c_{\partial_t},c_{\id},c_{T\partial_t}\},
     \\&\indeq\indeq\indeq\indeq\indeq\indeq
     2-2c_T + \min\{c_{\id}, c_{\partial_t}-1, c_{T\partial_t}-1\} + \min\{c_{\partial_t}, c_{\id}, c_{T\partial_t}\},
     \\&\indeq\indeq\indeq\indeq\indeq\indeq
     2-2c_T + c_{\id} + \min\{c_{\partial_t}, c_{\id}, c_{T\partial_t}\},
     2-2c_{T^2} + \min\{c_{\partial_t}, c_{\id}, c_{T}\},
     \\&\indeq\indeq\indeq\indeq\indeq\indeq
     2-2c_T + \min\{c_{\partial_t}, c_{\id}, c_{T}\} + \min\{c_{\partial_t}, c_{\id}, c_{T\partial_t}\}
    \Big\}.
   \end{split}
  \eqne
We note that the above definitions of $\alpha, \kappa$ express the interdependence of the energy estimates corresponding to different choices of
$S\in   \{ \id , T,\partial_t, T\partial_t, T^2, \partial_{tt}\}$ between each other, which exposes the complexity of the fluid structure interaction on a curved domain. We also set
 \eqnb\label{epsilon}
  \begin{split}
   \epsilon
   &\coloneqq
   \min
   \bigg\{
    2-2c_{T\partial_t} + c_{\id} +  \min \{ c_{\p_{tt}} , c_{\p_t}, c_{T\p_t } \}  ,
    2 - 2c_{T\partial_t} + c_{\partial_t} + \min\{c_{\id}, c_{\partial_t} - 1, c_{T\partial_t} -1\},
     \\&\indeq\indeq\indeq\indeq\indeq
    - 2c_{T^2} + c_T + \min\{c_{\partial_t}, c_{\partial_{tt}}, c_{\id}, c_{T^2}\},
    -2c_T + c_{\id} + \min\{c_{\partial_t}+1,  c_{\id}, c_T\},
     \\&\indeq\indeq\indeq\indeq\indeq
    1-2c_{T\partial_t} + c_{\partial_t}+ \min\{c_{\partial_{tt}},c_{\id},c_{\partial_t}-1, c_{T\partial_t}-1\},
     \\&\indeq\indeq\indeq\indeq\indeq
   -2c_{T^2} + \min\{c_{\partial_t},c_{\id},c_{T^2}\}+ \min\{c_{\partial_t},  c_{\id} , c_T\},
   -2c_T + c_{\id} + \min\{c_{\partial_t},  c_{\id}, c_T\},
     \\&\indeq\indeq\indeq\indeq\indeq
    -2c_{T\partial_t} + c_{\partial_t}+ \min\{c_{\partial_{tt}},c_{\partial_t}, c_{T\partial_t}\},
    - 2c_{T} + c_{\id} + \min\{c_{\id}, c_{\partial_t}-1, c_{T\partial_t}-1\},
     \\&\indeq\indeq\indeq\indeq\indeq
    -2 -2c_T + c_{\partial_t} + \min\{c_{\partial_t}+1, c_{\id}, c_T\},
    -2 - 2c_{T^2} + c_{T\partial_t} + \min\{c_{\partial_t}, c_{\partial_{tt}}, c_{\id}, c_{T^2}\},
     \\&\indeq\indeq\indeq\indeq\indeq
    -1-2c_{T\partial_t} + c_{\partial_{tt}} + \min\{c_{\partial_{tt}}, c_{\id}, c_{\partial_t}-1, c_{T\partial_t}-1\}
   \bigg\}
  \end{split}
  \eqne
and
 \eqnb\label{theta}
   \theta
   \coloneqq
   \min
   \bigg\{
    \frac12,
    1 + \frac{c_{\id} - c_{\p_t}}{2},
    1 + \frac{c_{\p_t} - c_{\p_{tt}}}{2},
    1 + \frac{c_{\id} - c_{T\p_t}}{2},
    \frac{1 + c_{\p_t} - c_{T\p_t}}{2}
   \bigg\}
   .
  \eqne
In order for the energy estimate \eqref{est_apr} to yield global well-posedness and exponential decay as $t\to \infty$, we require that
\eqnb\label{need1}
 \alpha >1, \,\,\,  \kappa >3 ,  \eqne
 as well as
 \eqnb\label{need3}
 \epsilon >0, \quad \theta > 0, \quad \text{ and } \quad  c_{T^2} \leq c_{T} \leq c_{\id}.
 \eqne

As in~\cite{IKO},
 the question of global well-posedness and exponential decay reduces to the problem of determining whether or not there exist coefficients $c_S\geq 0$ for all $S$ such that \eqref{need1} and \eqref{need3} hold. The answer to this is affirmative, and, in fact, we may make the same choice as in~\cite{IKO}, i.e.,
  \eqnb\label{the_choice}
  \begin{aligned}
    c_{\id} &\coloneqq  5, & c_{\p_t} &\coloneqq  20/3,\\
    c_{T} &\coloneqq  5/3, & c_{T\p_t} &\coloneqq  17/3,\\
    c_{T^2} &\coloneqq  0, & c_{\p_{tt}}&\coloneqq  25/3,
  \end{aligned}
  \eqne
which gives $\alpha = 5/3$, $\kappa = 11/3 $, $\epsilon = 2/3$, and $\theta = 1/6$, so that \eqref{need1}--\eqref{need3} hold. \\

Before we derive \eqref{est_apr}, we emphasize that, since $c_S\geq 0$ for all $S$, we have
\eqnb\label{star}
g(t)\leq h(t), \qquad X(t)\leq Y(t)
\eqne
for all $t$, provided $\lambda \in (0,1]$, so that we can readily use all estimates from Section~\ref{sec_prelim}. We also point out an important difference between the total energy \eqref{def_Y} and the one in~\cite{IKO}. Since the Poincar\'e inequality for the displacement is not available, the $L^2$ norms of the time derivatives of $w$ and the $L^2$ norms of their gradients are controlled at different energy levels. Namely, by the definition~\eqref{def_Y},
  \begin{equation}
   \|w_t\|^2
   \leq
   \lambda^{c_{\id}} Y
   \comma
   \|w_{tt}\|^2
   \leq
   \lambda^{c_{\p_t}} Y
   \comma
   \|w_{ttt}\|^2
   \leq
   \lambda^{c_{\p_{tt}}} Y
   \comma
   \|\nabla w_t\|^2
   \leq
   \lambda^{c_{\p_t}} Y
   \comma
   \|\nabla w_{tt}\|^2
   \leq
   \lambda^{c_{\p_{tt}}} Y
   ,
   \label{EQwts}
  \end{equation}
and similarly for the tangential derivatives; for instance, $\|w_t\|$ is only controlled with the weight~$\lambda^{-c_{\id}}$, rather than with $\lambda^{-c_{\p_t}}$ as in~\cite{IKO}. For this reason, in the estimates below we always expand norms such as $\|w_t\|_1$ and $\|w_{tt}\|_1$ into the $L^2$ norms of the function and of its gradient. Moreover, the Poincar\'e inequality \eqref{EQ03}, the inequalities \eqref{EQ04}, and the last condition in \eqref{need3} show that
  \begin{equation}
   \|S(w - \bar w)\|_{1}^2
   \les
   \lambda^{c_S} Y
   \comma S \in \{\id, T, T^2\}
   ,
   \label{EQ17w}
  \end{equation}
at each time, where we recall that $S(w - \bar w) = Sw$ for $S \in \{T,T^2\}$. Finally, the $H^2$ estimate \eqref{EQ34} gives
  \begin{equation}
   \|v\|_{2}^2
   \les
   \|v_t\|^2
   + \|w_t\|^2
   + \|\nabla w_t\|^2
   + \|\nabla T w_t\|^2
   \les
   \lambda^{\min\{c_{\p_t}, c_{\id}, c_{T\p_t}\}} Y
   .
   \label{EQ18w}
  \end{equation}
Note that, compared to~\cite{IKO}, the term $\|w_t\|^2$ leads to the additional weight $c_{\id}$ in the minimum in~\eqref{EQ18w}.

Having fixed the coefficients $c_S$, we can derive \eqref{est_apr}. First, we multiply~\eqref{EQ94} by $\lambda^{-c_S}$, integrate in time over $(\tau,t)$, and sum over $S$, to get
  \begin{equation}
    \sum_{S} \lambda^{-c_S} \bigl( E_S(t,\tau) - E_S(\tau,\tau) \bigr)
    + \sum_{S} \lambda^{-c_S} \int_\tau^t D_S
    \leq
    \sum_{S }
     \lambda^{-c_S} \int_\tau^t (
      L_S
      + N_S
      + C_S
      )
    .
   \label{EQ204}
  \end{equation}
We now bound the differences $E_S(t,\tau) - E_S(\tau,\tau)$ from below. If $S \in \{\id, T, T^2\}$, then $S(\eta - \eta(\tau))$ vanishes at $t = \tau$, and thus the equivalence \eqref{EQ95a} and the lower bound \eqref{EQ95d} give
  \begin{align}
   \begin{split}
    E_S(t,\tau) - E_S(\tau,\tau)
    &\geq
    \frac14 \bigl( \|Sv\|^2 + \|Sw_t\|^2 + \|\nabla Sw\|^2 \bigr)(t)
    \\&\indeq
    - C \bigl( \|Sv\|^2 + \|Sw_t\|^2 + \|\nabla Sw\|^2 + \lambda \|S(w - \bar w)\|^2 \bigr)(\tau)
    \\&\indeq
    + \lambda \int_{\Omf} \bigl( Sv(t) -  S(v(\tau )) \bigr) \cdot  E\bigl(S(w (\tau ) - \bar w(\tau))\bigr)
    ,
   \end{split}
   \label{EQ204a}
  \end{align}
where, by \eqref{EQ17w}, the terms evaluated at time $\tau$ are bounded by $C \lambda^{c_S} Y(\tau)$.
On the other hand, if $S\in \{ \p_t , T\p_t , \p_{tt} \}$, then $\phi = S\eta$ and $S(w - \bar w(\tau)) = Sw$, where $S \eta$ stands for $v$, $Tv$, and $v_t$, respectively. Thus, in this case, $E_S$ does not depend on $\tau$, and
  \begin{align}
   \begin{split}
    E_S(t,\tau) - E_S(\tau,\tau)
    &=
    \bigg[
     \frac12 \bigl( \|Sv\|^2 + \|Sw_t\|^2 + \|\nabla Sw\|^2 \bigr)
     + \frac{\lambda}{2} \bigl( \|\nabla S\eta\|^2 + \mu \|Sw\|^2 \bigr)
     \\&\indeq\indeq
     + \lambda \int_{\Omf} Sv \cdot S\eta
     + \lambda \int_{\Ome} Sw_t \cdot Sw
    \bigg]_\tau^t
    .
   \end{split}
   \label{EQ204b}
  \end{align}
In contrast with~\cite{IKO}, the terms $\lambda \|Sw\|^2$ in \eqref{EQ204b} are not controlled by the energy at the same level; for instance, for $S = \p_t$, we only have $\lambda^{1 - c_{\p_t}} \|w_t\|^2 \leq \lambda^{1 - c_{\p_t} + c_{\id}} Y$, by \eqref{EQwts}, where the power of $\lambda$ is negative for the choice~\eqref{the_choice}. For this reason, we keep these terms, together with $\lambda \|\nabla S \eta\|^2$, in the form of differences, and we estimate them below using the dissipation. The last two terms in \eqref{EQ204b}, however, may be estimated pointwise in time. Indeed, at any time, we have
  \begin{align}
   \begin{split}
    \lambda^{1 - c_{\p_t}} \left| \int_{\Omf} v_t \cdot v + \int_{\Ome} w_{tt} \cdot w_t \right|
    &\leq
    \lambda^{1 - c_{\p_t}} \bigl( \|v_t\| \, \|v\| + \|w_{tt}\| \, \|w_t\| \bigr)
    \leq
    2 \lambda^{1 + (c_{\id} - c_{\p_t})/2} Y
    ,
    \\
    \lambda^{1 - c_{\p_{tt}}} \left| \int_{\Omf} v_{tt} \cdot v_t + \int_{\Ome} w_{ttt} \cdot w_{tt} \right|
    &\leq
    \lambda^{1 - c_{\p_{tt}}} \bigl( \|v_{tt}\| \, \|v_t\| + \|w_{ttt}\| \, \|w_{tt}\| \bigr)
    \leq
    2 \lambda^{1 + (c_{\p_t} - c_{\p_{tt}})/2} Y
    ,
   \end{split}
   \label{EQ204c}
  \end{align}
by \eqref{def_Y} and \eqref{EQwts}, and
  \begin{align}
   \begin{split}
    \lambda^{1 - c_{T\p_t}} \left| \int_{\Omf} Tv_t \cdot Tv + \int_{\Ome} Tw_{tt} \cdot Tw_t \right|
    &\les
    \lambda^{1 - c_{T\p_t}} \bigl( \|Tv_t\| \, \|v\|_2 + \|Tw_{tt}\| \, \|\nabla w_t\| \bigr)
    \\&\les
    \bigl( \lambda^{1 + (\min\{c_{\p_t}, c_{\id}, c_{T\p_t}\} - c_{T\p_t})/2} +  \lambda^{1 + (c_{\p_t} - c_{T\p_t})/2} \bigr) Y
    ,
   \end{split}
   \label{EQ204d}
  \end{align}
where we used \eqref{EQ04}, \eqref{EQ18w}, and~\eqref{EQwts}. By the definition \eqref{theta} of $\theta$, the right-hand sides of \eqref{EQ204c} and \eqref{EQ204d} are bounded by~$C \lambda^{\theta} Y$. Using \eqref{EQ204a}--\eqref{EQ204d} in \eqref{EQ204}, we obtain
  \begin{align}
   \begin{split}
    &
    \Bigl( \frac14 - C \lambda^\theta \Bigr) Y (t)
    + \sum_{S \in \{\id, T, T^2\}}
   \lambda^{1-c_S}  \int_{\Omf} \bigl( Sv(t) -  S(v(\tau )) \bigr) \cdot  E\bigl(S(w (\tau ) - \bar w(\tau))\bigr)
   +  \sum_S \lambda^{-c_S} \int_\tau^t  D_S \\
        & \hspace{2cm} + \frac12 \sum_{S\in \{ \p_t , T\p_t , \p_{tt} \} } \lambda^{1-c_S } \Bigl( \| \nabla S \eta  (t) \|^2 - \| \nabla  S \eta  (\tau )  \|^2
        + \mu \|Sw(t)\|^2 - \mu \|Sw(\tau)\|^2 \Bigr)
    \\&\hspace{6cm}
    \leq C\, Y (\tau)
        + \sum_{S }
     \lambda^{-c_S} \int_\tau^t (
      L_S
      + N_S
      + C_S
      )
    ,
   \end{split}
   \label{EQ205}
  \end{align}
where we also noted that $\| \nabla S (\eta (t) - \eta (\tau )) \| \geq 0$ and $\|S(w(t) - \bar w(\tau))\| \geq 0$ for all $S$ not involving a time derivative, so that those terms  do not appear in~\eqref{EQ205} (cf.~\eqref{EQ95d}). In fact, the terms in the second line of \eqref{EQ205} can be absorbed:\\

\noindent If $S=\p_t$ then
  \eqnb\label{EQ207}\begin{split}
   &\lambda^{1-c_{\p_t}}  \bigl|
       \|\nabla v(t)\|^2
       - \|\nabla v(\tau)\|^2
       \bigr|
   =
    \lambda^{1-c_{\p_t}} \left| \int_\tau^t \frac{\d}{\d s} \|\nabla v(s)\|^2\, \d s \right|
   \leq
   2 \lambda^{1-c_{\p_t}} \int_\tau^t \|\nabla v_t\|\, \|\nabla v\|
   \\&\indeq
   \leq \lambda^{1 + (c_{\id} - c_{\p_t})/2} \left( \lambda^{-c_{\id }}   \int_\tau^t\|\nabla v\|^2
   + \lambda^{-c_{\p_t} } \int_\tau^t\|\nabla v_t\|^2 \right)
\end{split}  \eqne
and, similarly,
  \eqnb\label{EQ207w}\begin{split}
   &\mu \lambda^{1-c_{\p_t}}  \bigl|
       \| w_t(t)\|^2
       - \| w_t(\tau)\|^2
       \bigr|
   \leq
   2 \mu \lambda^{1-c_{\p_t}} \int_\tau^t \| w_{tt}\|\, \| w_t\|
   \\&\indeq
   \leq \mu \lambda^{1 + (c_{\id} - c_{\p_t})/2} \left( \lambda^{-c_{\id }}   \int_\tau^t\| w_t\|^2
   + \lambda^{-c_{\p_t} } \int_\tau^t\| w_{tt}\|^2 \right)
   .
\end{split}  \eqne

\noindent If $S=T\p_t $, then
\eqnb\label{EQ209}\begin{split}
  &
   \lambda^{1-c_{T\p_t}}  \bigl|
       \|\nabla T v(t)\|^2
       - \|\nabla T v(\tau)\|^2
       \bigr|
   \leq
   2 \lambda^{1-c_{T \p_t}} \int_\tau^t \|\nabla T v_t\|\, \|\nabla  T v\|
   \\&\indeq
   \leq C \lambda^{1-c_{T \p_t}} \int_\tau^t \|\nabla T v_t \| \bigl( \|  v_t \| + \| w_t \| + \| \nabla w_t \| + \| \nabla T w_t \| \bigr)
   \\&\indeq
   \leq C \lambda^{1 + (\min\{c_{\id}, c_{\p_t} - 1, c_{T\p_t} - 1\} - c_{T\p_t})/2}
   \\&\indeq\indeq\indeq \times
   \int_\tau^t \Bigl( \lambda^{-c_{T\p_t}} \|\nabla T v_t\|^2 + \lambda^{-c_{\p_t}} \|  v_t \|^2 + \lambda^{-c_{\id}} \| w_t \|^2 + \lambda^{1-c_{\p_t}} \| \nabla w_t \|^2 + \lambda^{1-c_{T \p_t}} \| \nabla T w_t \|^2 \Bigr)
   ,
\end{split}  \eqne
where we used $\|\nabla T v\| \les \|v\|_2$ and \eqref{EQ34} in the second inequality. Also, since $\|Tw_t\| \les \|\nabla w_t\|$ by~\eqref{EQ04},
\eqnb\label{EQ209w}\begin{split}
  &
   \mu \lambda^{1-c_{T\p_t}}  \bigl|
       \| T w_t(t)\|^2
       - \| T w_t(\tau)\|^2
       \bigr|
   \leq
   2 \mu \lambda^{1-c_{T \p_t}} \int_\tau^t \| T w_{tt}\|\, \|  T w_t\|
   \\&\indeq
   \leq C \lambda^{(1 + c_{\p_t} - c_{T\p_t})/2}
   \int_\tau^t \Bigl( \lambda^{-c_{T\p_t}} \| T w_{tt}\|^2 +  \lambda^{1-c_{\p_t}} \| \nabla w_t \|^2  \Bigr)
   .
\end{split}  \eqne

\noindent If $S=\p_{tt} $ then, as in \eqref{EQ207} and \eqref{EQ207w},
\eqnb\label{EQ211}\begin{split}
  &   \lambda^{1-c_{\p_{tt}}}  \bigl|
       \|\nabla  v_t (t)\|^2
       - \|\nabla  v_t (\tau)\|^2
       \bigr|
   \leq
   2 \lambda^{1-c_{\p_{tt}}} \int_\tau^t \|\nabla  v_{tt}\|\, \|\nabla   v_t \| \\&\indeq
   \leq \lambda^{1 + (c_{\p_t} - c_{\p_{tt}})/2} \left( \lambda^{-c_{\p_t  }}   \int_\tau^t\|\nabla  v_t \|^2
   + \lambda^{-c_{\p_{tt}}}  \int_\tau^t\|  \nabla v_{tt}  \|^2 \right)
\end{split}  \eqne
and
\eqnb\label{EQ211w}\begin{split}
  &   \mu \lambda^{1-c_{\p_{tt}}}  \bigl|
       \|  w_{tt} (t)\|^2
       - \| w_{tt} (\tau)\|^2
       \bigr|
   \leq
   2 \mu \lambda^{1-c_{\p_{tt}}} \int_\tau^t \| w_{ttt}\|\, \| w_{tt} \| \\&\indeq
   \leq \mu \lambda^{1 + (c_{\p_t} - c_{\p_{tt}})/2} \left( \lambda^{-c_{\p_t  }}   \int_\tau^t\| w_{tt} \|^2
   + \lambda^{-c_{\p_{tt}}}  \int_\tau^t\|  w_{ttt}  \|^2 \right)
   .
\end{split}  \eqne
Recalling the definition \eqref{theta} of $\theta$, all the powers of $\lambda$ in front of the brackets on the right-hand sides of \eqref{EQ207}--\eqref{EQ211w} are at least~$\theta$. Thus, since $\theta > 0$ by \eqref{need3}, the right-hand sides of \eqref{EQ207}--\eqref{EQ211w} can be absorbed, for sufficiently small $\lambda > 0$, by the terms under ``$\int_\tau^t$'' on the left-hand side of \eqref{EQ205}, which concludes this step.

We now show that the second term on the left-hand side of \eqref{EQ205} can be neglected. Indeed, for every $S \in \{\id, T, T^2\}$,
  \begin{align}
    \begin{split}
   & \lambda^{1-c_S} \left| \int_{\Omf} (Sv(t) -  S(v(\tau)) ) \cdot  E\bigl(S(w(\tau) - \bar w(\tau))\bigr) \right|
   \\&\indeq
   \les
   \lambda^{2-c_S} \|Sv(t)\|^2
   + \lambda^{2-c_S} \| S(v(\tau)) \|^2
   + \lambda^{-c_S} \| S(w(\tau) - \bar w(\tau)) \|^2
   \les
   \lambda^2 Y(t) + Y(\tau),
  \end{split}
   \llabel{EQ206}
  \end{align}
  where we used \eqref{EQ17w} in the last inequality, and where the first term can indeed be absorbed by the left-hand side. Thus, for all sufficiently small $\lambda > 0$, \eqref{EQ205} reduces to
 \eqnb
   \begin{split}
    &
    \frac{1}{C} \biggl( Y (t)
    + \sum_{S}
   \lambda^{-c_S}  \int_\tau^t \underbrace{ \left(
        \|Sv\|_{1}^2
        + \|Sw_t\|^2
        + \lambda \|\nabla Sw\|^2
        \right) }_{=: \widetilde{D_S}} \biggr)
    \leq C\, Y (\tau)
        + \sum_{S }
     \lambda^{-c_S} \int_\tau^t (
      L_S
      + N_S
      + C_S
      )
    .
   \end{split}
   \label{EQ205a}
  \eqne
We note that the only difference between $\widetilde{D_S}$ and the corresponding expression in~\cite{IKO} is that $\widetilde{D_S}$ contains $\lambda \|\nabla Sw\|^2$ rather than $\lambda \|Sw\|_1^2$. In particular, by \eqref{def_Y},
  \begin{equation}
   \sum_S \lambda^{-c_S} \widetilde{D_S}
   \geq
   \lambda Y
   .
   \label{EQ205b}
  \end{equation}
We will show in Sections~\ref{sec_Ls}--\ref{sec_cS} below that
  \begin{align}
  \begin{split}
    \sum_{S} \lambda^{-c_S}  \int_\tau^t  L_S
    &\les (\delta + C_\delta \lambda^{\epsilon} )
    \sum_{S} \lambda^{-c_S}  \int_{\tau}^t \widetilde{D_S}
   + C_\delta \left( \lambda^\alpha  (t- \tau) Y(\tau)  +  \lambda^\kappa (t-\tau )^2 \int_\tau^t Y
    \right) + h O( Y  )
    ,\\
  \sum_{S } \lambda^{-c_S} \int_\tau^t  N_S
   &\les (h + \lambda)\lambda^{-c_{\partial_{tt}}} \int_\tau^t \|\nabla v_{tt}\|^2
   + h O(Y)
   ,\\
 \sum_{S } \lambda^{-c_S} \int_\tau^t  C_{S}
    &\les (\delta + C_\delta \lambda^\epsilon) \sum_{S} \lambda^{-c_S} \int_{\tau}^t  \widetilde{D_S}
    + C_\delta
    \Bigg(
      \lambda^\alpha (t-\tau)Y(\tau)
      + \lambda^\kappa (t-\tau)^2 \int_\tau^t Y
    \Bigg)
    + h O(Y)
   \end{split}
   \label{EQ103}
\end{align}
for all $\delta >0 $. This concludes the proof of \eqref{est_apr}, due to \eqref{EQ205b} and since the first terms on the right-hand sides of \eqref{EQ103} can be absorbed by the left-hand side of \eqref{EQ205a} provided \eqref{need3} holds and $\gamma , \delta , \lambda$ are taken sufficiently small. In particular,  we now fix $\gamma>0$.\\

Most of the estimates in Sections~\ref{sec_Ls}--\ref{sec_cS} are performed pointwise in time, i.e., for the terms $L_S$, $N_S$, and $C_S$ evaluated at a time, which we still denote by~$t$; the inequalities \eqref{EQ103} then follow by integrating over $(\tau,t)$. For instance, a pointwise bound by $\lambda^\alpha Y(\tau)$ leads to the term $\lambda^\alpha (t-\tau) Y(\tau)$ in \eqref{EQ103}, while a pointwise bound by $\lambda^\kappa (t-\tau) \int_\tau^t Y$ leads to $\lambda^\kappa (t-\tau)^2 \int_\tau^t Y$. Similarly, since $h$ is nondecreasing, the time integral of a term of the form $hO(Y)$ is again of the form~$hO(Y)$; for instance, a cubic term, which is bounded pointwise in time by a constant multiple of $Y^{3/2} \leq h Y$, leads to $h \int_\tau^t Y$.

\subsection{The linear terms $L_S$}\label{sec_Ls}
Here we show the first property in \eqref{EQ103}, namely
\[
    \sum_{S} \lambda^{-c_S}  \int_\tau^t  L_S
    \les (\delta + C_\delta \lambda^{\epsilon} )
    \sum_{S} \lambda^{-c_S}  \int_{\tau}^t \widetilde{D_S}
   + C_\delta \left( \lambda^\alpha  (t- \tau) Y(\tau)    + \lambda^\kappa (t-\tau )^2 \int_\tau^t Y \right) + hO( Y  )
   \]
for every  $\delta >0 $.

 Indeed, recalling~\eqref{EQ95}, we first estimate
  \begin{equation}
   L_{S,1}(t,\tau)
   =
   -\lambda \int_{\Omf} \nabla Sv : \nabla  E\bigl(S(w(\tau) - \bar w(\tau))\bigr)
   .
   \llabel{EQ104}
  \end{equation}
For $S\in \{ \p_t , T\p_t , \p_{tt} \}$ this term vanishes, while for $S\in \{ \id , T, T^2 \}$ we have
\begin{align}
   \begin{split}
    \lambda^{-c_{S }}  L_{S,1}
    \leq C
    \lambda^{1-c_{S }} \|\nabla S v\| \, \|S (w(\tau) - \bar w(\tau))\|_1
    &\leq
   \delta  {\lambda^{-c_{S }}} \|\nabla S v\|^2
    +C_\delta \lambda^{2-c_{S }} \|S (w(\tau) - \bar w(\tau))\|_1^2
    \\&\leq
\delta    {\lambda^{-c_{S }}} \|\nabla S v\|^2
    + C_\delta \lambda^2  Y (\tau),
   \end{split}
   \llabel{EQ105}
  \end{align}
  as required, where we used \eqref{EQ17w} in the last inequality. Next, we consider
  \begin{equation}
   L_{S,2}(t,\tau)
   =
   \lambda \int_{\Omf} Sq \div{\phi}
   ,
   \llabel{EQ106a}
  \end{equation}
which requires estimates for all~$S$.
First, note that $\div{v} = (\delta_{jk} - a_{jk})\partial_j v_k$ by the  divergence-free condition~\eqref{EQ06}. Hence, using \eqref{EQ85a},
  \begin{align}
   \begin{split}
    \lambda^{-c_{\id}}  L_{\id,2}
    &\les
    \lambda^{1-c_{\id}}  \|q\| \left( \int_\tau^t \|\div{v}\|
    +  \|E(w(\tau) - \bar w(\tau))\|_1 \right)
    \\&\les
    \lambda^{1-c_{\id}}  \|q\| \left( \int_\tau^t \|I-a \|_2 \| \nabla v\|
    +  \|\nabla w(\tau)\| \right)
    \\&\les
    hO(Y)
    + \lambda^{1-c_{\id}} \|q\| \, \|\nabla w (\tau)\|
    ,
   \end{split}
   \llabel{EQ107}
  \end{align}
where we used $\|I-a\|_{2} \les h(t)$. It is the subtraction of the average $\bar w(\tau)$ in the test function \eqref{EQ84} which allows us to retain only $\|\nabla w(\tau)\|$, rather than $\|w(\tau)\|_1$, in the last term.

For the second term on the far right, we use
the estimate \eqref{EQ34b}, which relies on the pressure estimate~\eqref{EQ35a}, to get
  \begin{align}
   \begin{split}
    \lambda^{1-c_{\id}} \|q\| \,\|\nabla w(\tau)\|
    &\les \lambda^{1-c_{\id}} \left( \| v_t \| + \| w_t \| + \|w_{tt}\| + \|\nabla w_t\| +\| \nabla T w_t \| + \|\nabla w\|^2 \right) \|\nabla w(\tau)\|
    \\
    &\leq    \delta \left(
 \lambda^{-c_{\p_t}} \|v_t\|^2
      + \lambda^{-c_{\id}}\|w_t\|^2
      + \lambda^{-c_{\p_t}}\|w_{tt}\|^2
      + \lambda^{1-c_{\p_t}}\|\nabla w_t\|^2
      + \lambda^{1-c_{T\p_t}} \|\nabla T\partial_t w\|^2
      \right)
    \\&\indeq
    + C_\delta  \lambda^{2-2c_{\id } + \min\{ c_{\id }, c_{\p_t } -1, c_{T\p_t } - 1\}}    \|\nabla w(\tau)\|^2
    + C \lambda^{1-c_{\id}} \|\nabla w\|^2 \|\nabla w(\tau)\|
    \\
    &\leq \delta \sum_S\lambda^{-c_S} \widetilde{D_S} + C_\delta  \lambda^\alpha Y(\tau )    + h O(Y)
   \end{split}
   \label{EQ108}
  \end{align}
for all $\delta >0$, where, in the last inequality, we used $\|\nabla w(\tau)\|^2 \leq \lambda^{c_{\id}} Y(\tau)$, the definition \eqref{def_abc} of $\alpha$, and the fact that the last term on the right-hand side of the second inequality is cubic, so that it is bounded by $C \lambda^{1-c_{\id}}\, Y(t)\, Y^{1/2}(\tau) \les h\, O(Y)$.

\begin{remark}\label{Rem1}
We note that the fact that the pressure estimate \eqref{EQ35a} is quadratic in $\|\nabla w\|$ is essential. Indeed, if the term $\|\nabla w\|^2$ in \eqref{EQ35a} were replaced by $\|\nabla w\|$, then the cubic term in \eqref{EQ108} would be replaced by
  \begin{equation}
   \lambda^{1 - c_{\id}} \|\nabla w\| \, \|\nabla w(\tau)\|
   \leq
   \delta \lambda^{1 - c_{\id}} \|\nabla w\|^2
   + C_\delta \lambda^{1 - c_{\id}} \|\nabla w(\tau)\|^2
   \leq
   \delta \sum_S \lambda^{-c_S} \widetilde{D_S}
   + C_\delta \lambda\, Y(\tau)
   ,
   \llabel{EQ109}
  \end{equation}
since $\|\nabla w\|$ appears in the dissipation only with the weight~$\lambda^{1 - c_{\id}}$. Regardless of the choice of the weights $c_S$, this would only give $\alpha = 1$, which is insufficient in view of~\eqref{need1}. This is the manifestation of the duality of the control of the pressure and the displacement described in the introduction, and it is resolved by the conservation of volume through Lemma~\ref{L03}.
We also note that, as in~\cite{IKO}, for estimating $\|\nabla q\|$ we could have used the bound~\eqref{EQ34a}, which is more fundamental in the sense that it arises from the $H^2$ estimate for the velocity field $v$ only, without making use of the elastic structure displacement $w$, as in~\eqref{EQ34}. However, such an estimate would be insufficient, as multiplying by $\lambda^{1-c_{\id}}$
would make it too large to be estimated by $v$ only.
  \end{remark}

For $S = T^2$, we have
  \begin{align}
   \begin{split}
    L_{T^2,2}
    & = \lambda  \int_{\Omf} T^2 q \div \, \phi \\
    &\les
    \lambda \|T^2 q\| \int_\tau^t \|T^2 \div{v}\|
    + \lambda \|T^2q\| \int_\tau^t \|\div{T^2v} - T^2\div{v}\|
    + \lambda \|T^2 q\|\, \|E( T^2 w(\tau ))\|_1
    \\&\les
    hO(Y)
    + \lambda\|\nabla q\|_{1} \left( \int_\tau^t\|v\|_{2}+ \|\nabla T w(\tau)\| + \|\nabla T^2 w(\tau)\| \right)
    ,
   \end{split}
   \llabel{EQ112}
  \end{align}
where we used $\|T^2 q\| \les \|\nabla q\|_1$ and~\eqref{EQ85b}.
The first term following the first inequality was bounded by $hO(Y)$ since the divergence-free condition \eqref{EQ06} gives
  \begin{equation}
   \|\div  v\|_{2} = \| (\delta_{ij} - a_{ij} )\p_i v_j \|_2
   \les  \|(I-a)\nabla v\|_{2}
   \les
   \|I-a\|_{2}\|v\|_{3}
   .
   \llabel{EQ112a}
  \end{equation}
 Note that only the gradient of the pressure appears in the last line. We can thus use  the $H^3$ Dirichlet estimate~\eqref{EQ48} to bound $\| \nabla q\|_1$, and we obtain
  \begin{align}
   \begin{split}
    \lambda^{-c_{T^2}} L_{T^2,2}
    &\leq  h O(Y) +  C \lambda^{1-c_{T^2}} (
        \|v_t\|_{1}
        + \|v\|_{1}
        + \|\nabla T^2 v\|
        )
        \left( \int_\tau^t \|v\|_2 + \| \nabla T w (\tau ) \| + \| \nabla T^2 w (\tau ) \| \right)
     \\&
        \leq h O(Y) + \delta \left(\lambda^{-c_{\p_t}} \| v_t \|_1^2 + \lambda^{-c_{\id}} \| v \|_1^2 + \lambda^{-c_{T^2}} \| \nabla T^2 v \|^2  \right)
	\\&\indeq
        + C_\delta \lambda^{2-2c_{T^2}+  \min \{ {c_{\p_t} } , {c_{\id }} , {c_{T^2}} \} }  \biggl( (t-\tau ) \int_\tau^t \| v \|_2^2
	+ \| \nabla T w (\tau ) \|^2 + \| \nabla T^2 w (\tau ) \|^2  \biggr)
	\\&
        \leq h O(Y) + \delta  \sum_S \lambda^{-c_S} \widetilde{D_S}
    \\&\indeq
        + C_\delta \lambda^{2-2c_{T^2}+  \min \{ {c_{\p_t} } , {c_{\id }} , {c_{T^2}} \}  }\left( \lambda^{\min \{ c_{\p_t},c_{\id},c_{T\p_t} \} }   (t-\tau ) \int_\tau^t Y + \lambda^{c_{T^2}} Y(\tau )\right)
    \\&
        \leq h O(Y) + \delta  \sum_S \lambda^{-c_S} \widetilde{D_S}
        + C_\delta \left( \lambda^{\kappa}   (t-\tau ) \int_\tau^t Y + \lambda^{\alpha} Y(\tau )\right)
   \end{split}
   \llabel{EQ113}
  \end{align}
for all $\delta >0$, where we used \eqref{EQ18w} and $c_{T^2} \leq c_T$ in the third inequality.  As for $L_{T,2}$, we have analogously, using $\|Tq\| \les \|\nabla q\|$ and \eqref{EQ85b}, and then \eqref{EQ34} to estimate $\| \nabla q\|$,
 \[
   \begin{split}
    \lambda^{-c_{T}} L_{T,2}
    &\leq h O(Y) +  C\lambda^{1-c_T} \| \nabla q \| \left( \int_\tau^t \| v \|_1  + \| \nabla w (\tau ) \| + \| \nabla T w (\tau ) \|  \right)  \\
    &\leq h O(Y) +  C \lambda^{1-c_{T}} (
        \|v_t\|
        + \|w_t\|
        + \|\nabla w_t \|
        + \|\nabla T w_t\|
        ) \left( \int_\tau^t \| v \|_2 + \| \nabla w (\tau ) \| + \| \nabla T w (\tau ) \| \right)
   \\&\leq
   hO(Y)
   + \delta \big(
     \lambda^{-c_{\partial_t}} \|v_t\|^2
     + \lambda^{-c_{\id}} \|w_t\|^2
     + \lambda^{1-c_{\partial_t}} \|\nabla w_t\|^2
     + \lambda^{1-c_{T\partial_t}}\|\nabla T w_t\|^2
     \big)
   \\&\indeq
     + C_\delta\lambda^{2-2c_{T} + \min\{c_{\id}, c_{\partial_t}-1, c_{T\partial_t}-1\}}
     \Bigg(
       (t-\tau) \int_\tau^t \|v\|_2^2
       + \|\nabla w(\tau)\|^2
       + \|\nabla T w(\tau)\|^2
     \Bigg)
   \\&\leq
    hO(Y)
    + \delta \sum_{S} \lambda^{-c_S}  \widetilde{D_S}
   \\&\indeq
    + C_\delta \lambda^{2-2c_T + \min\{c_{\id}, c_{\partial_t}-1, c_{T\partial_t}-1\}}
    \Bigg(
    \lambda^{\min\{c_{\partial_t}, c_{\id}, c_{T\partial_t}\}}
    (t-\tau) \int_\tau^t Y
    + \lambda^{c_T } Y(\tau)
    \Bigg)
   \\&\leq
    hO(Y)
    + \delta \sum_{S} \lambda^{-c_S}  \widetilde{D_S}
    + C_\delta
    \Bigg(
    \lambda^{\kappa}
    (t-\tau) \int_\tau^t Y
    + \lambda^{\alpha} Y(\tau)
    \Bigg)
   \end{split}
   \]
for all $\delta > 0$, where we used \eqref{EQ18w} and $c_T \leq c_{\id}$ in the fourth inequality.

For $S = T\p_t$, we obtain
  \begin{align}
   \begin{split}
    \lambda^{-c_{T\p_t }}  L_{T\partial_t, 2}
    &=
    \lambda^{1-c_{T\p_t } } \int_{\Omf} Tq_t  \div {Tv}
    \\&\les
    \lambda^{1-c_{T\p_t }} \| \nabla q_t \|  \|T \div{v}\|
    + \lambda^{1-c_{T\p_t}} \|\nabla q_t\| \|T\div{v} - \div{Tv}\|
    \\&\les
   \delta \lambda^{-c_{\id}} \| v \|_1^2 + C_\delta  \lambda^{2-2c_{T\p_t} + c_{\id} }\| \nabla q_t \|^2 + h O(Y) \\&\les
   \delta  \lambda^{-c_{\id}} \| v \|_1^2 + C_\delta  \lambda^{2-2c_{T\p_t} + c_{\id} }\left( \|v_{tt} \|^2 + \| v_t \|_1^2 + \| \nabla T v_t \|^2 \right) + h O(Y) \\&\les
   (\delta  + C_\delta \lambda^\epsilon ) \sum_{S} \lambda^{-c_{S}} \widetilde{D_S}  + h O(Y)
   \end{split}
   \llabel{EQ110}
  \end{align}
  for all $\delta >0$,   where we used $\|Tq_t\| \les \|\nabla q_t\|$ in the second line, the  $H^2$ Dirichlet estimate~\eqref{EQ67a} in the fourth line and the definition \eqref{epsilon} of $\epsilon$ in the fifth line. Note that only the gradient of $q_t$ is needed here.

For $S = \partial_{tt}$ we note that
  \begin{align}
    \begin{split}
   \frac1\lambda \int_\tau^t L_{\partial_{tt},2}
    &=
     \int_\tau^t \int_{\Omf} q_{tt} \div{v_{t}}
       =
     \Bigg[\int_{\Omf} q_t \partial_t((\delta_{jk} - a_{jk})\partial_j v_k)\Bigg]_\tau^t
    - \int_\tau^t \int_{\Omf} q_t \div{v_{tt}}
    .
  \end{split}
   \label{EQ113a}
  \end{align}
Using~\eqref{EQ102b}$_1$, the first term on the right-hand side of \eqref{EQ113a} is bounded by~$hO(Y )$. For the second term, we use~\eqref{EQ102b}$_{2}$ to get
  \begin{align}
   \begin{split}
    \int_\tau^t \int_{\Omf} q_t \div{v_{tt}}
    &=
     \int_\tau^t \int_{\Omf} q_t \partial_{tt}((\delta_{jk} - a_{jk}) \partial_j v_k)
    \les
     \int_\tau^t \|q_{t}\|\, \|\partial_{tt}((I-a)\nabla  v)\|
    \\&\les
     \int_\tau^t \|q_t\|\, \|I-a\|_{2}\|\nabla v_{tt}\|
    + hO(Y)
    .
   \end{split}
   \llabel{EQ113b}
  \end{align}
  Thus
  \eqnb
  \begin{split}
  \lambda^{-c_{\p_{tt}}} \int_\tau^t L_{\p_{tt},2} &\les \delta \lambda^{- c_{\p_{tt}}} \int_\tau^t \| \nabla v_{tt} \|^2  + C_\delta  \lambda^{2-c_{\p_{tt}}} \int_\tau^t \|q_t\|^2 \|I-a\|_2^2
    + h O(Y)\\
    &\les \delta  \lambda^{- c_{\p_{tt}}} \int_\tau^t \| \nabla v_{tt} \|^2  + C_\delta h O(Y)
    \end{split}
   \llabel{EQ27}
  \eqne
  for all $\delta >0$, where we used $\|q_t\| \les Y^{1/2}$, which follows from Lemma~\ref{L02} and~\eqref{star}.

Finally, for $S = \p_t$ we have $\phi = v$, and since $\|\div \, v \| \les \|I - a\|_{2} \|\nabla v\| \les h Y^{1/2}$, we obtain
  \begin{equation}
   L_{\partial_t,2}
   =
   \lambda \int_{\Omf} q_t \div v
   \les
   h O(Y),
   \llabel{EQ114}
  \end{equation}
using~\eqref{i-a} and~\eqref{EQ14}.

\subsection{The nonlinear terms $N_S$}\label{sec_Ns}
Here we show the second inequality in \eqref{EQ103}, namely that
  \[
   \sum_{S } \lambda^{-c_S}\int_\tau^t N_S
   \les
   (h + \lambda)\lambda^{-c_{\partial_{tt}}} \int_\tau^t \|\nabla v_{tt}\|^2
   + hO(Y)
   .
   \]
Indeed, we first note that for all cases other than $S = \partial_{tt}$ we have
  \begin{equation}
          \lambda^{-c_S} N_S(t,\tau)
   \les
   hO(Y)
   \llabel{EQ116}
  \end{equation}
by Lemma~\ref{L02}, the estimates~\eqref{i-a}--\eqref{EQ102b}, \eqref{star}, \eqref{EQ85a}--\eqref{EQ85b}, and H\"older's inequality.

For $S = \partial_{tt}$, we get for the first term in $N_S$,
  \begin{equation}
   \lambda^{-c_{\partial_{tt}}}\int_{\Omf} (\delta_{kj} - a_{j\ell}a_{k\ell})\partial_k Sv_i \partial_j Sv_i
    \les
    \lambda^{-c_{\partial_{tt}}}\|I-aa^T\|_2\|\nabla v_{tt}\|^2
    \les
    h \lambda^{-c_{\partial_{tt}}} \|\nabla v_{tt}\|^2
    .
    \llabel{EQ117}
  \end{equation}
For the latter two terms in $N_S$, we integrate by parts in time to obtain
  \begin{align}
   \begin{split}
    &
    \lambda^{1-c_{\partial_{tt}}} \int_\tau^t \int_{\Omf} \partial_{tt}((\delta_{jk} - a_{j\ell}a_{k\ell})\partial_k v_i)  \partial_j \phi_i
    - \lambda^{1-c_{\partial_{tt}}}\int_\tau^t\int_{\Omf} \partial_{tt}((\delta_{ki} - a_{ki})q) \partial_k \phi_i
    \\&\indeq\indeq \les
    \lambda^{1-c_{\partial_{tt}}} \int_\tau^t \|\nabla v_{tt}\|(
        \|\partial_t ((I-aa^T)\nabla v)\|
        + \|\partial_t ((I-a)q)\|
        )
    \\&\indeq\indeq\indeq
    + \lambda^{1-c_{\partial_{tt}}} \Bigg[
        \int_{\Omf} \partial_t ((\delta_{jk} - a_{j\ell} a_{k\ell})\partial_k v_i) \partial_j \partial_t v_i
        -\int_{\Omf} \partial_t((\delta_{ki} - a_{ki})q)\partial_k \partial_t v_i
        \Bigg]_\tau^t
    \\&\indeq\indeq\les
    \lambda^{1-c_{\partial_{tt}}} \int_\tau^t \|\nabla v_{tt} \|^2
    + hO(Y)
    ,
   \end{split}
   \llabel{EQ118}
  \end{align}
where we recalled that $\phi = v_t$ for $S = \p_{tt}$, and where we also used \eqref{EQ102a}--\eqref{EQ102b} and~\eqref{star}. This completes the estimate for the nonlinear term.

\subsection{The commutator terms $C_S$}\label{sec_cS}
Here we prove the last inequality in \eqref{EQ103}, namely
  \begin{equation}
    \sum_{S }
    \lambda^{-c_S} \int_\tau^t C_{S,1}
    \les
    (\delta + C_\delta \lambda^\epsilon) \sum_{S} \lambda^{-c_S} \int_{\tau}^t  \widetilde{D_S}
    + C_\delta
    \Bigg(
      \lambda^\kappa (t-\tau)^2 \int_\tau^t Y
      + \lambda^\alpha (t-\tau)Y(\tau)
    \Bigg)
    + hO(Y)
   \label{EQ118a}
  \end{equation}
and
   \begin{equation}
    \sum_{S}\lambda^{-c_S} \int_\tau^t C_{S,2}
    \les
    \big(
      \delta
      + C_\delta \lambda^\epsilon
    \big)
    \sum_{S} \lambda^{-c_S} \int_\tau^t \widetilde{D_S}
    + hO(Y)
   \label{EQ130}
  \end{equation}
  for all $\delta> 0$.\\

 In order to establish \eqref{EQ118a}, we  only consider $S \in \{T,T^2,T\partial_t\}$, as otherwise $C_{S,1}=0$.
We start with the first term in the definition~\eqref{EQ98} of~$C_{S,1}$.
For $S = T$, we have
  \begin{align}
   \begin{split}
    &
    -\lambda^{1-c_{T}} \int_{\Omf} (T\partial_j v_i - \partial_j Tv_i)\partial_j \phi_i
    \\&\indeq\indeq\les
    \lambda^{1-c_T}\|T\nabla v - \nabla T v\|
    \Bigg(
      \int_\tau^t \|\nabla Tv\|
      + \|E(Tw(\tau))\|_1
    \Bigg)
    \\&\indeq\indeq\les
    \lambda^{1-c_T}\|v\|_1
    \Bigg(
      \int_{\tau}^t\|v\|_2
      + \|\nabla w(\tau)\|
      + \|\nabla Tw(\tau)\|
    \Bigg)
    \\&\indeq\indeq\les
    \delta \lambda^{-c_{\id}}\|v\|_1^2
    + C_\delta\lambda^{2-2c_T + c_{\id}}
      \Bigg(
       (t-\tau)\int_\tau^t \|v\|_2^2
       + \|\nabla w(\tau)\|^2
       + \|\nabla Tw(\tau)\|^2
      \Bigg)
    \\&\indeq\indeq\les
    \delta \lambda^{-c_{\id}} \|v\|_1^2
    + C_\delta \lambda^{2-2c_T +c_{\id}}
      \Bigg(
       \lambda^{\min\{c_{\partial_t}, c_{\id}, c_{T\partial_t}\}} (t-\tau)\int_\tau^t Y
       + \lambda^{c_T} Y(\tau)
      \Bigg)
    \\&\indeq\indeq\les
    \delta \sum_{S} \lambda^{-c_S} \widetilde{D_S}
    + C_\delta \lambda^\kappa (t-\tau) \int_\tau^t Y
    + C_\delta \lambda^{\alpha} Y(\tau)
   \end{split}
   \llabel{EQ119}
  \end{align}
for all $\delta >0$, where we used \eqref{EQ85b} in the second inequality, and \eqref{EQ18w} and $c_T \leq c_{\id}$ in the fourth inequality.
For $S = T^2$, we obtain
  \begin{align}
   \begin{split}
    &
    -\lambda^{1-c_{T^2}}  \int_{\Omf} (T^2\partial_j v_i - \partial_j T^2v_i)\partial_j \phi_i
    \\&\indeq\indeq\les
    \lambda^{1-c_{T^2}} \|v\|_2
    \Bigg(
    \int_\tau^t \|\nabla T^2v\|
    + \|\nabla Tw(\tau)\|
    + \|\nabla T^2w(\tau)\|
    \Bigg)
    \\&\indeq\indeq\les
    \lambda^{1-c_{T^2}}
    \big(
      \|v_t\|
      + \|v\|_{1}
      + \|\nabla Tv\|
    \big)
    \Bigg(
    \int_\tau^t \|v\|_3
    + \|\nabla Tw(\tau)\|
    + \|\nabla T^2 w(\tau)\|
    \Bigg)
    \\&\indeq\indeq\les
    \delta \big(
      \lambda^{-c_{\partial_t}}\|v_t\|^2
      + \lambda^{-c_{\id}} \|v\|_{1}^2
      + \lambda^{-c_T} \|\nabla Tv\|^2
    \big)
    \\&\indeq\indeq\indeq
    + C_\delta\lambda^{2- 2c_{T^2} + \min\{c_{\partial_t}, c_{\id},c_{T}\}}  \Bigg(
      (t-\tau) \int_\tau^t \|v\|_3^2
      + \|\nabla Tw(\tau)\|^2
      + \|\nabla T^2 w(\tau)\|^2
    \Bigg)
    \\&\indeq\indeq\les
    \delta \sum_S \lambda^{-c_S} \widetilde{D_S}
    + C_\delta \lambda^{ 2- 2c_{T^2} + \min\{c_{\partial_t}, c_{\id},c_{T}\}}
    \Bigg(
      (t-\tau)
      \int_\tau^t Y
      + \lambda^{c_{T^2}}Y(\tau)
    \Bigg)
    \\&\indeq\indeq\les
    \delta \sum_S \lambda^{-c_S} \widetilde{D_S}
    + C_\delta
    \Bigg(
      \lambda^\kappa (t-\tau)
      \int_\tau^t Y
      + \lambda^\alpha Y(\tau)
    \Bigg)
   \end{split}
   \llabel{EQ120}
  \end{align}
for all $\delta>0$, where we used \eqref{EQ34a} in the second inequality, and where, in the fourth inequality, we simply bounded $\|v\|_3^2 \les X \leq Y$.  Now, let $S = T\partial_t$.
We obtain
  \begin{align}
   \begin{split}
    &
    -\lambda^{1-c_{T\partial_t}} \int_{\Omf} (T\partial_j \partial_t v_i - \partial_j T \partial_t v_i)\partial_j Tv_i
    \les
    \lambda^{1-c_{T\partial_t}} \|T\nabla v_t - \nabla T v_t\| \, \|v\|_{2}
    \\&\indeq\indeq\les
    \delta\lambda^{-c_{\partial_t}} \|v_t\|_{1}^2
    + C_\delta\lambda^{2-2c_{T\partial_t} + c_{\partial_t}}
    \big(
      \|v_t\|^2
      + \|w_t\|^2
      + \|\nabla w_t\|^2
      + \|\nabla T w_t\|^2
    \big)
    \\&\indeq\indeq\les
    \big(
      \delta
      + C_\delta \lambda^{ 2-2c_{T\partial_t} + c_{\partial_t} + \min\{ c_{\id}, c_{\partial_t}-1, c_{T\partial_t} -1\}}
    \big)
    \sum_{S} \lambda^{-c_S} \widetilde{D_S}
    \\&\indeq\indeq\les
    \big(
      \delta
      + C_\delta \lambda^\epsilon
    \big)
    \sum_S \lambda^{-c_S} \widetilde{D_S}
   \end{split}
   \llabel{EQ121}
  \end{align}
for all $\delta>0$, where we used \eqref{EQ34} in the second inequality. Next, we treat the second and third terms in tandem. We note that, although the leading parts of the interior integrals only involve the gradient of the pressure, the corresponding boundary integrals over $\Gac$, treated below, require the full norm of the pressure, including~$\|q\|$; for this reason, we use the full norm of the pressure here as well.
For $S = T^2$, we get
  \begin{align}
   \begin{split}
    &
    \lambda^{1-c_{T^2}} \int_{\Omf} (T^2 \partial_j (a_{j\ell} a_{k\ell} \partial_k v_i) - \partial_j T^2 (a_{j\ell}a_{k\ell} \partial_k v_i)) \phi_i
    - \lambda^{1-c_{T^2}} \int_{\Omf} (T^2 \partial_k(a_{ki}q) - \partial_k T^2(a_{ki}q))\phi_i
    \\&\indeq\indeq\les
    \lambda^{1-c_{T^2}}
    \big(
      \|aa^T\nabla v\|_{2}
      + \|aq\|_{2}
    \big)
    \Bigg(
      \int_\tau^t \|T^2 v\|
      + \|T^2 w(\tau)\|
    \Bigg)
    \\&\indeq\indeq\les
    \lambda^{1-c_{T^2}}
    \big(
      \|v\|_{3}
      + \|q\|_{2}
    \big)
    \Bigg(
      \int_\tau^t \|v\|_2
      + \|\nabla T w(\tau)\|
    \Bigg) + h O(Y)
    \\&\indeq\indeq\les
    \delta\big(
      \lambda^{-c_{\partial_t}}\|v_t\|_{1}^2
      + \lambda^{-c_{\id}}\|v\|_{1}^2
      + \lambda^{-c_{T^2}}\|\nabla T^2 v\|^2
      + \lambda^{-c_{\id}}\|w_t\|^2
      + \lambda^{-c_{\p_t}}\|w_{tt}\|^2
    \big)
    \\&\indeq\indeq\indeq
    + C_\delta\lambda^{2-2c_{T^2} +\min\{c_{\partial_t}, c_{\id}, c_{T^2}\}}
    \Bigg(
      (t-\tau) \int_\tau^t
        \|v\|_2^2
      + \|\nabla T w(\tau)\|^{2}
    \Bigg)
    + h O(Y)
    \\&\indeq\indeq\les
    \delta \sum_S \lambda^{-c_S} \widetilde{D_S}
    + C_\delta\lambda^{2-2c_{T^2} +\min\{c_{\partial_t}, c_{\id}, c_{T^2}\}}
    \Bigg(
      \lambda^{\min\{c_{\partial_t}, c_{\id}, c_{T\partial_t}\}}(t-\tau) \int_\tau^t Y
      + \lambda^{c_T}Y(\tau)
    \Bigg)+ h O(Y)
    \\&\indeq\indeq\les
    \delta \sum_S \lambda^{-c_S} \widetilde{D_S}
    + C_\delta
    \Bigg(
      \lambda^\kappa (t-\tau) \int_\tau^t Y
      + \lambda^\alpha Y(\tau)
    \Bigg)+ h O(Y)
   \end{split}
   \label{EQ122}
  \end{align}
for all $\delta>0$, where we used \eqref{i-a} and \eqref{EQ04} in the second inequality, \eqref{EQ48a} in the third inequality, and \eqref{EQ18w} in the fourth inequality; note that the term $\|\nabla w\|^2$ in \eqref{EQ48a} leads to a cubic term, which is bounded by~$hO(Y)$.

In a similar fashion, using \eqref{EQ34c} to bound $\|v\|_2 + \|q\|_1$, we get for $S = T$,
  \begin{align}
   \begin{split}
    &
    \lambda^{1-c_{T}} \int_{\Omf} (T \partial_j (a_{j\ell} a_{k\ell} \partial_k v_i) - \partial_j T (a_{j\ell}a_{k\ell} \partial_k v_i)) \phi_i
    - \lambda^{1-c_{T}} \int_{\Omf} (T \partial_k(a_{ki}q) - \partial_k T(a_{ki}q))\phi_i
    \\&\indeq\indeq\les
    \lambda^{1-c_{T}}
    \big(
      \|v\|_{2}
      + \|q\|_{1}
    \big)
    \Bigg(
      \int_\tau^t \|v\|_1
      + \|\nabla w(\tau)\|
    \Bigg) + h O(Y)
    \\&\indeq\indeq\les
    \delta \sum_{S} \lambda^{-c_S} \widetilde{D_S}
    + C_\delta \lambda^{2-2c_T + \min\{c_{\partial_t}, c_{\id}, c_T\}}
    \Bigg(
      \lambda^{\min\{c_{\partial_t},c_{\id},c_{T\partial_t}\}} (t-\tau) \int_\tau^t Y
      + \lambda^{c_{\id}} Y(\tau)
    \Bigg)
    + hO(Y)
    \\&\indeq\indeq\les
    \delta \sum_S \lambda^{-c_S} \widetilde{D_S}
    + C_\delta
    \Bigg(
      \lambda^\kappa (t-\tau) \int_\tau^t Y
      + \lambda^\alpha Y(\tau)
    \Bigg)+ h O(Y)
   \end{split}
   \label{EQ122b}
  \end{align}
for all $\delta > 0$.
For $S = T\partial_t$, we note that
  \[
   \|\partial_t (aa^T \nabla v)\|_{1}
   \les
   \|\partial_t(aa^T) \nabla v\|_{1}
   + \|aa^T \nabla v_t\|_{1}
   \les
   hY^{1/2}
   + \|v_t\|_{2}
   \]
  and similarly $\| \p_t (aq ) \|_1 \les hY^{1/2} + \| q_t \|_1$, by \eqref{i-a}--\eqref{EQ102b}. Hence, recalling that $\phi = Tv$,
  \begin{align}
   \begin{split}
    &
    \lambda^{1-c_{T\partial_t}} \int_{\Omf}(T\partial_j\partial_t(a_{j\ell} a_{k\ell} \partial_k v_i) - \partial_j T\partial_t(a_{j\ell} a_{k\ell} \partial_k v_i)) \phi_i
    - \lambda^{1-c_{T\partial_t}} \int_{\Omf} (T \partial_k\partial_t (a_{ki} q) - \partial_k T\partial_t(a_{ki} q)) \phi_i
    \\&\indeq\indeq\les
    \lambda^{1-c_{T\partial_t}}
    \big(
        \|v_t\|_{2}
        + \|q_t\|_{1}
    \big)
    \|v\|_{1}
    + hO(Y)
    \\&\indeq\indeq\les
    \delta \lambda^{-c_{\id}}\|v\|_{1}^2
    + C_\delta\lambda^{2-2c_{T\partial_t} + c_{\id}}
    \big(
      \|v_{tt}\|^2
      + \|v_{t}\|_{1}^2
      + \|\nabla T v_t\|^2
      + \|w_{tt}\|^2
      + \|w_{ttt}\|^2
    \big)
    + hO(Y)
    \\&\indeq\indeq\les
    \big(
      \delta
      + C_\delta \lambda^\epsilon
    \big)
    \sum_S \lambda^{-c_S} \widetilde{D_S}
    + hO(Y)
   \end{split}
   \label{EQ123}
  \end{align}
  for all $\delta>0$, where we used \eqref{EQ67b} in the second inequality. Note that, due to \eqref{EQwts}, the terms $\|w_{tt}\|^2$ and $\|w_{ttt}\|^2$, which are due to the estimate \eqref{EQ63} for $\|q_t\|$, are controlled by the dissipation with the same weights as $\|v_t\|_1^2$ and $\|v_{tt}\|^2$, respectively.

Next, we analyze the fourth and fifth terms in~$C_{S,1}$.
Recall that~$\phi|_{\Gac} = Sw(t)|_{\Gac}$ for $S \neq \id$.
Then for $S = T^2$, we write $T^2 w = T(Tw)$ in the boundary integral, and we obtain through Lemma~\ref{L01}, in the form~\eqref{EQ18e} with $f = Tw$,
  \begin{align}
   \begin{split}
    &
    \lambda^{1-c_{T^2}} \int_{\Ome} (T^2 \Delta w - \Delta T^2 w) \cdot T^2 w
    - \lambda^{1-c_{T^2}} \int_{\Gac} (T^2(\Ne_j \partial_j w) - \Ne_j \partial_j T^2 w) \cdot T^2 w
    \\&\indeq\indeq\les
    \lambda^{1-c_{T^2}} \|w - \bar w\|_{3} \|\nabla Tw\|
    + \lambda^{1-c_{T^2}} \|T^2 (\Ne_j \partial_j w) - \Ne_j \partial_j T^2 w\|_{H^{1/2}(\Gac)} \|\nabla Tw\|
    \\&\indeq\indeq\les
    \lambda^{1-c_{T^2}} \|w - \bar w\|_{3}\|\nabla T w\|
    \\&\indeq\indeq\les
    \delta\big(
      \lambda^{-c_{\id}}\|w_t\|^2
      + \lambda^{1-c_{\partial_t}}\|\nabla w_t\|^2
      + \lambda^{-c_{\partial_{t}}}\|w_{tt}\|^2
      + \lambda^{1-c_{\partial_{tt}}}\|\nabla w_{tt}\|^2
      + \lambda^{1-c_{\id}}\|\nabla w\|^2
      + \lambda^{1-c_{T^2}}\|\nabla T^2 w\|^2
        \big)
    \\&\indeq\indeq\indeq
    + C_\delta\lambda^{1 - 2c_{T^2} + \min\{c_{\partial_t},c_{\partial_{tt}},c_{\id},c_{T^2}\}}
      \|\nabla Tw\|^2
    \\&\indeq\indeq\les
    \big(
      \delta
      + C_\delta \lambda^{-2 c_{T^2} + c_T + \min\{c_{\partial_t},c_{\partial_{tt}},c_{\id},c_{T^2}\}}
    \big)
    \sum_S  \lambda^{-c_S} \widetilde{D_S}
    \\&\indeq\indeq\les
    \big(
      \delta
      + C_\delta \lambda^\epsilon
    \big)
    \sum_S  \lambda^{-c_S} \widetilde{D_S}
   \end{split}
  \label{EQ124}
  \end{align}
for all $\delta >0$, where, in the first inequality, we also used $\|T^2 \Delta w - \Delta T^2 w\| \les \|\nabla w\|_2 \leq \|w - \bar w\|_3$ and $\|T^2 w\| \les \|\nabla T w\|$, and where we used \eqref{EQ44} in the third inequality. Here we emphasize that the norms $\|w_t\|$ and $\|\nabla w_t\|$, as well as $\|w_{tt}\|$ and $\|\nabla w_{tt}\|$, are absorbed by different terms in the dissipation.
For $S=T$, we use $Tw = T(w - \bar w)$ in the boundary integral, and we perform an analogous computation using the lower-order estimate \eqref{EQ43} to obtain
  \begin{align}
   \begin{split}
    &
    \lambda^{1-c_{T}} \int_{\Ome} (T \Delta w - \Delta T w) \cdot T w
    - \lambda^{1-c_{T}} \int_{\Gac} (T(\Ne_j \partial_j w) - \Ne_j \partial_j T w) \cdot T w
    \\&\indeq\indeq\les
    \lambda^{1-c_{T}} \|w - \bar w\|_{2}\|\nabla w\|
    \\&\indeq\indeq\les
    \delta\big(
      \lambda^{-c_{\id}}\|w_t\|^2
      + \lambda^{-c_{\partial_{t}}}\|w_{tt}\|^2
      + \lambda^{1-c_{\id}}\|\nabla w\|^2
      + \lambda^{1-c_{T}}\|\nabla T w\|^2
        \big)
    + C_\delta\lambda^{1 - 2c_{T} + \min\{c_{\partial_t}+1,c_{\id},c_{T}\}}
      \|\nabla w\|^2
    \\&\indeq\indeq\les
    \big(
     \delta
     + C_\delta \lambda^{-2c_T + c_{\id} + \min\{c_{\partial_t} + 1, c_{\id}, c_T\}}
    \big)
    \sum_S  \lambda^{-c_S} \widetilde{D_S}
    \\&\indeq\indeq\les
    \big(
      \delta
      + C_\delta \lambda^\epsilon
    \big)
    \sum_S  \lambda^{-c_S} \widetilde{D_S}
   \end{split}
   \llabel{EQ124a}
  \end{align}
for all $\delta > 0$.
For $S = T\partial_t$, we use $Tw_t = T(w_t - \overline{w_t})$ in the boundary integral, and we have by Lemma~\ref{L01}
  \begin{align}
   \begin{split}
    &
    \lambda^{1-c_{T\partial_t}}  \int_{\Ome} (T\Delta w_t - \Delta T w_t)\cdot Tw_t
    - \lambda^{1-c_{T\partial_t}} \int_{\Gac} (T(\Ne_j \partial_j \partial_t w_i) - \Ne_j \partial_j T \partial_tw_i) T \partial_t w_i
    \\&\indeq\indeq\les
    \lambda^{1-c_{T\partial_t}} \|w_t\|_{2}\|\nabla w_t\|
    \\&\indeq\indeq\les
    \delta\big(
      \lambda^{-c_{\partial_{tt}}}\|w_{ttt}\|^2
      + \lambda^{-c_{\partial_{t}}}\|w_{tt}\|^2
      + \lambda^{-c_{\id}}\|w_t\|^2
      + \lambda^{1-c_{\partial_t}}\|\nabla w_t\|^2
      + \lambda^{1-c_{T\partial_t}}\|\nabla Tw_t\|^2
      \big)
    \\&\indeq\indeq\indeq
    + C_\delta\lambda^{ 2 -2 c_{T\p_t } + \min\{c_{\partial_{tt}},c_{\id},c_{\partial_t}-1, c_{T\partial_t}-1\}}
    \|\nabla w_t\|^2
    \\&\indeq\indeq\les
    \big(
      \delta
      + C_\delta \lambda^{1-2c_{T\partial_t} + c_{\partial_t}+ \min\{c_{\partial_{tt}},c_{\id},c_{\partial_t}-1, c_{T\partial_t}-1\}}
    \big)
    \sum_S \lambda^{-c_S} \widetilde{D_S}
    \\&\indeq\indeq\les
    \big(
      \delta
      + C_\delta \lambda^\epsilon
    \big)
    \sum_S \lambda^{-c_S} \widetilde{D_S}
   \end{split}
   \llabel{EQ125}
  \end{align}
for all $\delta >0$, where, in the second inequality, we used~\eqref{EQ45a}.

Finally, we estimate the last two boundary integrals. For $S = T^2$, we note that, on $\Gac$, we have $\phi = T^2 w(t) = T \Phi$, where
  \begin{equation}
   \Phi
   \coloneqq
   T(\eta(t) - \eta(\tau))
   + E\bigl( Tw(\tau) - \overline{Tw}(\tau) \bigr)
   ,
   \llabel{EQ126a}
  \end{equation}
with $\overline{Tw}(\tau)$ denoting the average of $Tw(\tau)$ over~$\Ome$; indeed, $Tw(t) = T(\eta(t) - \eta(\tau)) + Tw(\tau)$ on $\Gac$, and $T$ annihilates constants. Thus, by Lemma~\ref{L01},
  \begin{align}
   \begin{split}
    &
    -\lambda^{1-c_{T^2}} \int_{\Gac} (T^2(\Nf_j a_{j\ell}a_{k\ell} \partial_k v_i) - \Nf_j T^2(a_{j\ell} a_{k\ell} \partial_k v_i))\phi_i
    +\lambda^{1-c_{T^2}} \int_{\Gac} (T^2(\Nf_k a_{ki}q) - \Nf_k T^2(a_{ki}q))\phi_i
    \\&\indeq\indeq\les
    \lambda^{1-c_{T^2}}
    \big(
        \|aa^T \nabla v\|_{H^{3/2}(\Gac)}
        + \|aq\|_{H^{3/2}(\Gac)}
    \big)
    \|\Phi\|_{H^{1/2}(\Gac)}
    \\&\indeq\indeq\les
    \lambda^{1-c_{T^2}}
    \big(
      \|v\|_{3}
      + \|q\|_{2}
    \big)
    \Bigg(
      \int_\tau^t \|\nabla Tv\|
      + \|\nabla T w(\tau)\|
    \Bigg)
    + hO(Y)
    ,
   \end{split}
   \llabel{EQ126}
  \end{align}
from which the estimate follows exactly as in~\eqref{EQ122}. Here, in the first inequality, we used that the commutator $T^2(\Nf_j f) - \Nf_j T^2 f = (T^2 \Nf_j) f + 2 (T\Nf_j) Tf$ involves at most one tangential derivative of~$f$, and, in the second inequality, we used the trace inequality along with $\|Tv\|_1 \les \|\nabla Tv\|$ and the Poincar\'e inequality~\eqref{EQ03} for~$Tw(\tau)$.
The estimates for $S = T\partial_t$ and $S = T$ are also identical to those for the second and third terms of $C_{S,1}$ in \eqref{EQ123} and \eqref{EQ122b} after using Lemma~\ref{L01}; for $S = T$, we use that $\phi = T(\eta(t) - \eta(\tau) + E(w(\tau) - \bar w(\tau)))$ on $\Gac$, while for $S = T\p_t$ we have $\phi = Tv$. We note that these boundary integrals contain the commutators $(T\Nf_k) a_{ki} q$ and $(T\Nf_k) \p_t(a_{ki} q)$, and thus they indeed require the full norms $\|q\|_1$ and $\|q_t\|_1$, respectively.
This completes the proof of the claim.\\

We now verify~\eqref{EQ130}. To this end, we first note that  all terms vanish for $S = \id$.
We start with the first line in~\eqref{EQ98}.
In the case when $S = T^2$ for the first term, three derivatives fall on~$a$.
Since we have no control on $\|a\|_{3}$, we integrate by parts.
We first see that
  \begin{align}
   \begin{split}
    &
    \lambda^{-c_{T^2}}\int_{\Omf} (T^2 \partial_j(a_{j\ell}a_{k\ell} \partial_k v_i) - \partial_j(a_{j\ell}a_{k\ell} \partial_k T^2 v_i))T^2 v_i
    \\&\indeq =
    \lambda^{-c_{T^2}}\int_{\Omf} (T^2 \partial_j(a_{j\ell}a_{k\ell} \partial_k v_i) - \partial_j T^2(a_{j\ell}a_{k\ell} \partial_k v_i))T^2 v_i
    \\&\indeq\indeq
    + \lambda^{-c_{T^2}}\int_{\Omf} \partial_j (T^2 (a_{j\ell} a_{k\ell} \partial_k v_i)- a_{j\ell}a_{k\ell} \partial_k T^2 v_i) T^2 v_i
    \\&\indeq =
    I_1 + I_2
    .
   \end{split}
   \llabel{EQ131}
  \end{align}
Note that $I_1 \les \lambda^{-c_{T^2}} \|v\|_{3}\|\nabla Tv\| + hO(Y)$.
Integrating by parts in $I_2$ gives us
  \begin{align}
   \begin{split}
    I_2
    &=
    -\lambda^{-c_{T^2}}\int_{\Omf} (T^2(a_{j\ell}a_{k\ell} \partial_k v_i) - a_{j\ell} a_{k\ell} \partial_k T^2 v_i) \partial_j T^2 v_i
    \\&\indeq
    + \lambda^{-c_{T^2}}\int_{\Gac} \Nf_j (T^2(a_{j\ell}a_{k\ell} \partial_k v_i) - a_{j\ell} a_{k\ell} \partial_k T^2 v_i)T^2 v_i
    \\&=:
    I_{21} + I_{22}
    ,
   \end{split}
   \label{EQ132}
  \end{align}
where we used that $T^2 v = 0$ on~$\Gaf$. We have
  \begin{equation}
   I_{21}
   \les
     \lambda^{-c_{T^2}}\|v\|_{3}\|v\|_{2}
     + hO(Y)
   ,
   \llabel{EQ132b}
  \end{equation}
while the boundary integral $I_{22}$ is estimated below, together with the second line in~\eqref{EQ98}.
Here we note that the commutator in $I_{21}$ gives extra terms of the form $T^2(aa^T)\nabla v$ and $T(aa^T)T\nabla v$.
Indeed, these terms are bounded by~$hO(Y)$.
For example,
  \begin{equation}
   \|T^2 (aa^T)\nabla v\|\|\nabla T^2 v\|
   \les
   \|T^2\big(aa^T\big)\| \|v\|_{3}^2
   \les
   hO(Y)
   .
   \llabel{EQ132a}
  \end{equation}
Without integrating by parts, we find for the pressure term in the first line of the definition of $C_{S,2}$ in~\eqref{EQ98},
  \begin{equation}
   -\lambda^{-c_{T^2}}\int_{\Omf} (T^2(a_{ki} \partial_k q) - a_{ki} \partial_kT^2q)T^2 v_i
   \les
   \lambda^{-c_{T^2}}\|q\|_{2}\|v\|_{2}
   + hO(Y)
   .
   \llabel{EQ133}
  \end{equation}
Finally, note that
  \begin{align}
    \begin{split}
    &
   \lambda^{-c_{T^2}}(\|v\|_{3} + \|q\|_{2}) \|v\|_{2}
  \\&\indeq\indeq\les
   \delta\big(
       \lambda^{-c_{\partial_t}}\|v_t\|_{1}^2
       + \lambda^{-c_{\id}}\|v\|_{1}^2
       + \lambda^{-c_{T^2}}\|\nabla T^2 v\|^2
       + \lambda^{-c_{\id}}\|w_t\|^2
       + \lambda^{-c_{\p_t}}\|w_{tt}\|^2
       \big)
   \\&\indeq\indeq\indeq
   + C_\delta \lambda^{-2c_{T^2} + \min\{c_{\partial_t},c_{\id},c_{T^2}\}}
       \big(
       \|v_t\|^2
       + \|v\|_{1}^2
       + \|\nabla Tv\|^2
       \big)
   + hO(Y)
   \\&\indeq\indeq\les
   \big(\delta +C_\delta \lambda^{-2c_{T^2} + \min\{c_{\partial_t},c_{\id},c_{T^2}\}+ \min\{c_{\partial_t}, c_{\id}, c_T\}}\big) \sum_S \lambda^{-c_S} \widetilde{D_S}
   + hO(Y)
   \\&\indeq\indeq\les
   \big(
     \delta
     + C_\delta \lambda^\epsilon
   \big)
   \sum_S \lambda^{-c_S} \widetilde{D_S}
   + hO(Y)
  \end{split}
   \label{EQ134}
  \end{align}
for all $\delta >0$, where we used \eqref{EQ48a} and \eqref{EQ34a} in the first inequality.
In an analogous manner, using \eqref{EQ34c}, we get for $S = T$,
  \begin{align}
   \begin{split}
    &
    \lambda^{-c_T} \int_{\Omf} (T \partial_j (a_{j\ell} a_{k\ell} \partial_k v_i) - \partial_j (a_{j\ell} a_{k\ell} \partial_k Tv_i)) Tv_i
    -\lambda^{-c_T} \int_{\Omf} (T(a_{ki} \partial_k q) - a_{ki} \partial_k T q) Tv_i
    \\&\indeq\indeq \les
    \lambda^{-c_T} (\|v\|_2 + \|q\|_1) \|v\|_1
    + hO(Y)
    \\&\indeq\indeq \les
    \big(
      \delta
      + C_\delta \lambda^{-2c_T + c_{\id} + \min\{c_{\partial_t}, c_{\id}, c_{T}\}}
    \big)
    \sum_S \lambda^{-c_S} \widetilde{D_S} + h O(Y)
    \\&\indeq\indeq \les
    \big(
      \delta
      + C_\delta \lambda^{\epsilon}
    \big)
    \sum_S \lambda^{-c_S} \widetilde{D_S} + h O(Y)
   \end{split}
   \label{EQ134a}
  \end{align}
for all $\delta > 0$.
Next, we consider $S = T\partial_t$.
From~\eqref{EQ67b} we get
  \begin{align}
   \begin{split}
    &
    \lambda^{-c_{T\partial_t}} \int_{\Omf}(T\partial_t \partial_j (a_{j\ell} a_{k\ell} \partial_k v_i) - \partial_j (a_{j\ell} a_{k\ell} \partial_k T\partial_tv_i))T\partial_t v_i
    -\lambda^{-c_{T\partial_t}} \int_{\Omf} (T\partial_t(a_{ki} \partial_k q) - a_{ki} \partial_k Tq_t) T\partial_t v_i
    \\&\indeq\indeq\les
    \lambda^{-c_{T\partial_t}} (\|v_t\|_{2} + \|q_t\|_{1})\|v_t\|_{1}
    + hO(Y)
    \\&\indeq\indeq\les
    \delta\big(
        \lambda^{-c_{\partial_{tt}}}\|v_{tt}\|^2
        + \lambda^{-c_{\partial_t}}\|v_t\|_{1}^2
        + \lambda^{-c_{T\partial_t}}\|\nabla Tv_t\|^2
        + \lambda^{-c_{\partial_t}}\|w_{tt}\|^2
        + \lambda^{-c_{\partial_{tt}}}\|w_{ttt}\|^2
        \big)
    \\&\indeq\indeq\indeq
    + C_\delta\lambda^{-2c_{T\partial_t} + \min\{c_{\partial_{tt}}, c_{\partial_t}, c_{T\partial_t}\}}\|v_t\|_{1}^2
    + hO(Y)
    \\&\indeq\indeq\les
    \big(\delta + C_\delta \lambda^{ -2c_{T\partial_t} + c_{\partial_t} + \min\{c_{\partial_{tt}}, c_{\partial_t}, c_{T\partial_t}\}}\big) \sum_S \lambda^{-c_S} \widetilde{D_S}
    + hO(Y)
    \\&\indeq\indeq\les
    \big(
      \delta
      + C_\delta \lambda^\epsilon
    \big)
    \sum_S \lambda^{-c_S} \widetilde{D_S}
    + hO(Y)
   \end{split}
   \label{EQ135}
  \end{align}
for all $\delta >0$.
For $S = \partial_{tt}$, the highest-order terms within the commutators cancel.
Indeed, expanding the time derivatives, we obtain
  \begin{align}
   \begin{split}
    &
    \lambda^{-c_{\partial_{tt}}}\int_{\Omf} (\partial_{tt} \partial_j (a_{j\ell}a_{k\ell} \partial_k v_i) -\partial_j (a_{j\ell}a_{k\ell} \partial_k \partial_{tt}v_i)) \partial_{tt} v_i
    - \lambda^{-c_{\partial_{tt}}}\int_{\Omf} (\partial_{tt}(a_{ki} \partial_k q) - a_{ki} \partial_k q_{tt}) \partial_{tt} v_i
    \\&\indeq=
    \lambda^{-c_{\partial_{tt}}}\int_{\Omf} (\partial_j(\partial_{tt}(a_{j\ell}a_{k\ell}) \partial_k v_i) - \partial_{tt}a_{ki}\partial_k q) \partial_{tt} v_i
    + 2\lambda^{-c_{\partial_{tt}}}\int_{\Omf} (\partial_j(\partial_t (a_{j\ell}a_{k\ell}) \partial_k \partial_tv_i) - \partial_t a_{ki} \partial_k q_t)\partial_{tt}v_i
    \\&\indeq \les
    \lambda^{-c_{\partial_{tt}}}
    \big(
      \|\partial_{tt}(aa^T)\nabla v\|_{1}
      + \|a_{tt}\nabla q\|
    \big)\|v_{tt}\|
    + \lambda^{-c_{\partial_{tt}}}
    \big(
      \|\partial_t (aa^T)\nabla v_t\|_{1}
      + \|a_t \nabla q_t\|
    \big) \|v_{tt}\|
    \\&\indeq\les
    hO(Y)
    ,
   \end{split}
   \llabel{EQ136}
  \end{align}
since $\|a_{tt}\|_{1}, \|a_{t}\|_{2} \les h$, by \eqref{EQ102a} and~\eqref{star}.
The case $S = \partial_t$ is similar.

Next, we treat the second line in the definition of $C_{S,2}$ in~\eqref{EQ98}, i.e., the boundary integrals over~$\Gac$, as well as the boundary integral $I_{22}$ in~\eqref{EQ132}. Here we need to proceed with some care, since the traces of $T^2 a$, and of products such as $Ta \, \nabla v_t$ or $Ta\, q_t$, are not controlled in $H^{1/2}(\Gac)$, and thus Lemma~\ref{L01} cannot be applied directly to all the terms. Instead, we expand the commutators and treat the resulting terms in one of the following three ways. If no derivative falls on $a$, or if the derivative of $a$ is multiplied by a factor belonging to $H^{2}(\Omf)$, we use Lemma~\ref{L01} to move one tangential derivative away from~$Sv$, together with the product estimate $\|fg\|_{1} \les \|f\|_{1} \|g\|_{2}$. If a tangential derivative of $a$ is multiplied by a factor which only belongs to $H^{1}(\Omf)$, we use the trace inequality and the embedding $H^{1/2}(\Gac) \subset L^4(\Gac)$, which give
  \begin{equation}
   \left| \int_{\Gac} f_1 f_2 f_3 \,\d\sigma \right|
   \les
   \|f_1\|_{L^4(\Gac)} \|f_2\|_{L^4(\Gac)} \|f_3\|_{L^4(\Gac)}
   \les
   \|f_1\|_{1} \|f_2\|_{1} \|f_3\|_{1}
   .
   \label{EQ140}
  \end{equation}
Finally, if two tangential derivatives fall on $a$, we use Lemma~\ref{L01} to move one of them.

We start with $S = T$, in which case the commutators in the second line of \eqref{EQ98} read
  \begin{align}
   \begin{split}
    T(\Nf_j a_{j\ell} a_{k\ell} \partial_k v_i) - \Nf_j a_{j\ell} a_{k\ell} \partial_k Tv_i
    &=
    T(\Nf_j a_{j\ell} a_{k\ell}) \partial_k v_i
    + \Nf_j a_{j\ell} a_{k\ell} (T \partial_k v_i - \partial_k T v_i)
    ,
    \\
    T(a_{ji} \Nf_j q) - a_{ji} \Nf_j Tq
    &=
    T(a_{ji} \Nf_j) q
    .
   \end{split}
   \llabel{EQ141}
  \end{align}
Denoting either of these expressions by $G_i$, Lemma~\ref{L01} and the trace inequality give
  \begin{equation}
   \left| \int_{\Gac} G_i Tv_i \right|
   \les
   \|G\|_{H^{1/2}(\Gac)} \|v\|_{H^{1/2}(\Gac)}
   \les
   \|G\|_{1} \|v\|_{1}
   ,
   \llabel{EQ142}
  \end{equation}
where, by the product estimate and \eqref{i-a},
  \begin{equation}
   \|G\|_{1}
   \les
   \|v\|_{2}
   + \|q\|_{1}
   + h ( \|v\|_{3} + \|q\|_{2} )
   .
   \llabel{EQ143}
  \end{equation}
Thus, for $S = T$, the boundary integrals are bounded by $C \lambda^{-c_T} (\|v\|_2 + \|q\|_1) \|v\|_1 + hO(Y)$, i.e., by the right-hand side of~\eqref{EQ134a}. Note that the term $a_{ji} (T\Nf_j) q$ indeed requires the full norm~$\|q\|_{1}$.

For $S = T\p_t$, we denote $A_{jk} = a_{j\ell} a_{k\ell}$ and expand
  \begin{align}
   \begin{split}
    T\p_t(\Nf_j A_{jk} \partial_k v_i) - \Nf_j A_{jk} \partial_k T \p_t v_i
    &=
    T(\Nf_j \p_t A_{jk} \partial_k v_i)
    + T(\Nf_j A_{jk}) \partial_k \p_t v_i
    + \Nf_j A_{jk} (T \partial_k \p_t v_i - \partial_k T \p_t v_i)
    ,
    \\
    T\p_t(a_{ji} \Nf_j q) - a_{ji} \Nf_j T q_t
    &=
    T(\p_t a_{ji} \Nf_j q)
    + T(a_{ji} \Nf_j) q_t
    .
   \end{split}
   \llabel{EQ144}
  \end{align}
These expressions are tested with $T v_t$, where $\|v_t\|_{H^{1/2}(\Gac)} \les \|v_t\|_{1}$. For the first terms on the right-hand sides, Lemma~\ref{L01} gives the upper bound
  \begin{equation}
   \bigl( \|\p_t A \nabla v\|_{H^{3/2}(\Gac)} + \|a_t q\|_{H^{3/2}(\Gac)} \bigr) \|v_t\|_{1}
   \les
   \|a_t\|_{2} ( \|v\|_{3} + \|q\|_{2} ) \|v_t\|_{1}
   \les
   h O(Y)
   .
   \llabel{EQ145}
  \end{equation}
Next, the terms $(T\Nf_j) A_{jk} \partial_k \p_t v_i$, $\Nf_j A_{jk} (T \partial_k \p_t v_i - \partial_k T \p_t v_i)$, and $a_{ji} (T\Nf_j) q_t$ belong to $H^{1}(\Omf)$, with the norms bounded by $C(\|v_t\|_{2} + \|q_t\|_{1})$, and thus Lemma~\ref{L01} shows that their contribution is bounded by $C (\|v_t\|_{2} + \|q_t\|_{1}) \|v_t\|_{1}$. For the remaining two terms, in which a tangential derivative falls on $a$, we use \eqref{EQ140} to get
  \begin{equation}
   \left| \int_{\Gac} \Nf_j T A_{jk} \, \partial_k \p_t v_i \, T \p_t v_i \right|
   + \left| \int_{\Gac} \Nf_j T a_{ji} \, q_t \, T \p_t v_i \right|
   \les
   \|T a\|_{1} ( \|v_t\|_{2} + \|q_t\|_{1} ) \|v_t\|_{2}
   \les
   h O(Y)
   .
   \llabel{EQ146}
  \end{equation}
Therefore, for $S = T\p_t$, the boundary integrals are bounded by $C\lambda^{-c_{T\p_t}} (\|v_t\|_{2} + \|q_t\|_{1}) \|v_t\|_{1} + hO(Y)$, i.e., by the right-hand side of~\eqref{EQ135}.

Now, let $S = T^2$. For the viscous term, we observe that the highest order terms cancel when the boundary integral is added to~$I_{22}$. Indeed, denoting $F_{ji} = a_{j\ell} a_{k\ell} \partial_k v_i$, we have
  \begin{align}
   \begin{split}
    &
    - \lambda^{-c_{T^2}} \int_{\Gac} (T^2(\Nf_j F_{ji}) - \Nf_j a_{j\ell} a_{k\ell} \partial_k T^2 v_i) T^2 v_i
    + I_{22}
    \\&\indeq
    =
    - \lambda^{-c_{T^2}} \int_{\Gac} (T^2(\Nf_j F_{ji}) - \Nf_j T^2 F_{ji}) T^2 v_i
    =
    - \lambda^{-c_{T^2}} \int_{\Gac} \bigl( T^2 \Nf_j \, F_{ji} + 2\, T \Nf_j \, T F_{ji} \bigr) T^2 v_i
    ,
   \end{split}
   \llabel{EQ147}
  \end{align}
where, for $T^2 = T_{i_1} T_{i_2}$, the expression $2\, Tf \, Tg$ stands for $T_{i_1} f \, T_{i_2} g + T_{i_2} f \, T_{i_1} g$. Thus no derivative falls on $a$ alone. Writing $T^2 v = T(Tv)$ and using Lemma~\ref{L01}, we may bound the right-hand side by
  \begin{equation}
   C \lambda^{-c_{T^2}} \| T^2 \Nf \, F + 2\, T \Nf \, T F \|_{H^{1/2}(\Gac)} \|Tv\|_{H^{1/2}(\Gac)}
   \les
   \lambda^{-c_{T^2}} \|F\|_{2} \|Tv\|_{1}
   \les
   \lambda^{-c_{T^2}} \|v\|_{3} \|v\|_{2}
   .
   \llabel{EQ148}
  \end{equation}
For the pressure term, for which we have not integrated by parts, a direct application of Lemma~\ref{L01} is not possible, since it would require a control of two tangential derivatives of $a$ in $H^{1/2}(\Gac)$. Instead, we expand the commutator as
  \begin{equation}
   T^2(a_{ji} \Nf_j q) - a_{ji} \Nf_j T^2 q
   =
   T^2 a_{ji} \, \Nf_j q
   + 2\, T a_{ji} \, T( \Nf_j q)
   + a_{ji} \bigl( T^2 \Nf_j \, q + 2\, T \Nf_j \, Tq \bigr)
   .
   \llabel{EQ137}
  \end{equation}
For the first term, in which two derivatives fall on $a$, we use Lemma~\ref{L01} to move one of the tangential derivatives, and we obtain
  \begin{equation}
   \left| \int_{\Gac} T^2 a_{ji} \, \Nf_j q \, T^2 v_i \right|
   \les
   \|T a\|_{H^{1/2}(\Gac)} \|\Nf q \, T^2 v\|_{H^{1/2}(\Gac)}
   \les
   \|T a\|_{1} \|q\|_{2} \|T^2 v\|_{1}
   \les
   hO(Y)
   .
   \llabel{EQ138a}
  \end{equation}
For the second term, we use \eqref{EQ140} to get
  \begin{equation}
   \left| \int_{\Gac} T a_{ji} \, T(\Nf_j q) \, T^2 v_i \right|
   \les
   \|T a\|_{1} \|T(\Nf q)\|_{1} \|T^2 v\|_{1}
   \les
   \|T a\|_{1} \|q\|_{2} \|v\|_{3}
   \les
   hO(Y)
   ,
   \llabel{EQ138b}
  \end{equation}
while for the last term we write $T^2 v = T(Tv)$ and use Lemma~\ref{L01} once more, obtaining
  \begin{equation}
   \left| \int_{\Gac} a_{ji} \bigl( T^2 \Nf_j \, q + 2\, T \Nf_j \, Tq \bigr) T^2 v_i \right|
   \les
   \|a ( T^2 \Nf \, q + 2\, T \Nf \, Tq ) \|_{H^{1/2}(\Gac)} \|T v\|_{H^{1/2}(\Gac)}
   \les
   \|q\|_{2} \|v\|_{2}
   .
   \llabel{EQ138c}
  \end{equation}
Therefore, for $S = T^2$, the boundary integrals, including $I_{22}$, are bounded by $C\lambda^{-c_{T^2}}(\|v\|_{3} + \|q\|_{2}) \|v\|_{2} + hO(Y)$, and they are thus estimated as in~\eqref{EQ134}.

For $S = \p_t$, the boundary integrals are bounded by
  \begin{equation}
   C \lambda^{-c_{\p_t}} \|a_t\|_{2} ( \|v\|_{2} + \|q\|_{1} ) \|v_t\|_{1}
   \les
   hO(Y)
   .
   \llabel{EQ138d}
  \end{equation}
Finally, for $S = \p_{tt}$, we note that the trace of $v_{tt}$ on $\Gac$ is controlled only through the dissipation, i.e., $\|v_{tt}\|_{L^2(\Gac)} \les \|v_{tt}\|_{1}$. Expanding the time derivatives as above and using the trace inequality, we thus get
  \begin{align}
   \begin{split}
    &
    - \lambda^{-c_{\p_{tt}}} \int_{\Gac} (\p_{tt}(\Nf_j a_{j\ell} a_{k\ell} \partial_k v_i) - \Nf_j a_{j\ell} a_{k\ell} \partial_k \p_{tt} v_i) \p_{tt} v_i
   + \lambda^{-c_{\p_{tt}}} \int_{\Gac} (\p_{tt}(a_{ji} \Nf_j q) -a_{ji}\Nf_j q_{tt}) \p_{tt} v_i
    \\&\indeq\indeq\les
    \lambda^{-c_{\p_{tt}}}
    \bigl(
     ( \|a_{tt}\|_{1} + \|a_t\|_{2}^2 ) ( \|v\|_{3} + \|q\|_{2} )
     + \|a_t\|_{2} ( \|v_t\|_{2} + \|q_t\|_{1} )
    \bigr)
    \|v_{tt}\|_{1}
    \\&\indeq\indeq\les
    \delta \lambda^{-c_{\p_{tt}}} \|v_{tt}\|_{1}^2
    + C_\delta hO(Y)
   \end{split}
   \llabel{EQ139}
  \end{align}
for all $\delta > 0$, where we used $\|a_{tt}\|_{L^4(\Gac)} \les \|a_{tt}\|_{1} \les Y^{1/2}$ and $\|a_t\|_{L^\infty(\Gac)} \les \|a_t\|_{2} \les Y^{1/2}$. In contrast with the interior terms, which are bounded by $hO(Y)$, here a part of the dissipation is needed.

Finally, we estimate the third line of the definition \eqref{EQ98} of~$C_{S,2}$.
Considering only the first term, we rewrite
  \begin{align}
    \begin{split}
   \lambda^{-c_S}\int_{\Omf} Sq a_{ki} \partial_k Sv_i
   &=
   \lambda^{-c_S}\int_{\Omf} Sq a_{ki} (\partial_k Sv_i - S \partial_k v_i)
   + \lambda^{-c_S}\int_{\Omf} Sq (a_{k i} S \partial_k v_i  - S(a_{ki} \partial_k v_i))
   \\&
   =
   I_{S,1} + I_{S,2}
   ,
  \end{split}
   \llabel{EQ150}
  \end{align}
where we used the divergence-free condition in \eqref{EQ06} in~$I_{S,2}$.
For $S = \id$, both integrals vanish.
In fact,
  \begin{equation}
   I_{S,2}
   \les
   hO(Y)
   \llabel{EQ151}
  \end{equation}
  for all $S \in \{T,\partial_t, T\partial_t, T^2\}$, since for those $S$ a derivative falls directly on $a$ (so that we can use \eqref{i-a} or \eqref{EQ102a} to obtain an extra factor bounded by~$h$), and there are less than two time derivatives falling on $q$ (so that we do not need to integrate by parts in time; and so we can use \eqref{EQ14} to control $q_t$).

To estimate $I_{\partial_{tt},2}$, we expand the commutator to obtain
  \begin{equation}
    I_{\partial_{tt},2}
    =
    - \lambda^{-c_{\partial_{tt}}} \int_{\Omf} q_{tt} \partial_{tt} a_{ki} \partial_k v_i
    - 2\lambda^{-c_{\partial_{tt}}} \int_{\Omf} q_{tt} \partial_ta_{ki} \partial_k \partial_t v_i
    =
    I_{\partial_{tt},21}
    + I_{\partial_{tt},22}
    .
    \llabel{EQ152}
  \end{equation}
We estimate only the first term, as the second is easier.
Integrating by parts in time, we get
  \begin{align}
    \begin{split}
    \int_\tau^t I_{\partial_{tt},21}
    &=
    -\lambda^{-c_{\partial_{tt}}} \Bigg[
            \int_{\Omf} q_t \partial_{tt} a_{ki} \partial_k v_i
    \Bigg]_\tau^t
    + \lambda^{-c_{\partial_{tt}}} \int_\tau^t \int_{\Omf} q_t \partial_{ttt}a_{ki} \partial_k v_i
    + \lambda^{-c_{\partial_{tt}}}\int_\tau^t\int_{\Omf} q_t \partial_{tt} a_{ki} \partial_k \partial_t v_i
    \\&\les
    \lambda^{-c_{\partial_{tt}}} \int_\tau^t \|q_t\|_{1} \|v\|_{3} \|a_{ttt}\|
    + hO(Y)
    ,
  \end{split}
    \label{EQ153}
  \end{align}
where we used $\|a_{tt}\|_{1} \les h$ in the first and third terms on the right-hand side of~\eqref{EQ153}.
From~\eqref{EQ19}, we have
  \begin{equation}
   \|a_{ttt}\|
   \les
   \|\nabla v_{tt}\|\|\nabla \eta\|_{2}
   + \|v\|_{3} \|v_t\|_{1}
   ,
   \llabel{EQ156}
  \end{equation}
and so, since $\|\nabla \eta\|_{2} \les 1 + h$ (recall \eqref{i-a}), we find that
  \begin{equation}
  \begin{split}
   \int_\tau^t I_{\partial_{tt},21}
   &\les
   \int_\tau^t\lambda^{-c_{\partial_{tt}}}\|q_t\|_{1} \|v\|_{3}\|\nabla v_{tt}\|
   + hO(Y)
   \\&\les
   \int_\tau^t \delta \lambda^{-c_{\partial_{tt}}}\|\nabla v_{tt}\|^2
   + C_\delta hO(Y)
   \\&\les
   \delta \sum_{S}  \int_\tau^t \lambda^{-c_S} \widetilde{D_S}
   + C_\delta hO(Y)
  \end{split}
   \llabel{EQ157}
  \end{equation}
for all $\delta >0$.
Next, we bound~$I_{S,1}$.
We only need to consider $S \in \{T,T^2,T\partial_t\}$. Here we note that only tangential derivatives of the pressure appear, and thus only the gradient of the pressure is needed; namely, we use
  \begin{equation}
   \|T^2 q\|
   \les
   \|\nabla q\|_{1}
   \comma
   \|T q\|
   \les
   \|\nabla q\|
   \comma
   \|T q_t\|
   \les
   \|\nabla q_t\|
   .
   \llabel{EQ157a}
  \end{equation}
We see that \eqref{EQ48} and \eqref{EQ34a} imply that
  \begin{align}
   \begin{split}
    I_{T^2,1}
    &\les
    \lambda^{-c_{T^2}}\|\nabla q\|_{1} \|\nabla T^2 v - T^2 \nabla v\|
    \les
    \lambda^{-c_{T^2}}\|\nabla q\|_{1}\|v\|_{2}
    \\&\les
    \delta \big(
        \lambda^{-c_{\partial_t}}\|v_t\|_{1}^2
        + \lambda^{-c_{\id}}\|v\|_{1}^2
        + \lambda^{-c_{T^2}}\|\nabla T^2 v\|^2
        \big)
    \\&\indeq
    + C_\delta \lambda^{-2c_{T^2} + \min\{c_{\partial_t}, c_{\id},c_{T^2}\}}
    \big(
        \|v_t\|^2
        + \|v\|_{1}^2
        + \|\nabla Tv\|^2
        \big)
    \\&\les
    (\delta + C_\delta \lambda^{ -2c_{T^2} + \min\{c_{\partial_t}, c_{\id}, c_{T^2}\} + \min\{c_{\partial_t}, c_{\id}, c_{T}\}}) \sum_S \lambda^{-c_S} \widetilde{D_S}
    \\&\les
    \big(
      \delta
      + C_\delta \lambda^\epsilon
    \big)
    \sum_S \lambda^{-c_S} \widetilde{D_S}
   \end{split}
   \llabel{EQ158}
  \end{align}
for all $\delta >0$.
For $S = T$, we get from \eqref{EQ34}
\begin{align}
   \begin{split}
    I_{T,1}
    &\les
    \lambda^{-c_T} \|\nabla q\| \, \|\nabla T v - T\nabla v\|
    \les \lambda^{-c_T} \|\nabla q\| \, \|v\|_1
    \\&\les
    \delta \big(
      \lambda^{-c_{\partial_t}} \|v_t\|^2
      + \lambda^{-c_{\id}} \|w_t\|^2
      + \lambda^{1-c_{\partial_t}} \|\nabla w_t\|^2
      + \lambda^{1-c_{T\partial_t}} \|\nabla T w_t\|^2
      \big)
    \\&\indeq
    + C_\delta \lambda^{-2c_T + \min\{c_{\id}, c_{\partial_t} - 1, c_{T\partial_t} - 1\}} \|v\|_1^2
    \\&\les
    \big(
      \delta
      + C_\delta \lambda^{ -2c_T + c_{\id} + \min\{c_{\id}, c_{\partial_t} - 1, c_{T\partial_t} - 1\} }
    \big)
    \sum_S \lambda^{-c_S} \widetilde{D_S}
    \\&\les
    \big(
      \delta
      + C_\delta \lambda^{\epsilon}
    \big)
    \sum_{S} \lambda^{-c_S} \widetilde{D_S}
   \end{split}
   \llabel{EQ158a}
  \end{align}
for all $\delta > 0$.
Moreover, we get from~\eqref{EQ67a} that
  \begin{align}
   \begin{split}
    I_{T\partial_t,1}
    &\les
    \lambda^{-c_{T\partial_t}} \|\nabla q_t\| \, \|\nabla Tv_t - T\nabla v_t\|
    \les
    \lambda^{-c_{T\partial_t}} \|\nabla q_t\| \, \|v_t\|_{1}
    \\&\les
    \delta \big(
        \lambda^{-c_{\partial_{tt}}}\|v_{tt}\|^2
        + \lambda^{-c_{\partial_t}}\|v_t\|_{1}^2
        + \lambda^{-c_{T\partial_t}}\|\nabla Tv_t\|^2
        \big)
    \\&\indeq
    + C_\delta\lambda^{-2c_{T\partial_t} + \min\{c_{\partial_{tt}}, c_{\partial_t}, c_{T\partial_t}\}}
    \|v_t\|_{1}^2
    + hO(Y)
    \\&\les
    \big(\delta + C_\delta \lambda^{-2c_{T\partial_t} + c_{\partial_t} + \min\{c_{\partial_{tt}}, c_{\partial_t}, c_{T\partial_t}\}}\big) \sum_S \lambda^{-c_S} \widetilde{D_S}
    + hO(Y)
    \\&\les
    \big(
      \delta
      +C_\delta \lambda^\epsilon
    \big)
    \sum_S \lambda^{-c_S} \widetilde{D_S}
    + hO(Y)
   \end{split}
   \llabel{EQ159}
  \end{align}
for all $\delta >0$.
Now, we handle the last two terms of the third line of $C_{S,2}$ in tandem.
Note that they vanish for $S = \partial_t$ and $S = \partial_{tt}$.
For $S = T$, we obtain
  \[
   \begin{split}
    &
    \lambda^{-c_T} \int_{\Ome} (T\Delta w - \Delta T w)\cdot Tw_t
     -  \lambda^{-c_T}\int_{\Gac} (T(\Ne_j \partial_j w_i) - \Ne_j \partial_j Tw_i) T\partial_t w_i
    \\&\indeq\indeq\les
    \lambda^{-c_T} \|w - \bar w\|_{2}\|\nabla w_t\|
    \\&\indeq\indeq\les
    \delta\big(
       \lambda^{-c_{\id}}\|w_{t}\|^2
       + \lambda^{-c_{\partial_{t}}}\|w_{tt}\|^2
       + \lambda^{1-c_{\id}}\|\nabla w\|^2
       + \lambda^{1-c_{T}}\|\nabla Tw\|^2
        \big)
    \\&\indeq\indeq\indeq
    + C_\delta\lambda^{-1 -2c_T + \min\{c_{\partial_t}+1, c_{\id}, c_T\}}
        \|\nabla w_{t}\|^2
    \\&\indeq\indeq\les
    \big(\delta + C_\delta \lambda^{-2 -2c_T + c_{\partial_t} + \min\{c_{\partial_t}+1, c_{\id}, c_T\}}\big)
    \sum_S \lambda^{-c_S}\widetilde{D_S}
    \\&\indeq\indeq\les
    \big(
      \delta
      + C_\delta\lambda^\epsilon
    \big)
    \sum_S \lambda^{-c_S} \widetilde{D_S}
   \end{split}
   \]
for all $\delta >0$, where we used \eqref{EQ43} in the second inequality.  Note that we also used Lemma~\ref{L01} to estimate the boundary term. Indeed, when  $S=T$, we write $T = b_k \partial_k$, where $b_k$ is a smooth function (recall~\eqref{EQ15a}), and we use $T\p_t w = T(w_t - \overline{w_t})$ and~\eqref{EQ18e}. We then get
\begin{align*}
   &\int_{\Gac} (T(\Ne_j \partial_j w_i) - \Ne_j\partial_j T w_i) T\partial_tw_i
  \lec
    \|T(\Ne_j \partial_j w_i) - \Ne_j \partial_j Tw_i\|_{H^{1/2}(\Gac)} \|\nabla w_t\|
   \\&\indeq\indeq=
   \|(T\Ne_j) \partial_j w_i - \Ne_j\partial_j b_k \partial_k w_i\|_{H^{1/2}(\Gac)} \|\nabla w_t\| \lec
   \|\nabla w\|_{1} \|\nabla w_t\|
   \lec
   \|w - \bar w\|_{2} \|\nabla w_t\|
   ,
  \end{align*}
where we expanded the commutator in the second line.

For $S = T^2$, we find that
  \[
   \begin{split}
    &
    \lambda^{-c_{T^2}}\int_{\Ome} (T^2\Delta w - \Delta T^2 w) \cdot T^2 w_t
     -  \lambda^{-c_{T^2}}\int_{\Gac} (T^2(\Ne_j \partial_j w_i) - \Ne_j\partial_j T^2 w_i) T^2\partial_t w_i
    \\&\indeq\indeq\les
    \lambda^{-c_{T^2}}\|w - \bar w\|_{3} \|\nabla Tw_t\|
    \\&\indeq\indeq\les
    \delta \big(
        \lambda^{-c_{\id}}\|w_t\|^2
        + \lambda^{1-c_{\partial_t}}\|\nabla w_t\|^2
        + \lambda^{-c_{\partial_{t}}}\|w_{tt}\|^2
        + \lambda^{1-c_{\partial_{tt}}}\|\nabla w_{tt}\|^2
        + \lambda^{1-c_{\id}}\|\nabla w\|^2
        + \lambda^{1-c_{T^2}}\|\nabla T^2 w\|^2
        \big)
    \\&\indeq\indeq\indeq
    + C_\delta\lambda^{-1 -2c_{T^2} + \min\{c_{\partial_t}, c_{\partial_{tt}}, c_{\id}, c_{T^2}\}}
        \|\nabla T w_t\|^2
    \\&\indeq\indeq\les
    \big(\delta + C_\delta \lambda^{-2 - 2c_{T^2} + c_{T\partial_t} + \min\{c_{\partial_t}, c_{\partial_{tt}}, c_{\id}, c_{T^2}\}}\big)
    \sum_S \lambda^{-c_S} \widetilde{D_S}
    \\&\indeq\indeq\les
    \big(
      \delta
      + C_\delta \lambda^\epsilon
    \big)
    \sum_S \lambda^{-c_S} \widetilde{D_S}
   \end{split}
   \]
for all $\delta >0$,  where we also used $T^2 \p_t w = T(Tw_t - \overline{Tw_t})$ and Lemma~\ref{L01} to handle the boundary term, and  we used \eqref{EQ44} in the second inequality.

Finally, for $S = T\partial_t$, we have
  \[
   \begin{split}
    &
    \lambda^{-c_{T\partial_t}} \int_{\Ome} (T\Delta w_t - \Delta Tw_t)\cdot Tw_{tt}
    - \lambda^{-c_{T\partial_t}} \int_{\Gac} (T(\Ne_j \partial_j \partial_t w_i) - \Ne_j\partial_jT \partial_t w_i) T \partial_{tt} w_i
    \\&\indeq\indeq\les
    \lambda^{-c_{T\partial_t}} \|w_t\|_{2} \|\nabla w_{tt}\|
    \\&\indeq\indeq\les
    \delta \big(
        \lambda^{- c_{\partial_{tt}}}\|w_{ttt}\|^2
        + \lambda^{-c_{\partial_{t}}}\|w_{tt}\|^2
        + \lambda^{-c_{\id}}\|w_t\|^2
        + \lambda^{1-c_{\partial_t}}\|\nabla w_t\|^2
        + \lambda^{1-c_{T\partial_t}}\|\nabla Tw_t\|^2
        \big)
    \\&\indeq\indeq\indeq
    + C_\delta \lambda^{ - 2c_{T\partial_t} + \min\{c_{\partial_{tt}}, c_{\id}, c_{\partial_t}-1, c_{T\partial_t}-1\}}
        \|\nabla w_{tt}\|^2
    \\&\indeq\indeq\les
    \big(\delta + C_\delta\lambda^{ -1-2c_{T\partial_t} + c_{\partial_{tt}} + \min\{c_{\partial_{tt}}, c_{\id}, c_{\partial_t}-1, c_{T\partial_t}-1\} }\big)
    \sum_S \lambda^{-c_S} \widetilde{D_S}
    \\&\indeq\indeq\les
    \big(
      \delta
      + C_\delta \lambda^\epsilon
    \big)
    \sum_S \lambda^{-c_S} \widetilde{D_S}
   \end{split}
   \]
for all $\delta >0$, where  we also used $T\p_{tt} w = T(w_{tt} - \overline{w_{tt}})$ and Lemma~\ref{L01} and, in the second inequality, we used~\eqref{EQ45a}. This completes the proof of~\eqref{EQ130}.

\section{An ODE-type lemma and the proof of Theorem~\ref{T02}}\label{sec_ode}
In this section we recall the ODE-type lemma from~\cite{IKO}, and we use it, together with the total energy estimate~\eqref{est_apr}, to conclude the proof of Theorem~\ref{T02}.
\begin{lemma}
\label{L10}
Given $C \geq 1$, $\gamma \in (0,1]$, $\alpha >1$, $\beta > 2$, $\kappa >3$, and sufficiently small $\lambda >0$, there exists $\eps_0 > 0$ with the following property.
Suppose that $T \in (0,\infty]$ and that $f \colon [0,T) \to [0,\infty)$ is a continuous function satisfying
  \begin{equation}
   f(t)
   + \lambda \int_\tau^t f
   \leq
   C(1 + \lambda^{\alpha} (t-\tau))f(\tau)
   + C(
    \lambda^{\alpha} + \lambda^\beta (t-\tau)+ \lambda^\kappa (t-\tau )^2) \int_\tau^t f
   + h(t) O(f)
   \label{EQ300}
  \end{equation}
for all times $t \in (0,T)$ such that
  \begin{equation}
   h(t)
   \coloneqq
   \sup_{[0,t)} f^{1/2}
   + \int_0^t f^{1/2}
   \leq
   \gamma
   \label{EQ301}
  \end{equation}
and all $\tau \in [0,t]$, where $O(f)$ denotes any term involving powers of $\lambda$, $C$, and $(t-\tau)$ and at least two factors of the form $f^{1/2}(\tau)$, $f^{1/2}(t)$, $\sup_{[\tau,t]} f^{1/2}$, and $\int_\tau^t f^{1/2}$.
Then, for every $\eps \in (0,\eps_0]$, the condition $f(0) \leq \eps$ implies that \eqref{EQ301} holds for all $t \in (0,T)$ and that
  \begin{equation}
   f(t)
   \leq
   A\eps \ee^{-t/a}
   \label{EQ302}
  \end{equation}
for all $t \in [0,T)$, where $a \coloneqq 2C/\lambda$ and $A \coloneqq 30C$.
\end{lemma}

For the proof of Lemma~\ref{L10}, see~\cite[Lemma~7.1]{IKO}, as well as~\cite[Lemma~3.1]{KO}. The statement in~\cite{IKO} concerns the case $T = \infty$ and does not include the factor $\sup_{[\tau,t]} f^{1/2}$ in the definition of $O(f)$; however, the same proof applies. Indeed, the proof proceeds by contradiction, by considering the first time $t$ at which equality holds in~\eqref{EQ302}. Thus it only uses the inequality \eqref{EQ300} for $0 \leq \tau \leq t$, i.e., on a subinterval of $[0,T)$ on which $f(s) \leq A \eps \ee^{-s/a}$. On this subinterval we have
  \begin{equation}
   \sup_{[\tau,t]} f^{1/2}
   \leq
   (A\eps)^{1/2} \ee^{-\tau/2a}
   \andand
   \int_\tau^t f^{1/2}
   \leq
   2a (A\eps)^{1/2} \ee^{-\tau/2a}
   ,
   \llabel{EQ303}
  \end{equation}
so that the new factor obeys the same bound as the remaining factors of $O(f)$, and \eqref{EQ301} holds provided $(1 + 2a)(A \eps_0)^{1/2} \leq \gamma$. Moreover, all the smallness conditions imposed on $\eps$ in the proof remain valid when $\eps$ is decreased.

Note that \eqref{est_apr} is of the form \eqref{EQ300}, with the term involving $\lambda^\beta$ absent.

\begin{proof}[Proof of Theorem~\ref{T02}]
Let the weights $c_S$ be as in~\eqref{the_choice}, so that \eqref{need1} and \eqref{need3} hold, and let $\gamma \in (0,1]$ be as fixed in Section~\ref{sec_total}. Denote by $C \geq 1$ the constant in the total energy estimate~\eqref{est_apr}, which does not depend on~$\lambda$. We now fix $\lambda \in (0,1]$ so small that \eqref{est_apr} holds and that Lemma~\ref{L10} applies, with $\alpha = 5/3$, $\kappa = 11/3$, and, say, $\beta = 3$. Let $\eps_0 > 0$ be the constant provided by Lemma~\ref{L10}.

Since $0 \leq c_S \leq c_{\p_{tt}}$ for all $S$, the definitions \eqref{EQ15} and \eqref{def_Y} of $X$ and $Y$ give
  \begin{equation}
   X(t)
   \leq
   Y(t)
   \leq
   \lambda^{-c_{\p_{tt}}} X(t)
   \comma t \in [0,T)
   .
   \label{EQ320}
  \end{equation}
Also, comparing \eqref{EQ15} with the definition \eqref{EQ12b} of $\mathcal{Y}$, and using~\eqref{EQ04}, we see that there exists a constant $C_1 \geq 1$, depending only on the domains and on the vector fields $T_j$, such that
  \begin{equation}
   X(t)
   \leq
   C_1 \mathcal{Y}(t)
   \comma t \in [0,T)
   ,
   \label{EQ321}
  \end{equation}
while Lemma~\ref{L02} shows that, after possibly increasing $C_1$,
  \begin{equation}
   \mathcal{Y}(t)
   \leq
   C_1 X(t)
   \label{EQ322}
  \end{equation}
for all $t \in [0,T)$ such that $g(t) \leq \gamma$.

Now, let $\eps \coloneqq \lambda^{c_{\p_{tt}}} \eps_0 / C_1$, and assume that $\mathcal{Y}(0) \leq \eps$. Then \eqref{EQ320} and \eqref{EQ321} imply
  \begin{equation}
   Y(0)
   \leq
   \lambda^{-c_{\p_{tt}}} X(0)
   \leq
   C_1 \lambda^{-c_{\p_{tt}}} \mathcal{Y}(0)
   \leq
   \eps_0
   .
   \llabel{EQ323}
  \end{equation}
Since the solution is smooth, the function $Y$ is continuous on $[0,T)$, and, by~\eqref{est_apr}, it satisfies the assumptions of Lemma~\ref{L10}. We apply the lemma with $\eps$ replaced by $C_1 \lambda^{-c_{\p_{tt}}} \mathcal{Y}(0) \in (0,\eps_0]$; if $\mathcal{Y}(0) = 0$, then the lemma, applied with arbitrarily small~$\eps$, shows that $Y$ vanishes identically, and there is nothing to prove. We obtain
  \begin{equation}
   Y(t)
   \leq
   30 C C_1 \lambda^{-c_{\p_{tt}}} \mathcal{Y}(0) \ee^{-\lambda t/2C}
   \andand
   h(t)
   \leq
   \gamma
   \comma t \in [0,T)
   .
   \llabel{EQ324}
  \end{equation}
By \eqref{star}, we have $g(t) \leq h(t) \leq \gamma$ for all $t \in [0,T)$, and thus \eqref{EQ322} and \eqref{EQ320} give
  \begin{equation}
   \mathcal{Y}(t)
   \leq
   C_1 X(t)
   \leq
   C_1 Y(t)
   \leq
   30 C C_1^2 \lambda^{-c_{\p_{tt}}} \mathcal{Y}(0) \ee^{-\lambda t/2C}
   \comma t \in [0,T)
   .
   \llabel{EQ325}
  \end{equation}
Since $\lambda$ is fixed, we have obtained
  \begin{equation}
   \mathcal{Y}(t)
   \leq
   C_2 \mathcal{Y}(0) \ee^{-t/C_2}
   \comma t \in [0,T)
   ,
   \label{EQ326}
  \end{equation}
where $C_2 \coloneqq \max\{ 30 C C_1^2 \lambda^{-c_{\p_{tt}}}, 2C/\lambda\}$. Since $\mathcal{Y}(0) \leq \eps$, this implies~\eqref{EQ13b}. Note that neither $\eps$ nor $C_2$ depends on~$T$.

It remains to establish~\eqref{EQ13c} in the case $T = \infty$. Since $\partial_t \bar w = \overline{w_t}$, the Cauchy-Schwarz inequality and \eqref{EQ326} give
  \begin{equation}
   \left| \frac{\d}{\d t} \bar w(t) \right|
   \leq
   \frac{1}{|\Ome|^{1/2}} \|w_t(t)\|
   \leq
   \frac{1}{|\Ome|^{1/2}} \mathcal{Y}(t)^{1/2}
   \leq
   \frac{(C_2 \mathcal{Y}(0))^{1/2}}{|\Ome|^{1/2}} \ee^{-t/2C_2}
   \comma t \geq 0
   .
   \llabel{EQ327}
  \end{equation}
Hence, the limit
  \begin{equation}
   w_\infty
   \coloneqq
   \lim_{t \to \infty} \bar w(t)
   =
   \bar w(0)
   + \int_0^\infty \overline{w_t}(s) \,\d s
   \in \RR^3
   \llabel{EQ328}
  \end{equation}
exists, and
  \begin{equation}
   | \bar w(t) - w_\infty |
   \leq
   \int_t^\infty | \overline{w_t}(s) | \,\d s
   \leq
   \frac{2 C_2 (C_2 \mathcal{Y}(0))^{1/2}}{|\Ome|^{1/2}} \ee^{-t/2C_2}
   \comma t \geq 0
   .
   \llabel{EQ329}
  \end{equation}
Since $w_\infty$ and $\bar w(t)$ are constant in $x$, we conclude, using \eqref{EQ326} once more, that
  \begin{equation}
   \|w(t) - w_\infty\|_{3}
   \leq
   \|w(t) - \bar w(t)\|_{3}
   + |\Ome|^{1/2} | \bar w(t) - w_\infty |
   \leq
   (1 + 2 C_2) (C_2 \mathcal{Y}(0))^{1/2} \ee^{-t/2C_2}
   \comma t \geq 0
   .
   \llabel{EQ330}
  \end{equation}
Therefore, both \eqref{EQ13b} and \eqref{EQ13c} hold with the constant $(1 + 2C_2) C_2$ in place of~$C$, and the proof is complete.
\end{proof}

We conclude with two comments. First, the proof shows that, although the average $\bar w(t)$ of the displacement is not controlled by the energy, it converges exponentially fast to the vector $w_\infty$, while $w - \bar w$ decays to zero. Second, as pointed out in Remark~\ref{R02}, in the case of the fixed elastic body, the Poincar\'e inequality $\|w\|_{3} \les \|\nabla w\|_{2}$ is available, the averages need not be subtracted, and the above proof gives Theorem~\ref{T01}; in this case, the full norm $\|w\|_{3}$ decays exponentially.

\section*{Conflicts of interest}

 All authors declare that they do not have conflicts of interest.

\section*{Data availability statement}
Data sharing is not applicable to this article as no datasets were generated or analyzed during the current study.

\section*{Acknowledgments}
BI and IK were supported in part by the Simons grant SFI-MPS-TSM-00025796.

This article was assisted by AI in the following way: In January 2026, the authors had the idea of constructing an extension $E$ such that $\int_{\Ome} q \div E(w(\tau))$ vanishes, thereby avoiding the need to control the $L^2$ norm of $q$ and entering the aforementioned circular argument. This construction was impossible, but after recently revisiting this direction, ChatGPT 6.1 Sol suggested using the conservation of volume of $\Ome(t)$ to construct an extension such that this integral is cubic. The main points of the argument were exactly equations~\eqref{EQ16} and~\eqref{EQ17a}. 
The authors then extended this idea to instead control $\|q\|_{L^2}$ directly, giving the present version of Lemma~\ref{L03}. 

All other ideas are the authors' own and all other computations were derived by hand. 
The authors used Claude Fable 5.2 to help with writing the final draft.

\end{document}